\pdfoutput=1
\documentclass[12pt,reqno]{amsart}
\newcommand{\withsupplement}{}
\makeatletter
\def\l@subsection{\@tocline{2}{0pt}{2.5pc}{5pc}{}}
\makeatother

\usepackage{jltdefs}
\hypersetup{hidelinks}
\graphicspath{{figs/}}

\usepackage{tikz}
\usetikzlibrary{arrows.meta}
\usepackage{algorithm}
\usepackage{algpseudocode}
\usepackage{bbm}
\usepackage{xcolor}
\usepackage{placeins}

\nomthemename{A}{Model}
\nomthemename{B}{Exact step}
\nomthemename{C}{Splitting and error analysis}
\nomthemename{D}{Numerical experiments}

\nomtheme{A}
\mathnotationentry[position on~{$[0,\infty)$}; $\xc=0$ is the wall
  and $\xc>0$ is the bulk]{\xc}
\mathnotationentry[starting position of a step]{\yc}
\renewmathnotation[time]{\t}{t}
\mathnotation[diffusivity; constant in Section~\ref{sec:exactstep}, a
  function~$\Dc(\xc)$ afterwards]{\Dc}{D}
\mathnotationentry[stickiness length]{\beta}
\mathnotationentry[sticky diffusion]{\X_\t}
\mathnotationentry[standard Brownian motion]{\B_\t}
\mathnotation[bulk probability density~$\p(\t,\xc)$;
  $\p(\t,\xc\given\yc)$ for a start at~$\yc$]{\p}{p}
\renewmathnotation[wall probability~$\P(\t)$; $\P(\t\given\yc)$ for a start
  at~$\yc$]{\P}{P}
\mathnotation[drift coefficient in the probability flux]{\bc}{b}
\mathnotation[probability flux~$\bc\,\p - \Dc\,\pd_\xc\p$]{\J}{J}
\mathnotation[It\^o drift~$\bc + \Dc'$]{\vc}{v}
\mathnotation[generator, $\Lc f = \Dc f'' + \vc f'$
  for~$\xc > 0$]{\Lc}{\mathcal{L}}
\mathnotationentry[position of the reflecting far wall, for simulations
  on~${[0,L]}$]{L}
\mathnotationentry[final time]{T}
\renewcommand{\Prob}{\operatorname{\mathsf{P}}}  \renewcommand{\Order}[1]{\mathcal{O}(#1)}       

\makeatletter
\@ifclassloaded{amsart}{\renewcommand{\paragraph}{\@startsection{paragraph}{4}\z@{.5\linespacing\@plus.7\linespacing}{-.5em}{\normalfont\itshape}}}{}
\makeatother
\mathnotationentry[probability and expectation for a start
  at~$\xc$]{\Prob_\xc,\,\E_\xc}
\mathnotation[test function]{\phitest}{\varphi}
\mathnotation[backward
  solution~$\E_\xc{[\phitest(\X_{T-\t})]}$]{\uu}{u}

\nomtheme{B}
\mathnotation[time step; $\dt = T/N$ in Section~\ref{sec:drift}]{\dt}{h}
\mathnotation{\g}{g}
\mathnotationentry[heat kernel~$(4\pi\Dc\t)^{-1/2}
  \ee^{-\xc^2/4\Dc\t}$]{\g_\t}
\mathnotationentry[wall probability $\P(\t\given\yc)=\mu_\t(\yc)$,
  given by~\eqref{eq:mu}]{\mu_\t}
\DeclareMathOperator{\erfcx}{erfcx}
\mathnotationentry[scaled complementary error
  function~$\ee^{w^2}\erfc w$]{\erfcx}
\mathnotationentry[standard Gaussian random variable]{\xi}
\mathnotation[free Gaussian endpoint of variance $2\Dc\dt$ and mean
  $\yc$ in Algorithm~\ref{alg:step} or $\yc+\bc\dt$ in
  Algorithm~\ref{alg:driftstep}]{\W}{W}
\mathnotation{\Wref}{\W^{\mathrm{ref}}}
\mathnotationentry[Skorokhod reflection of the free path
  (Section~\SMdrift)]{\Wref_\t}
\mathnotation[exponential pull-back, of mean~$\beta$]{\Eta}{\eta}
\mathnotation[event that the path touches the wall during the
  step]{\cH}{\mathcal{H}}
\mathnotation[minimum of the free path over the step
  (Section~\ref{subsec:driftstep})]{\M}{M}
\mathnotationentry[output of the exact step]{x^*}
\mathnotation{\s}{s}
\mathnotation{\pt}{\tilde{\p}}
\mathnotation{\Pt}{\tilde{\P}}
\renewmathnotation{\k}{k}

\nomtheme{C}
\mathnotationentry[number of steps]{N}
\mathnotation[drift substep with reflection,
  $\Psih(\xc) = \abs{\xc + \dt\,\vc(\xc)}$ for~$\xc > 0$
  and~$\Psih(0) = 0$]{\Psih}{\Psi_{\dt}}
\mathnotationentry[frozen (constant) diffusivity]{a}
\mathnotationentry[diffusivity at the wall, $\Dc(0)$]{a_0}
\mathnotationentry[sticky Brownian motion with diffusivity~$a$]{\Z^a}
\mathnotation{\Sh}{S_{\dt}}
\mathnotationentry[transition operator of~$\Z^a$ over a time~$\dt$ (the
  exact step)]{\Sh^a}
\mathnotation[one-step transition operator of Lie
  splitting]{\Rh}{R_{\dt}}
\mathnotationentry[numerical chain, with transition operator~$\Rh$]{\Y_k}
\mathnotationentry[lower and upper bounds on~$\Dc$]{d_*,\,d^*}
\mathnotationentry[upper bound on~$\abs{\vc}$]{V}
\mathnotationentry[wall probability of~$\Z^a$ at time~$\t$, started
  at~$\xc$]{\mu_\t^a}
\mathnotationentry[expected time at the wall during one frozen step,
  $\int_0^{\dt} \mu_s^a\,\dint s$]{H_{\dt}^a}
\mathnotationentry[$f'(0)/\beta - f''(0)$]{\gamma_f}
\mathnotationentry[$\vc(0)\,f'(0)$]{c_f}
\mathnotationentry[indicator of the wall, $\mathbbm{1}_{\{\xc = 0\}}$]{e_0}
\mathnotationentry[discrete corrector, $\dt\,e_0 + r_{\dt}$]{\chi_{\dt}}

\nomtheme{D}
\mathnotation[grid spacing of the lattice walk]{\dx}{\Delta\xc}

\nomtheme{}
\mathnotation{\X}{X}
\mathnotation{\B}{B}
\mathnotation{\Z}{Z}
\mathnotation{\Y}{Y}
\mathnotation{\XJHC}{X^{\mathrm{JHC}}}
\mathnotation{\YJHC}{Y^{\mathrm{JHC}}}
\declaretheorem{assumption}
\crefname{assumption}{Assumption}{Assumptions}
\Crefname{assumption}{Assumption}{Assumptions}

\newcommand{\given}{\,\vert\,}

\mathnotation{\diff}{\mathrm{d}}
\mathnotation{\dX}{\dint\X}
\mathnotation{\dB}{\dint\B}
\mathnotation{\dZ}{\dint\Z}
\mathnotation{\G}{G}
\mathnotation{\Dir}{{\text{D}}}
\mathnotation{\GD}{\G^\Dir}
\mathnotation{\A}{A}
\DeclarePairedDelimiter{\abs}{\lvert}{\rvert}

\newcommand{\SMkernel}{S1}    \newcommand{\SMdrift}{S2}     \newcommand{\SMdefect}{S3}    \newcommand{\SMnumerics}{S4}  \newcommand{\SMhalfspace}{S5}     \newcommand{\SMfigfrozen}{S1} \newcommand{\SMfigjhc}{S3}    \newcommand{\SMfigcost}{S4}   

\mathnotation{\Dsurf}{\Dc_{\mathrm{s}}}
\mathnotation{\Utan}{\boldsymbol{U}}
\mathnotation{\Kreg}{K}
\mathnotation{\Hclock}{H}

\newcommand{\SMnumbering}{\setcounter{section}{0}\setcounter{equation}{0}\setcounter{theorem}{0}\setcounter{proposition}{0}\setcounter{lemma}{0}\setcounter{remark}{0}\setcounter{figure}{0}\setcounter{table}{0}\setcounter{algorithm}{0}\renewcommand{\thesection}{S\arabic{section}}\renewcommand{\thetheorem}{S\arabic{theorem}}\renewcommand{\theproposition}{S\arabic{proposition}}\renewcommand{\thelemma}{S\arabic{lemma}}\renewcommand{\theremark}{S\arabic{remark}}\renewcommand{\thefigure}{S\arabic{figure}}\renewcommand{\thetable}{S\arabic{table}}\renewcommand{\thealgorithm}{S\arabic{algorithm}}\renewcommand{\theHsection}{S\arabic{section}}\renewcommand{\theHequation}{S\arabic{section}.\arabic{equation}}\renewcommand{\theHtheorem}{S\arabic{theorem}}\renewcommand{\theHproposition}{S\arabic{proposition}}\renewcommand{\theHlemma}{S\arabic{lemma}}\renewcommand{\theHremark}{S\arabic{remark}}\renewcommand{\theHfigure}{S\arabic{figure}}\renewcommand{\theHtable}{S\arabic{table}}\renewcommand{\theHalgorithm}{S\arabic{algorithm}}}
 
\begin{document}

\title[A sticky step]{A sticky step: an Euler--Maruyama-type method \\
  for sticky Brownian motion}

\author{Hieu Nguyen, Jean-Luc Thiffeault}
\email{htnguyen34@wisc.edu}
\email{jeanluc@math.wisc.edu}
\address{Department of Mathematics, University of Wisconsin -- Madison,
  480 Lincoln Dr., Madison, WI 53706, USA}

\date{}


\begin{abstract}
We present a time-stepping method for diffusions with a sticky wall,
where a particle can spend a positive amount of time before returning to
the bulk. For sticky Brownian motion on the half-line a single step is
exact for any time step: it uses a Gaussian endpoint, a test for contact
with the wall, and, on contact, a reflection followed by an exponential
pull-back toward the wall whose mean is the stickiness length. This
turns a representation due to Warren into an algorithm, which remains
exact with a constant drift if the minimum of the path is sampled as
well. For variable coefficients we add an Euler update for the drift,
and prove that the resulting Lie splitting converges weakly with order
one when the backward solution is smooth and satisfies the boundary
condition up to the final time. The theorem does not cover the wall
probability, but in our computations with constant drift
and stickiness length one its observed local order is close to one. For
the scheme of Jiang and Holmes-Cerfon the corresponding order is about
one half without drift, and the fitted slopes are near one half or below
in three of our four comparisons. For smooth test functions
neither scheme is consistently the more accurate.
\end{abstract}
\maketitle

\ifdefined\withsupplement\tableofcontents\fi

\section{Introduction}
\label{sec:introduction}

A particle diffuses in a domain and reaches the wall. What
happens next? The familiar possibilities are reflection,
absorption, and partial absorption, corresponding to
Neumann, Dirichlet, and Robin boundary conditions,
respectively. A reflecting wall returns the particle to
the domain, an absorbing wall removes it, and a Robin
wall allows reflection and removal to compete. In none
of these models does the particle spend any time at the
wall before it is removed.

A sticky wall does something different: the particle
spends time at the wall, and still returns to the bulk.
Each visit is instantaneous, as at a reflecting wall, but
the visits are so frequent that together they take up a
positive amount of time. At any given moment there is
therefore a positive probability of finding the particle
exactly at the wall: its distribution has an atom there,
together with a density in the bulk.

Sticky diffusion is a simple model of a particle that is
held near a surface for a while and then released. One way
to obtain it is from a thin attractive layer next to the
wall, in the limit where the layer becomes narrower and
deeper while the fraction of particles it holds stays fixed
\citep{BouRabee2020}; the model is useful when the forces
that hold the particle act over distances much smaller than
those the model resolves.

Such walls appear in many settings. In coastal transport,
buoyant debris washes up on a beach and is later carried back
to the water \citep{davidson2023beaching}. The shoreline is then
a sticky wall, and the probability of being at the wall, which
we call the wall probability, is the expected fraction of
debris on the beach.
Other examples include the
partial adsorption of polymer molecules at surfaces
\citep{peters2002efficient}, colloidal particles with short-range
attractions, whose contacts form and break
\citep{holmes2013geometrical}, the design of
programmable colloidal polymers
\citep{TrubianoHolmesCerfon2021}, wetting
models in which an interface is reflected and pinned at a substrate
\citep{MR3498008}, and reversible adsorption, whose scaling limits
can be diffusions with sticky reflection \citep{MR1324086} and to
which surface reactions can be added \citep{MR4617892}. Something
similar happens to active particles, which can be held against a
wall until their orientation changes
\citep{Bressloff2023StickyRTP,MR4606461}, and so spend a long time
there, in experiments \citep{Li2009} and in models
\citep{ChenThiffeault2021,Lee2013,Tzella2026,Wysocki2015}.
The sticky point
need not be a physical wall: sticky behavior arises in scaling
limits of interacting particle systems \citep{MR3325271}, at the
vertices of networks \citep{MR4881422}, in structured population
models \citep{MR2960842}, and in models of interest rates and asset
prices \citep{MR4990792, MR3986943, MR4550758}.

Simulating sticky Brownian motion by time stepping is not
straightforward. A numerical method must reproduce both the
bulk density and the atom at the wall, yet a Gaussian step
has zero probability of ending exactly at the wall. Moreover,
a step that ends in the bulk may come from a path that touched
the wall along the way. A method must therefore detect contacts
that the endpoint does not show, and put the right amount of
probability at the wall.

Several approaches have been developed for simulating sticky
diffusions. \citet{BouRabee2020} discretize the generator in
space to obtain a continuous-time lattice walk, which
can be simulated using the Gillespie algorithm. \citet{MR4280450}
use continuous-time Markov chains to approximate one-dimensional
diffusions with sticky boundary or interior points. They also treat
multidimensional diffusions with sticky boundaries \citep{MR4514768}.
\citet{Anagnostakis2023} use time-space Markov chains for general
one-dimensional diffusions, including those with sticky points.
In each case the process lives on a grid, so even an exact sample
of it carries the error of the spatial discretization.

Among time-stepping methods, \citet{peters2002efficient} choose the
displacement near a sticky wall so as to match its first moments, with the
exact wall probability. \citet{Jiang2026} construct a modified Euler--Maruyama
scheme for one-dimensional sticky diffusions: the increments are uniform and
bounded, so only a particle in an active layer of width of
order~$\dt^{\nofrac{1}{2}}$ next to the wall, where $\dt$ is the time step,
can reach the wall.  Within this layer the particle ends in the bulk with a
probability chosen by moment matching, and otherwise jumps to the wall.  They prove first-order weak convergence under
regularity assumptions on the backward solution up to the terminal time, by
adapting the barrier argument of \citet{MR4583661} for reflected diffusions.
\citet{Sharma2025} develops another first-order weak method, which takes
reflected Euler-type steps and adjusts the clock to account for the time spent
at the wall.

These schemes approximate the law of a step near the wall.
For a reflecting or an absorbing wall there is a classical
alternative, which is to use what is known exactly about a
Brownian step. Over a step with constant coefficients the
reflected endpoint can be sampled exactly: without drift it is the
absolute value of the Gaussian endpoint, and with drift
\citet{Lepingle1995} and \citet{Asmussen1995} sample the endpoint
together with the minimum of the path, at the cost of one more
random variable. For an absorbing wall, the probability that the
path reached the wall between the two ends of a step is explicit
(the Brownian-bridge test), and using it restores first-order weak
convergence of the Euler scheme \citep{Gobet2000}.

The corresponding facts for a sticky wall are known as well. The
transition law of sticky Brownian motion is explicit: a density in
the bulk and an atom at the wall, both expressed with the
complementary error function
\citep{Anagnostakis2022, Borodin2002,  Casteras2026,Peskir2014, peters2002efficient}.
\citet[Theorem~1]{DaviesTruman1994} give the constant-drift transition
law, including its atom at the wall, by inverting the resolvent.
\citet{Peskir2014} gives a representation of the constant-drift law
through the reflected path and its local time.

More to the point, \citet[Theorem~1]{Warren1997} identified the
conditional endpoint law of sticky Brownian motion started at the wall:
at a fixed time, and conditional on the driving Brownian path, the
endpoint is obtained by subtracting an independent exponential distance,
whose mean is the stickiness length~$\beta$, from the Skorokhod-reflected
endpoint (the free endpoint minus the minimum of the path), and setting
the result to zero if it is negative.
For a particle started in the bulk, \citet[Corollary~10]{Howitt2007}
obtains the endpoint distribution by separating paths according to
whether they have reached the wall, and \citet[Eq.~(1.4)]{Hajri2017} give
the corresponding conditional rule explicitly: before contact the
free endpoint is retained, and after contact the exponential pull-back is
applied to the reflected endpoint.
Howitt also uses independent exponential variables in an
interval-by-interval construction of processes that are sticky
on some intervals and reflecting on others
\citep[p.~50]{Howitt2007}.

Exact samplers for sticky Brownian motion also exist.
In an unpublished memoir, \citet{Sersouri2026} uses rejection
sampling to draw exact endpoints of two-sided sticky Brownian motion.
For driftless sticky Brownian motion on the half-line,
\citet[Algorithm~1]{MountFatkullin2026} give an exact forward step
from any starting point by drawing the local time at zero and then
the endpoint conditional on that local time.

In this paper we turn Warren's representation into a numerical method
and analyze it. For constant diffusivity and zero drift the exact step
(\cref{alg:step}) uses one Gaussian and at most one uniform and one
exponential random variable, with no numerical inversion of a cumulative
distribution and no evaluation of the complementary error function. It
is exact whether the particle is started in the bulk or at the wall.
It samples the same endpoint distribution as the step of
\citet[Algorithm~1]{MountFatkullin2026}, with at most the same number of
random variables, by a different route: they draw the local time first and
then the endpoint, while we draw the free Gaussian endpoint, as an Euler
step does, and correct it only when the path has touched the wall.
With constant drift the step remains exact
(\cref{subsec:driftstep}): it samples the minimum of the free path
together with its endpoint, and uses the minimum to compute the
reflected endpoint. A change of measure following \citet{Karatzas2011}
explains why the exponential pull-back is unchanged.

For spatially varying coefficients we use the exact step as the diffusion
substep. The scheme is a Lie splitting: an Euler update for the It\^o drift,
followed by the exact sticky step with the diffusivity frozen
(\cref{alg:split}). Our main result, \cref{thm:general-lie-order}, is that
this scheme converges weakly with order one, under regularity and boundary
compatibility assumptions on the backward solution. The difficulty is at the
wall.  When the It\^o drift there is not zero, the process and its frozen
version used in a step satisfy different boundary conditions, and each step
makes an error of order~$\dt$ at the wall and in a layer of
width~$\dt^{\nofrac{1}{2}}$ next to it. Adding up the sizes of these errors
gives only $\Order{\dt^{\nofrac{1}{2}}}$. But the errors at the wall and next
to it have opposite signs, and they largely cancel. We keep track of the
cancellation with a discrete corrector: a bounded function, of size~$\dt$,
whose increments along the numerical chain reproduce the error and cancel in
the sum.

We compare the method numerically with the scheme of
\citet{Jiang2026}, which we call J--HC, and with the lattice walk of
\citet{BouRabee2020}. The theorem does not cover the wall probability.
In our computations with constant drift and stickiness length $\beta=1$,
the local order of Lie splitting for the wall probability is close to
one, while that of J--HC without drift is about one half. For smooth
test functions neither scheme is consistently the more accurate.

The paper is organized as follows. \Cref{sec:exactstep}
introduces the sticky boundary model, recalls the transition law, and
constructs the exact step. \Cref{sec:drift} treats drift and
variable diffusivity, gives the weak convergence analysis, and ends
with the exact step for constant drift (\cref{subsec:driftstep}).
\Cref{sec:numerics} presents the numerical comparisons,
including terminal wall probabilities and computational cost, and
\cref{sec:conclusion} summarizes what remains open.
Appendix~\ref{app:lemma-proofs} contains the proofs of two lemmas. The supplementary
material contains derivations and numerical details referred to in the
text, an exact step in a half-space, and a list of symbols.

\section{The exact step at a flat wall}
\label{sec:exactstep}
For a reflecting wall, an exact Brownian step is obtained by folding a Gaussian endpoint across
the boundary. A sticky wall introduces an additional requirement: the endpoint law contains a
point mass at the wall as well as a density in the bulk. In this section we recall this mixed
law and Warren's representation of it by an exponential pull-back toward the wall.
From this representation we obtain a step that is exact for every time step.
A Gaussian endpoint and a bridge contact test determine whether to apply the
pull-back, without sampling the minimum of the path. Throughout this section,
the diffusivity is constant and the drift is zero.

\subsection{The sticky boundary model}
\label{subsec:sticky_model}
Sticky Brownian motion is a diffusion on $[0,\infty)$
that can spend positive physical time at the wall
$\xc=0$ and subsequently return to the bulk.
At the level of its probability law, this behavior
appears as an atom at the wall coupled to a bulk density.
For a constant diffusivity $\Dc>0$ and a stickiness
length $\beta>0$, the bulk density $\p(\t,\xc)$ and
the wall probability $\P(\t)$ satisfy
\begin{equation}
  \pd_\t\p=\Dc\,\pd_\xc^2\p,
  \qquad
  \dot\P=\Dc\,\pd_\xc\p(\t,0),
  \qquad
  \P=\beta\,\p(\t,0).
  \label{eq:sticky_system}
\end{equation}
The bulk equation holds for $\xc>0$, and
$\p(\t,0)$ denotes the limit of the density as $\xc\to0$.
These relations are imposed for $\t>0$, and the initial
law may be a point mass, either in the bulk or
at the wall.

The last two equations in~\eqref{eq:sticky_system} describe how probability is
exchanged with the boundary. The wall balance states that the diffusive flux
leaving the bulk enters the atom, so the combined bulk and wall probability is
conserved. The sticky closure determines how much probability the wall stores
relative to the adjacent bulk density. In particular, $\beta$ has units of
length. Eliminating $\P$ gives the dynamic boundary condition
\begin{equation}
  \Dc\,\pd_\xc\p(\t,0)
  =
  \beta\,\pd_\t\p(\t,0).
  \label{eq:stickyBC}
\end{equation}
Thus the incoming flux changes the probability stored
at the wall, which can later be returned to the bulk.
At equilibrium on $[0,L]$, with a reflecting wall at $L$, the bulk
density is constant and the wall probability is $\beta/(L+\beta)$
\citep{BouRabee2020}: the wall holds as much probability as a bulk
interval of length~$\beta$.

To connect this forward description with the
probabilistic formulation, consider the backward
generator. In the bulk it acts as $\Lc f(\xc)=\Dc\,f''(\xc)$, for $\xc>0$.
For smooth functions in its domain, $\Lc f$ extends
continuously to zero and satisfies
\begin{equation}
  \Dc\,f'(0)=\beta\,\Lc f(0).
  \label{eq:sticky-generator-boundary}
\end{equation}
Here and below, derivatives at zero are right
derivatives. Since $\Lc f(0)=\Dc f''(0)$, the boundary condition is
equivalently  $ f'(0)=\beta f''(0)$, and $ \Lc f(0)=(\nofrac{\Dc}{\beta})\,f'(0)$. 
The first form does not involve~$\Dc$, so our $\beta$ is the
stickiness parameter $\kappa$ of \citet{BouRabee2020} and of
\citet{Jiang2026}, whatever the diffusivity.
The sticky condition belongs to the classical family of local Feller
boundary conditions \citep{Feller1952}, and \citet{ItoMcKean}
constructed the process pathwise by changing the clock of reflected
Brownian motion.
In the present normalization, the process
admits the weak SDE representation
\begin{equation}
  \dX_\t
  =
  \sqrt{2\Dc}\,
  \mathbbm{1}_{\{\X_\t>0\}}\,\dB_\t
  +
  (\nofrac{\Dc}{\beta})\,
  \mathbbm{1}_{\{\X_\t=0\}}\,\dint\t,
  \label{eq:sticky-sde}
\end{equation}
where $\B$ is a standard Brownian motion.
This equation has a weak solution that is unique
in law, but no strong solution with respect to
its driving Brownian motion
\citep[Theorems~5 and~6]{EngelbertPeskir2014}.
An account of these complementary descriptions
is given by \citet{BouRabee2020}.
For simulation, this boundary behavior must be
captured through both components of the transition
law: the density of endpoints in the bulk and the
wall probability. We next give
these components explicitly and use their structure
to construct the exact step.

\subsection{Transition probabilities}
\label{subsec:transition_probabilities}

For a particle started at $\yc\ge0$, the transition law at
time $\t>0$ has a density on $(0,\infty)$ and an atom at the wall:
\begin{equation}
  \Prob_{\yc}(\X_\t\in\diff\xc)
  =
  \p(\t,\xc\given\yc)\,\dint\xc
  +\P(\t\given\yc)\,\delta_0(\diff\xc),
  \label{eq:exact-transition-measure}
\end{equation}
where $\P(\t\given\yc)$ is the wall probability.

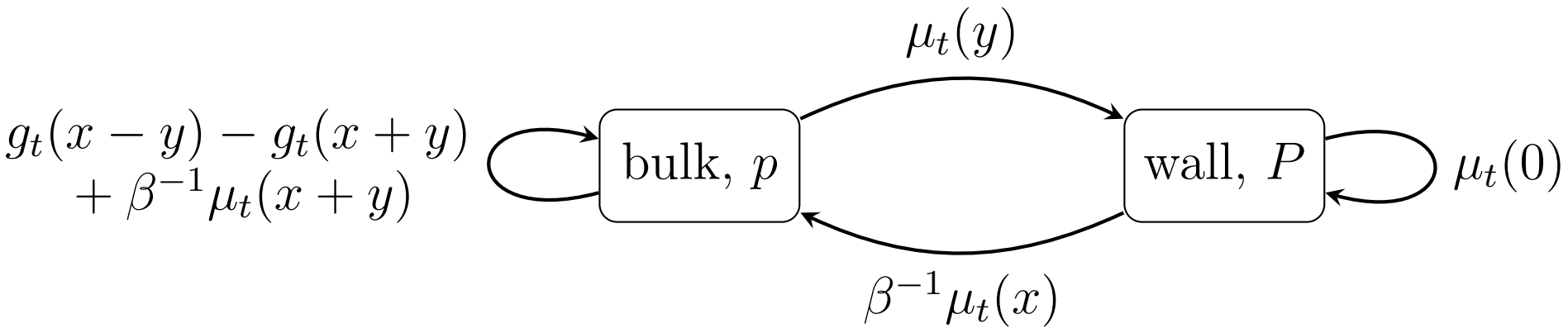
\begin{figure}
  \begin{tikzpicture}[>=stealth,node distance=4.2cm,
      state/.style={draw,rounded corners,minimum width=1.6cm,
        minimum height=0.9cm,font=\normalsize}]
    \node[state] (B) {bulk, $\p$};
    \node[state,right of=B] (W) {wall, $\P$};
    \draw[->,thick] (B) to[bend left=25] node[above]
      {$\mu_\t(\yc)$} (W);
    \draw[->,thick] (W) to[bend left=25] node[below]
      {$\beta^{-1}\mu_\t(\xc)$} (B);
    \draw[->,thick] (B) to[loop left,looseness=6,min distance=12mm]
      node[left,align=center] {$\g_\t(\xc-\yc) - \g_\t(\xc+\yc)$\\
        ${} + \beta^{-1}\mu_\t(\xc+\yc)$} (B);
    \draw[->,thick] (W) to[loop right,looseness=6,min distance=12mm]
      node[right] {$\mu_\t(0)$} (W);
  \end{tikzpicture}
  \caption{Bulk-wall transitions for sticky Brownian motion
  over a time interval $\t>0$.}\label{fig:transition}
\end{figure}

Let~$\g_\t(\xc) = (4\pi\Dc\t)^{-1/2}\ee^{-\xc^2/4\Dc\t}$ be the heat kernel
on the line, and define
\begin{equation}
  \mu_\t(\zc)
  \ldef
  \ee^{\zc/\beta + \Dc\t/\beta^2}\,
  \erfc\bigl(\nofrac{\zc}{2\sqrt{\Dc\t}} + \nofrac{\sqrt{\Dc\t}}{\beta}\bigr)
  =
  2\int_0^\infty
  \ee^{-\Eta/\beta}\,
  \g_\t(\zc + \Eta)
  \dint\Eta,
  \qquad \zc \ge 0.
  \label{eq:mu}
\end{equation}
The functions $\g_\t$ and $\mu_\t$ give the complete transition
law.\footnote{For numerical evaluation of~$\mu_\t$
  we write
  $\mu_\t(\zc) = \erfcx\bigl(\nofrac{\zc}{2\sqrt{\Dc\t}} +
  \nofrac{\sqrt{\Dc\t}}{\beta}\bigr)\,\ee^{-\zc^2/4\Dc\t}$,
  with $\erfcx(w) = \ee^{w^2}\erfc(w)$, to avoid overflow.}
\begin{proposition}
\label{prop:flat-wall-transition}
Let $\Dc,\beta,\t>0$ and $\yc\ge0$. For sticky Brownian motion on
$[0,\infty)$ with diffusivity $\Dc$ and stickiness length $\beta$,
started from $\yc$, the bulk density and the wall probability at
time $\t$ are
\begin{subequations}\label{eq:transprob}
  \begin{align}
    \p(\t,\xc\given\yc)
      &=\g_\t(\xc-\yc)-\g_\t(\xc+\yc)+\beta^{-1}\mu_\t(\xc+\yc),
      \qquad \xc>0, \label{eq:kernel}\\
    \P(\t\given\yc)&=\mu_\t(\yc). \label{eq:kernel_wall}
  \end{align}
\end{subequations}
For a particle started at the wall, the Gaussian terms cancel, giving
$\p(\t,\xc\given0)=\beta^{-1}\mu_\t(\xc)$ and
\begin{equation}\label{eq:stay}
  \P(\t\given0)=\mu_\t(0)
    =\ee^{\Dc\t/\beta^2}\erfc\bigl(\nofrac{\sqrt{\Dc\t}}{\beta}\bigr).
\end{equation}
\end{proposition}
The proposition covers four cases, according to whether the initial and
final positions lie in the bulk or at the wall (\cref{fig:transition}).
The bulk-to-bulk kernel~\eqref{eq:kernel} is the Dirichlet
kernel~$\g_\t(\xc-\yc) - \g_\t(\xc+\yc)$, which accounts for the paths
that never touch the wall, plus the term~$\beta^{-1}\mu_\t(\xc+\yc)$ for
the paths that do.

\begin{figure}
  \centering
  \begin{subfigure}{.49\textwidth}
    \centering
    \includegraphics[width=\textwidth]{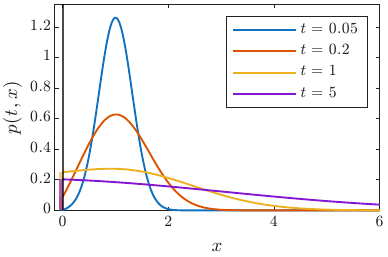}
    \caption{}
    \label{fig:kernel}
  \end{subfigure}\hfill
  \begin{subfigure}{.49\textwidth}
    \centering
    \includegraphics[width=\textwidth]{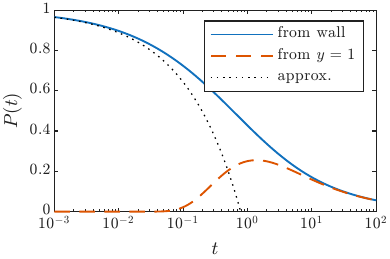}
    \caption{}
    \label{fig:wallprob}
  \end{subfigure}
  \caption{Sticky Brownian motion with~$\Dc = \beta = 1$.
    (a)~The kernel~\eqref{eq:kernel} for a particle started
    at~$\yc = 1$. The bars give the wall probability
    $\P(\t)=\beta\p(\t,0)$ at each time. At early times the density at
    the wall is positive but small. As mass reaches the wall the profile flattens.
    (b)~Wall probability versus time, for a particle started at the wall
    or at~$\yc = 1$.  The dotted
    line is the approximation $1-(2/\beta)\sqrt{\Dc\t/\pi}$ from
    \eqref{eq:sticky-step-wall-asymptotics} for a particle started at the
    wall. Both probabilities decay
    like~$\beta/\sqrt{\pi\Dc\t}$ at long times.}
  \label{fig:kernel-wallprob}
\end{figure}

These transition probabilities are known: the bulk density
and the wall probability appear, in other normalizations, in
\citet[Appendix~1, No.~8, p.~124]{Borodin2002} for the process on the whole
line, in
\citet[Eq.~(17)]{peters2002efficient}, in
\citet[Eqs.~(2.24)--(2.25)]{Peskir2014} with a constant drift, in
\citet[Proposition~2.2.8]{Anagnostakis2022} for the process on the whole line,
and in \citet[Theorem~2]{Casteras2026} jointly with the local time at the
wall; the wall probability~\eqref{eq:stay} for a particle started at the wall
is in \citet{Amir1991}.  For completeness we sketch their derivation by the
Laplace transform; the full calculation is in
Section~\SMkernel{} of the supplementary material.
\begin{proof}[Sketch of proof]
Let $\pt(\s,\xc\given\yc)$ and $\Pt(\s\given\yc)$ be the Laplace transforms
in time of the bulk density and of the wall probability, and
set~$\k=\sqrt{\s/\Dc}$.  For a start at~$\yc>0$ the wall carries no
initial probability, and the transform of~\eqref{eq:sticky_system} is
$(\s-\Dc\,\pd_\xc^2)\pt=\delta(\xc-\yc)$ for~$\xc>0$, with
$\s\Pt=\Dc\,\pd_\xc\pt$ and $\Pt=\beta\,\pt$ at~$\xc=0$.  The solution
that decays at infinity is
\begin{equation*}
  \pt(\s,\xc\given\yc)
  =\frac{1}{2\Dc\k}\Bigl(\ee^{-\k\abs{\xc-\yc}}
    +\A(\k)\,\ee^{-\k(\xc+\yc)}\Bigr),
  \qquad
  \A(\k)=\frac{1-\beta\k}{1+\beta\k}=-1+\frac{2}{1+\beta\k}.
\end{equation*}
The part~$-1$ of~$\A$ inverts to the image term~$-\g_\t(\xc+\yc)$ of an
absorbing wall, and the remainder to~$\beta^{-1}\mu_\t(\xc+\yc)$, by the
integral representation in~\eqref{eq:mu}.  This is~\eqref{eq:kernel},
and~$\Pt=\beta\,\pt(\s,0\given\yc)$ then gives~\eqref{eq:kernel_wall}.
For a start at the wall the bulk equation is homogeneous and the unit
initial probability enters the wall balance,
$\s\Pt-1=\Dc\,\pd_\xc\pt$ at~$\xc=0$.  The same inversion gives the
density~$\beta^{-1}\mu_\t(\xc)$ and the wall probability~\eqref{eq:stay}.
\end{proof}
For a particle started in the bulk, \cref{fig:kernel} shows how probability
accumulates at the wall as the bulk density spreads. The wall probability
first rises and then falls. For a particle started at the wall it falls
from one, and the two
curves have the same long-time decay (\cref{fig:wallprob}).

\subsection{The exact sticky step}
For a reflecting wall, an exact transition is obtained
by reflecting a free Gaussian endpoint. Given an initial
position $\yc\ge0$ and a time step $\dt>0$, draw
\begin{equation}
  \W=\yc+\sqrt{2\Dc\dt}\,\xi,
  \qquad \xi\sim\mathcal N(0,1).
  \label{eq:sticky-gaussian-proposal}
\end{equation}
The folded endpoint $\abs{\W}$ has density
$\g_{\dt}(\xc-\yc)+\g_{\dt}(\xc+\yc)$ for $\xc>0$,
which is precisely the Neumann heat kernel.
For a sticky wall, however, the transition law must
also contain an atom at zero. Reflection alone produces
no such atom. Simply clipping a Gaussian endpoint at
zero does not give the required law either: for a
particle started at the wall, the update $\max(\W,0)$ places mass
$1/2$ at zero for every $\dt>0$, whereas the exact
wall probability $\mu_{\dt}(0)$ tends to one as $\dt \to 0$. The kernel in \eqref{eq:kernel} suggests a more
specific modification. Its Dirichlet part accounts
for trajectories that have not reached the wall, and
only the remaining trajectories require a sticky
correction. We therefore separate the paths into those
that touch the wall and those that do not, and modify
only the endpoints of the first group.

\paragraph{The contact test.}
Let $\B$ be a standard Brownian motion and consider
the auxiliary free path
\begin{align*}
  \W_s=\yc+\sqrt{2\Dc}\,\B_s,
  \qquad 0\le s\le\dt.
\end{align*}
Taking $\xi=\B_{\dt}/\sqrt{\dt}$ in \eqref{eq:sticky-gaussian-proposal}
gives $\W=\W_{\dt}$. The contact event is
$\cH=\{\min_{0\le s\le\dt}\W_s\le0\}$.
For $\yc>0$ and a positive endpoint $w$, the
reflection principle gives
\begin{equation}
  \Prob(\cH\given \W=w)
  =
  \frac{\g_{\dt}(w+\yc)}
       {\g_{\dt}(w-\yc)}
  =
  \exp(-\nofrac{\yc w}{\Dc\dt}).
  \label{eq:touch}
\end{equation}
Indeed, the denominator is the density of all paths
ending at $w$, while the numerator is the subdensity
of those that have touched zero.
If $w\le0$ contact is certain by continuity, as it is when $\yc=0$,
so the contact event can always be sampled after drawing
the Gaussian endpoint. No intermediate points of
the Brownian path, and no bridge minimum, are needed.
The test is essential even when $\W>0$: a positive
endpoint does not rule out an earlier visit to the
wall.

\paragraph{Paths that do not touch the wall.}
The endpoint~$\W$ is kept. These paths contribute the
subdensity
\begin{equation}
  \Prob(\cH^c,\W\in\diff\xc)
  =
  \bigl[
    \g_{\dt}(\xc-\yc)-\g_{\dt}(\xc+\yc)
  \bigr]\dint\xc,
  \qquad \xc>0,
  \label{eq:sticky-no-contact}
\end{equation}
which is the Dirichlet part of the kernel~\eqref{eq:kernel}.

\paragraph{Paths that touch the wall: reflection and pull-back.}
Fold the endpoint across the wall and write $R=\abs{\W}$.
For $\zc>0$, the
negative endpoint $\W=-\zc$ contributes
$\g_{\dt}(\zc+\yc)$, and the positive endpoint
$\W=\zc$ contributes
\begin{align*}
  \g_{\dt}(\zc-\yc)
  \exp(-\nofrac{\yc\zc}{\Dc\dt})
  =
  \g_{\dt}(\zc+\yc).
\end{align*}
Consequently,
\begin{equation}
  \Prob(\cH,R\in\diff\zc)
  =
  2\g_{\dt}(\zc+\yc)\,\dint\zc,
  \qquad \zc>0.
  \label{eq:sticky-contact-subdensity}
\end{equation}
This is a subdensity: its integral is the contact probability $\Prob(\cH)
  =\erfc(\nofrac{\yc}{2\sqrt{\Dc\dt}})$.
  
We now compare \eqref{eq:sticky-contact-subdensity}
with the remaining term in the sticky kernel.
The integral representation of $\mu$ gives
\begin{equation}
  \beta^{-1}\mu_{\dt}(\xc+\yc)
  =
  \int_0^\infty
    \beta^{-1}\ee^{-\Eta/\beta}
    \,2\g_{\dt}(\xc+\yc+\Eta)\,\dint\Eta,
  \qquad \xc>0.
  \label{eq:sticky-pullback-mixture}
\end{equation}
The factor $\beta^{-1}\ee^{-\Eta/\beta}$ is an
exponential density. Equation
\eqref{eq:sticky-pullback-mixture} therefore has a
direct sampling interpretation: on contact,
subtract an independent exponential distance
of mean $\beta$ from the folded endpoint $R$.

\paragraph{Sticking.}
The particle sticks when the pull-back reaches the wall, $\Eta\ge R$, and
the output is then zero. For a fixed folded endpoint $\zc>0$,
\begin{align*}
  \Prob\bigl((\zc-\Eta)^+=0\bigr)
  =\ee^{-\zc/\beta},
  \qquad
  \Eta\sim\operatorname{Exp}(\text{mean }\beta),
\end{align*}
where $r^+=\max(r,0)$. Thus the same exponential
draw supplies both outcomes: a positive endpoint
when $\Eta<\zc$, and an endpoint at the wall when
$\Eta\ge\zc$. There is no separate sticking
probability to tune.
\begin{figure}
  \centering
  \begin{tikzpicture}[x=1.6cm,y=1.2cm,
      >={Stealth[length=7pt,width=5.5pt]},
      refl/.style={color={rgb,255:red,0;green,114;blue,189}},
      guide/.style={black!70,densely dotted,semithick}]
    \draw[-{Stealth[length=5pt,width=4pt]}] (-2.4,0) -- (3.6,0) node[right] {$\xc$};
    \draw[very thick] (0,-0.25) -- (0,1.0);
    \node[above left] at (0,0) {$0$};
    \fill (2.6,0) circle (2pt);
    \node[above] at (2.6,0.05) {$\yc$};
    \fill (-1.6,0) circle (2pt);
    \node[above left] at (-1.6,0) {$\W$};
    \draw[->] (2.5,0.12) to[bend right=40] node[above,pos=0.5] {Gaussian step}
      (-1.5,0.12);
    \draw[->,refl,dashed,semithick] (-1.6,-0.15) to[bend right=20]
      node[below,pos=0.3] {reflect} (1.6,-0.15);
    \fill[refl] (1.6,0) circle (2pt);
    \node[above,refl] at (1.6,0.05) {$\abs{\W}$};
    \draw[->,thick] (1.5,-0.72) -- (0.6,-0.72) node[midway,below=3pt] {pull back $\Eta$};
    \draw[guide] (1.6,0) -- (1.6,-0.72);
    \draw[guide] (0.5,0) -- (0.5,-0.72);
    \fill (0.5,0) circle (2pt);
    \node[above] at (0.5,0.05) {$\xc$};
  \end{tikzpicture}
  \caption{One sticky step: a Gaussian step that touched the wall is
    reflected (blue, as for a Neumann wall) and then pulled back toward
    the wall by an exponential distance; if the pull-back reaches the
    wall, the particle sticks.}
  \label{fig:step}
\end{figure}
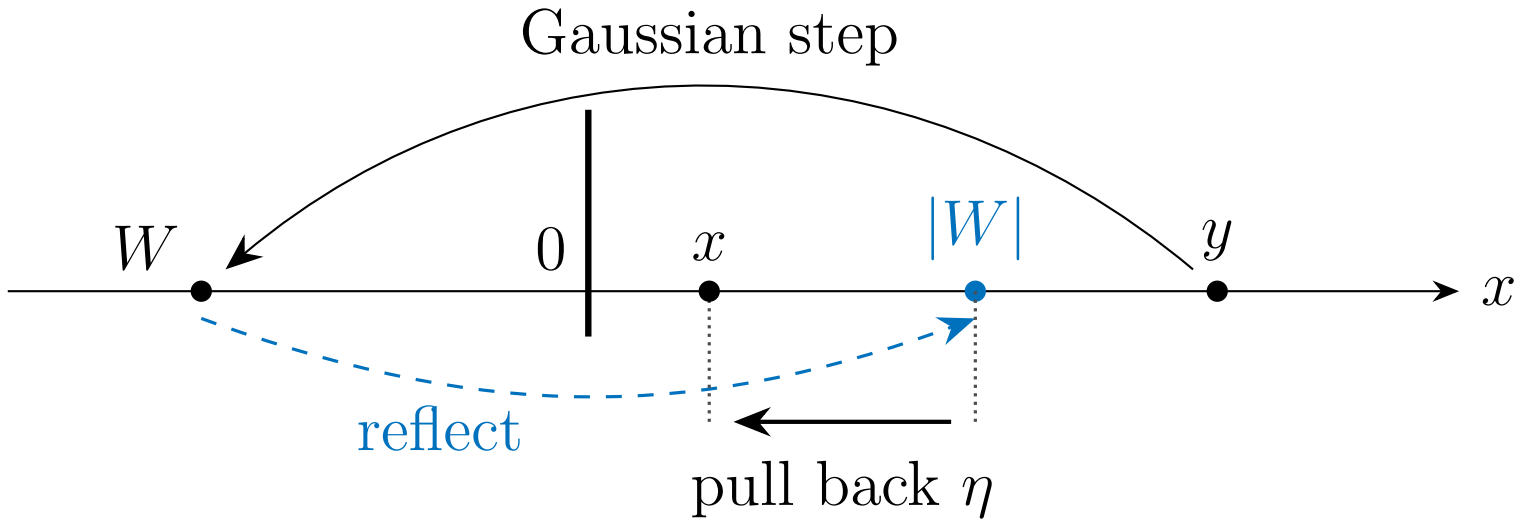

This construction is the pull-back representation of
\citet{Warren1997}, \citet{Howitt2007} and \citet{Hajri2017} described
in the introduction. There the reflected endpoint is that of the
Skorokhod reflection,
$\W - \min(\M,0)$, where~$\M$ is the minimum of the free path over the
step.  Without drift, and jointly with the contact event, it has the
same law as~$\abs{\W}$: both have the
subdensity~\eqref{eq:sticky-contact-subdensity}.  This is what allows
the exact step to use only the Gaussian endpoint and the contact
test~\eqref{eq:touch}, without sampling the minimum.

Combining the Brownian-bridge contact test with the
exponential pull-back yields the sampling procedure
in \cref{alg:step}. The Gaussian endpoint is retained
when no wall contact is detected. Otherwise, it is
reflected and pulled back toward the wall, with the
result truncated at zero, as illustrated in
\cref{fig:step}. All random draws in the algorithm
are independent.

\begin{algorithm}
  \caption{One exact sticky step of length~$\dt$ at a flat wall.}
  \label{alg:step}
  \begin{algorithmic}[1]
    \Require position~$\yc \ge 0$, with~$\yc = 0$ meaning ``at the wall''
    \State $\W \gets \yc + \sqrt{2\Dc\dt}\,\xi$, \quad $\xi \sim \mathcal{N}(0,1)$
    \If{$\yc = 0$ \textbf{or} $\W \le 0$ \textbf{or} $U < \ee^{-\nofrac{\yc\W}{\Dc\dt}}$,
      \quad $U \sim \mathcal{U}(0,1)$}
      \Statex \hspace{\algorithmicindent}$\triangleright$ the path touched the wall
      \State $\Eta \sim \text{Exp}(\text{mean } \beta)$
      \State $\xc \gets \max(\abs{\W} - \Eta,\, 0)$
      \Comment{reflect, pull back, stick if~$\abs{\W} \le \Eta$}
    \Else
      \State $\xc \gets \W$
    \EndIf
    \State \Return $\xc$
  \end{algorithmic}
\end{algorithm}

\begin{proposition}
  \label{prop:exact-sticky-step}
  Let $\Dc,\beta,\dt>0$ and $\yc\ge0$.
  Write $x^*$ for the random value returned as $\xc$ by \cref{alg:step}. It
  has the time-$\dt$ transition law of sticky
  Brownian motion on $[0,\infty)$ with diffusivity $\Dc$ and stickiness
  length $\beta$, started from $\yc$.
  Equivalently, for every bounded Borel function
  $\phitest:[0,\infty)\to\Rset$,
  \begin{equation}
    \E[\phitest(x^*)]
    =
    \E_{\yc}[\phitest(\X_{\dt})].
    \label{eq:sticky-step-exactness}
  \end{equation}
  In particular, the conclusion applies to the
  wall indicator $\phitest=\mathbbm{1}_{\{0\}}$.
\end{proposition}

\begin{proof}
The Gaussian draw and the contact test generate the joint law of
the free endpoint and its contact indicator. The paths that avoid the
wall give the Dirichlet contribution~\eqref{eq:sticky-no-contact}.
On contact, the folded endpoint has the subdensity
\eqref{eq:sticky-contact-subdensity}, and the exponential pull-back gives
the bulk contribution $\beta^{-1}\mu_{\dt}(\xc+\yc)$ by
\eqref{eq:sticky-pullback-mixture}.
Only the paths that touch the wall contribute to the wall probability, so
\begin{align*}
  \Prob(x^*=0)
  =2\int_0^\infty
    \ee^{-\zc/\beta}\g_{\dt}(\zc+\yc)\,\dint\zc
  =\mu_{\dt}(\yc).
\end{align*}
Together, these are the bulk density and the wall probability in
\eqref{eq:transprob}. This also covers $\yc=0$, when contact is certain
and the Dirichlet contribution vanishes. Equality of the transition
measures proves \eqref{eq:sticky-step-exactness}.
\end{proof}
\Cref{prop:exact-sticky-step} can also be read as a consequence of
Warren's theorem; the proof above is a direct verification from the
kernel.

\begin{remark}\mbox{}
\begin{itemize}
\item By Chapman--Kolmogorov, the endpoint after~$n$ steps with time
  step~$\dt/n$ has the same law as the output of one step with time
  step~$\dt$. With independent draws at each step, iteration gives the
  exact joint law at the simulated times.
\item For~$\beta \to 0$ the pull-back vanishes and the exact step
  becomes the usual reflection~$\xc = \abs{\W}$, which samples the
  Neumann kernel.  For~$\beta\to\infty$ every touching path sticks. The
  bulk density is then the Dirichlet kernel, with the probability of
  contact~$\erfc(\nofrac{\yc}{2\sqrt{\Dc\dt}})$ retained at zero.
\end{itemize}
\end{remark}
For a particle started at the wall, with $\Dc$ and $\beta$ fixed, the probability of
being in the bulk at the end of a step is
\begin{equation}
  \Prob_0(\X_{\dt}>0)
  =
  1-\mu_{\dt}(0)
  =
  \sqrt{\nofrac{4\Dc\dt}{\pi\beta^2}}
  -\nofrac{\Dc\dt}{\beta^2}
  +\Order{\dt^{\nofrac{3}{2}}},
  \qquad \dt\to 0.
  \label{eq:sticky-step-wall-asymptotics}
\end{equation}
The exact step reproduces this $\sqrt{\dt}$ scaling and its
coefficient, as well as the full wall probability
for every $\dt>0$.

\paragraph{A comparison at the wall.}
The one-step probability of leaving the wall shows how J--HC
\citep{Jiang2026} differs from our method.
For its Brownian-motion version, rescaled to diffusivity~$\Dc$, the
probability of a bulk endpoint for a particle started at the wall is
\begin{align*}
  \lambda(0)
  =
  \frac{2\Dc\dt}
       {2\Dc\dt+\beta\sqrt{6\Dc\dt}} =
    \sqrt{\nofrac{2\Dc\dt}{3\beta^2}}
  + \Order{\dt}.
\end{align*}
By \eqref{eq:sticky-step-wall-asymptotics} it has the exact
$\sqrt{\dt}$ scaling with a different coefficient: the ratio
$\lambda(0)/(1-\mu_{\dt}(0))$ tends to $\sqrt{\pi/6}$ as $\dt\to0$.
This is compatible with weak consistency. Let $\YJHC$ denote one J--HC
update for a particle started at the wall. When it is positive it is uniform
on $[0,r]$, with $r=\sqrt{6\Dc\dt}$, so that
\begin{align*}
  \beta\,\E[\YJHC]
  + \tfrac12\E[(\YJHC)^2]
  =
  \Dc\dt.
\end{align*}
Moreover,
\begin{align*}
  \E[(\YJHC)^3]
  = \tfrac14{\lambda(0)r^3}
  = \frac{9\Dc^2\dt^2}{3\beta+r}
  \le \frac{3\Dc^2}{\beta}\dt^2.
\end{align*}
We use $C_b^m([0,\infty))$ for the functions whose derivatives through
order $m$ are continuous and bounded, with right derivatives at zero,
and $\|f\|_{C_b^m}$ for the sum of the suprema of $\abs{f^{(j)}}$,
$0\le j\le m$.
For $f\in C_b^3([0,\infty))$ with $f'(0)=\beta f''(0)$, Taylor's
formula then gives
\begin{align*}
  \E[f(\YJHC)]-f(0)
  = \Dc\dt\,f''(0)+\Order{\dt^2}.
\end{align*}
The generator can thus be matched to leading
order without matching the wall probability.
The exact step matches both. This compares single steps; it 
does not give the convergence rate of the wall probability after the
$T/\dt$ steps that reach a final time~$T$.

\section{Drift and variable diffusivity}
\label{sec:drift}
The exact transition in \cref{sec:exactstep} provides a building block for sticky diffusions with spatially
varying coefficients. We combine a deterministic drift update with a sticky transition whose
diffusivity is frozen during the step. The method uses the exact zero-drift sticky transition,
while approximating the drift, coefficient variation, and their interaction with the boundary. We
specify this method first and then prove first-order weak convergence under explicit regularity
and terminal compatibility assumptions on the backward solution. The main issue is the accumulation of errors near the
wall, where the atom at the wall and the adjacent bulk layer must be treated together.
\subsection{The model}

We now allow a drift coefficient $\bc(\xc)$ in the
probability flux and a position-dependent diffusivity
$\Dc(\xc)>0$. We retain the stickiness length $\beta$
and the notation introduced in \cref{sec:exactstep}.
We assume that the coefficients are smooth enough for the
equations below to make sense, and that the particle does not
escape to infinity in finite time; the additional assumptions
needed for the error analysis will be stated separately.
The forward equations become
\begin{subequations}
  \label{eq:sticky_drift}
  \begin{gather}
    \pd_\t\p=-\pd_\xc\J,
    \qquad
    \J=\bc\,\p-\Dc\,\pd_\xc\p,
    \qquad \xc>0,
    \\
    \dot\P=-\J(\t,0)
    =
    \Dc(0)\,\pd_\xc\p(\t,0)
    -\bc(0)\,\p(\t,0),
    \qquad
    \P=\beta\,\p(\t,0).
  \end{gather}
\end{subequations}
The wall balance therefore includes both the advective
and diffusive fluxes.
In the bulk, the corresponding It\^o dynamics are
\begin{equation}
  \dX
=\bigl(\bc(\X)+\Dc'(\X)\bigr)\,\dint\t
  +
  \sqrt{2\Dc(\X)}\,\dB,
  \qquad \X>0.
  \label{eq:SDE}
\end{equation}
The term $\Dc'$ is required to match the prescribed
flux $\J=\bc\p-\Dc\,\pd_\xc\p$.
Thus the interior generator is
\begin{align*}
  \Lc f
  =
  \bc\,\pd_\xc f
  +
  \pd_\xc(\Dc\,\pd_\xc f)
  =
  \Dc\,\pd_\xc^2 f
  +
  (\bc+\Dc')\,\pd_\xc f.
\end{align*}

For a smooth function in the generator domain, $\Lc f$
extends continuously to the wall and satisfies
\begin{equation} \label{eq:sticky_generator_domain}
  \Dc(0)\,\pd_\xc f(0)
  = \beta\bigl[\Dc(0)\,\pd_\xc^2 f(0)
    + \bigl(\bc(0)+\Dc'(0)\bigr)\,\pd_\xc f(0)\bigr]
  \rdef \beta\,\Lc f(0).
\end{equation}
The sticky condition retains its previous form, with the drift entering through the value of $\Lc f$ at the wall.

\begin{remark}[Consistency of the forward and backward formulations]
\label{rem:sticky-forward-backward}
Let $f\in C_c^2([0,\infty))$ satisfy \eqref{eq:sticky_generator_domain},
with $\Lc f$ continuous at zero. At positive times when the density is
regular enough to integrate by parts, the wall balance
$\dot\P=-\J(\t,0)$ cancels the boundary flux in the first line below.
Suppressing the time argument, we obtain
\begin{align*}
 \frac{\diff}{\diff\t}
 \left[\int_0^\infty \p f\,\dint\xc+\P f(0)\right]
 &=\int_0^\infty \J f'\,\dint\xc \\
 &=\int_0^\infty \p\,\Lc f\,\dint\xc+\Dc(0)\p(0)f'(0) \\
 &=\int_0^\infty \p\,\Lc f\,\dint\xc+\P\Lc f(0).
\end{align*}
The last equality uses $\P=\beta\p(0)$ and
$\Dc(0)f'(0)=\beta\Lc f(0)$. For a classical solution~$\uu$ of the
backward equation $\uu_\t=-\Lc\uu$, this gives the dynamic boundary condition
\begin{align*}
 \beta\uu_\t(\t,0)+\Dc(0)\uu_\xc(\t,0)=0.
\end{align*}
The drift enters through the value of $\Lc\uu$ at zero in
\eqref{eq:sticky_generator_domain}. For a point-mass initial law, the
density at the wall in this calculation is taken at positive times.
\end{remark}

We next construct a splitting approximation using the
exact step.

\subsection{Splitting}

To approximate \eqref{eq:sticky_drift}, we split the It\^o
drift $\vc=\bc+\Dc'$ from diffusion. \Cref{alg:split} takes an Euler
drift step, then the exact step with the
diffusivity evaluated at the new position.
\begin{itemize}
\item \emph{Particles at the wall take no drift step.}
  The drift $\vc$ acts in the bulk. At zero the sticky diffusion
  substep handles release from the wall.
\item \emph{A drift step that crosses the wall is reflected.}
  For bounded $\vc$, a crossing can occur only for
  $0<\xc\le\dt\|\vc\|_\infty$.
  Placing the particle at zero would change its post-drift position by
  at most $\dt\|\vc\|_\infty$. The convergence proof estimates visits to this
  layer for the chain with reflection (\cref{lem:numerical-occupation}).
\end{itemize}
\begin{algorithm}
  \caption{One step of length~$\dt$ with drift and variable diffusivity
    (Lie splitting).}
  \label{alg:split}
  \begin{algorithmic}[1]
    \Require position~$\yc \ge 0$, with~$\yc = 0$ meaning ``at the wall''
    \If{$\yc > 0$}
      \State $\yc \gets \abs{\yc + (\bc(\yc) + \Dc'(\yc))\,\dt}$
      \Comment{drift step, reflected}
    \EndIf
    \State $\xc \gets$ \cref{alg:step} from~$\yc$ with
      diffusivity~$\Dc(\yc)$
    \State \Return $\xc$
  \end{algorithmic}
\end{algorithm}

On $[0,L]$, we approximate reflection at the far wall by folding the
endpoint after the sticky step. The fold
\begin{align*}
  \xc\gets L-\abs{(\xc\bmod 2L)-L}
\end{align*}
returns any overshoot to $[0,L]$.

We also consider Strang splitting, which consists
of a half Euler drift update, a full sticky step,
and a second half Euler drift update. Both half-steps use the drift
convention in \cref{alg:split}, and the sticky step uses the diffusivity
at the position reached after the first half-step.
Strang splitting is second order when its substeps are exact, but an
Euler half-step follows the drift only to first order unless the drift
is constant, so we do not expect second order here.
On $[0,L]$, both the sticky step and the final half-drift can carry the
particle past~$L$, and we fold after each.
We examine Strang splitting and the reflecting far wall in \cref{sec:numerics}.

\subsection{Weak order one}
\label{subsec:weakorder}
We analyze Lie splitting on the half-line for the diffusion
\eqref{eq:sticky_drift} with generator domain
\eqref{eq:sticky_generator_domain}. Write $a_0=\Dc(0)$.
Let $\Z^a$ be sticky Brownian motion with diffusivity $a>0$ and stickiness
length~$\beta$, and let $(S_\t^a)_{\t\geq0}$ be its transition semigroup,
$(S_\t^af)(\xc)=\E_\xc[f(\Z_\t^a)]$ for bounded Borel functions~$f$.
The drift map in \cref{alg:split} is
\begin{align*}
  \Psih(\xc)=
  \begin{cases}
    \abs{\xc+\dt\vc(\xc)}, & \xc>0,\\
    0, & \xc=0.
  \end{cases}
\end{align*}
Let $(\Y_k)$ be the chain generated by \cref{alg:split}: given~$\Y_k$,
the next position~$\Y_{k+1}$ is the output of the exact step started
from~$\Psih(\Y_k)$ with diffusivity~$\Dc(\Psih(\Y_k))$.
Its one-step transition operator~$\Rh$ acts on a bounded Borel
function~$f$ by
\begin{equation}
  (\Rh f)(\xc)=\bigl(\Sh^{\Dc(\zc)}f\bigr)(\zc),
  \qquad \zc=\Psih(\xc).
  \label{eq:drift-Lie}
\end{equation}

\begin{assumption}
\label{ass:lie}
\mbox{}
\begin{itemize}
\item[(a)] $\beta>0$, $\Dc\in C_b^2([0,\infty))$ with
  $0<d_*\le \Dc\le d^*<\infty$, and
  $\vc=\bc+\Dc'\in C_b^1([0,\infty))$.
\item[(b)] Let $\X$ be the sticky diffusion governed by
  \eqref{eq:sticky_drift}. For a bounded test function $\phitest$ and
  $T>0$, the function
  \begin{align*}
    \uu(\t,\xc)=\E_\xc[\phitest(\X_{T-\t})]
  \end{align*}
  is a classical solution of $\uu_\t+\Lc \uu=0$ on
  $[0,T]\times[0,\infty)$. Moreover $\uu$, its spatial derivatives
  through order four, and $\uu_\t,\uu_{\t \t}$ are continuous and
  uniformly bounded on the closed strip $[0,T]\times[0,\infty)$,
  including $\t=T$, and $\uu(\t,\cdot)$ satisfies the boundary
  condition~\eqref{eq:sticky_generator_domain} for $0\le \t\le T$.
\end{itemize}
\end{assumption}

\begin{theorem}
\label{thm:general-lie-order}
Under \cref{ass:lie}, let $(\Y_k)$ be the chain generated by
\cref{alg:split}, with $\Y_0=\xc_0\ge0$ and
$\dt=\nofrac{T}{N}\le1$. Then
\begin{equation}\label{eq:general-lie-global}
 \bigl|\E_{\xc_0}[\phitest(\Y_N)]
             -\E_{\xc_0}[\phitest(\X_T)]\bigr|\le C_T \dt,
\end{equation}
where $C_T$ is independent of $\dt$ and $\xc_0$.
\end{theorem}
The constant~$C_T$ may depend on $T$, $\beta$, and the bounds in
\cref{ass:lie}.

\begin{remark}
\label{rem:scope}
The theorem applies to test functions whose backward
solutions satisfy the stated regularity and boundary
compatibility assumptions. In particular
$\phitest=\uu(T,\cdot)$ must satisfy the boundary
condition~\eqref{eq:sticky_generator_domain}; we call such a test
function \emph{compatible}. The theorem does not establish a
convergence rate for the terminal wall probability:
the corresponding test function
$\phitest=\mathbbm{1}_{\{0\}}$ is discontinuous at the
wall and fails the required terminal regularity.
For Lie splitting, the wall-probability rates
reported in \cref{sec:numerics} are numerical findings.
\end{remark}

\paragraph{Idea of the proof.}
The error is a telescoping sum of one-step defects of the backward
solution~$\uu$ along the chain, as in \citet{MR4583661} for reflected
diffusions and \citet{Jiang2026} for their sticky scheme.  Away from the
wall, the usual Taylor expansion gives a local error of order~$\dt^2$.
Close to the wall, the target generator and the frozen generator satisfy
different compatibility conditions when~$\vc(0)\ne0$.  The resulting
local error is of order~$\dt$ in a layer of width~$\sqrt{\dt}$, which is
too large to sum in absolute value.  We isolate this contribution and
write it as a discrete increment of a bounded function~$\chi_{\dt}$,
with~$\|\chi_{\dt}\|_\infty\le C\dt$, so that the increments cancel when
we sum over time.  Besides a uniform remainder of order~$\dt^2$, we are
left with terms confined to a narrow layer or decaying away from the
wall, and we control their sum by estimating how often the numerical
chain lies in two strictly positive boundary layers.

The errors at the wall and in the layer next to it have opposite signs,
as an example with a compatible test function shows. Take $\Dc=\beta=1$,
$\vc=2$, and $f(\xc)=\ee^{-\xc}$. In the bulk and at the wall
$\Lc f=-f$, so the exact expectation after one step is $\ee^{-\dt}f$.
At zero the numerical excess is
$8\dt^{3/2}/(3\sqrt\pi)+\Order{\dt^2}$. At $\xc=\zeta\sqrt{\dt}$ for fixed
$\zeta>0$ it is $-2\dt\int_0^1\erfc(\zeta/\sqrt{4s})\,\dint s
+\Order{\dt^{\nofrac{3}{2}}}$ by \eqref{eq:wall-defect} and
\eqref{eq:positive-layer-defect}. The corrector accounts for how often
each of these signed contributions occurs.

\subsection{Proof of the theorem}
\label{subsec:proof}
We first establish a frozen-step
expansion and occupation estimates for the numerical chain, then
construct a bounded discrete corrector for the signed boundary term.
Combining these results gives a corrected one-step defect that can be
summed along the chain, which proves \cref{thm:general-lie-order} at
the end of this subsection.

For the frozen process $\Z^a$ with diffusivity $a>0$, we write
\begin{align*}
 \mu_\t^a(\xc)=\Prob_\xc(\Z_\t^a=0),\qquad
 H_{\dt}^a(\xc)=\int_0^{\dt}\mu_s^a(\xc)\,\dint s,\qquad
 \gamma_f=\beta^{-1}{f'(0)}-f''(0).
\end{align*}
Here $H_{\dt}^a(\xc)$ is the expected time spent at the wall during one
frozen step, and we set $\mu_0^a(\xc)=\mathbbm{1}_{\{\xc=0\}}$.
For a function satisfying
\eqref{eq:sticky_generator_domain}, we have
\begin{align*}
  \gamma_f = \nofrac{\vc(0)f'(0)}{a_0},
\end{align*}
where $a_0=\Dc(0)$ is the diffusivity at the wall, so $\gamma_f$
measures the mismatch with the boundary condition of the frozen
driftless process.

\begin{lemma}[Frozen-step expansion]
\label{lem:frozen-identity}
For $f\in C_b^4([0,\infty))$, we have
\begin{equation}\label{eq:split-general-defect}
 \Sh^af(\xc)=f(\xc)+\dt a f''(\xc)+a\gamma_f H_{\dt}^a(\xc)+\mathcal R_{\dt}^{a,f}(\xc),
\end{equation}
where $\|\mathcal R_{\dt}^{a,f}\|_\infty\le
 \tfrac12{a^2\dt^2}
 \bigl(\beta^{-1}{\|f'''\|_\infty} + \|f''''\|_\infty\bigr)$.
Consequently, if $f''(0)=\nofrac{f'(0)}{\beta}$, then
\begin{equation}\label{eq:split-frozen-local}
 \|\Sh^af-f-\dt a f''\|_\infty\le
 \tfrac12{a^2\dt^2}
 \bigl(\beta^{-1}{\|f'''\|_\infty}+\|f''''\|_\infty\bigr).
\end{equation}
\end{lemma}

\begin{proof}
The frozen process has the weak semimartingale representation
\begin{align*}
 \dZ_s^a=\sqrt{2a}\,\mathbbm{1}_{\{\Z_s^a>0\}}\,\dB_s
       +a\beta^{-1}\,\mathbbm{1}_{\{\Z_s^a=0\}}\,\dint s.
\end{align*}
It\^o's formula gives
\begin{subequations}\label{eq:split-moments}
\begin{align}
 0\le\E_\xc(\Z_s^a-\xc)
   &= a\beta^{-1}H_s^a(\xc)\le a\beta^{-1}s,
       \label{eq:split-first-moment}\\
 \E_\xc[(\Z_s^a-\xc)^2]
   &= 2a\bigl(s-H_s^a(\xc)\bigr)
        - {2a\beta^{-1}\xc}H_s^a(\xc)\le2as.
       \label{eq:split-second-moment}
\end{align}
\end{subequations}
We justify the use of the linear and quadratic functions by stopping
the process first. The bounded drift and quadratic variation then give
the moment bounds needed to remove the stopping times.
The semimartingale It\^o formula applies to every
$f\in C_b^4([0,\infty))$. The drift of $f(\Z_s^a)$ is
$af''(\Z_s^a)+a\gamma_f\mathbbm{1}_{\{\Z_s^a=0\}}$, so we obtain
\begin{align*}
 \Sh^af(\xc)-f(\xc)
   =\int_0^{\dt}\E_\xc[af''(\Z_s^a)]\,\dint s+a\gamma_fH_{\dt}^a(\xc).
\end{align*}
The wall term is the drift mismatch $a\gamma_f$ multiplied by the
expected time $H_{\dt}^a(\xc)$ spent at zero. We retain this term
and apply Taylor's formula to $\psi=af''$. Using the signed first
moment in \eqref{eq:split-first-moment} and the second moment in
\eqref{eq:split-second-moment}, we obtain
\begin{align*}
 |\E_\xc \psi(\Z_s^a)-\psi(\xc)|
 \le a^2s\bigl(\beta^{-1}{\|f'''\|_\infty}
                         +\|f''''\|_\infty\bigr).
\end{align*}
Integration over $s\in[0,\dt]$ proves the expansion. If $\gamma_f=0$,
the occupation term vanishes, which gives \eqref{eq:split-frozen-local}.
\end{proof}

The lemmas below use explicit formulas for the wall
probability~$\mu_\t^a$ and the transition density of the frozen
process. These are the kernels of \cref{sec:exactstep} with~$\Dc$
replaced by the frozen value~$a$, which we indicate by a superscript.
Thus~$\g_\t^a$ is the heat
kernel with diffusivity~$a$; the wall probability~\eqref{eq:mu} becomes
\begin{equation}\label{eq:atom-kernel}
 \mu_{\t}^{a}(\xc)=\ee^{\nofrac{\xc}{\beta}+\nofrac{a\t}{\beta^2}}
   \erfc\bigl(\nofrac{\xc}{\sqrt{4a\t}}
                                +\nofrac{\sqrt{a\t}}{\beta}\bigr)
   =2\int_0^\infty \ee^{-\nofrac{\eta}{\beta}}
                             \g_\t^a(\xc+\eta)\,\dint\eta,
\end{equation}
and the transition density~\eqref{eq:kernel} from~$\xc\ge0$ to~$z>0$
becomes
\begin{equation}\label{eq:frozen-positive-kernel}
 \p^a(\dt,z\given\xc)=\g_{\dt}^a(z-\xc)-\g_{\dt}^a(z+\xc)
                +\beta^{-1}\mu_{\dt}^{a}(\xc+z).
\end{equation}
We record three further bounds. The integral representation shows that
$\mu_{\t}^{a}(\xc)$, and therefore $H_{\dt}^a(\xc)$, is nonincreasing in $\xc\ge0$.
Before its first hit of zero, $\Z^a$ is Brownian motion with diffusivity
$a$. Thus
\begin{equation}\label{eq:split-H-bound}
 0\le H_{\dt}^a(\xc)\le \dt\erfc
       \bigl(\nofrac{\xc}{\sqrt{4a\dt}}\bigr)
       \le \dt\,\ee^{-\nofrac{\xc^2}{4a\dt}}.
\end{equation}
Time scaling, $\mu_{\t}^{a}(\xc)=\mu_{a\t}^{1}(\xc)$, gives
\begin{equation}\label{eq:split-H-a-derivative}
 \pd_a\bigl(aH_{\dt}^a(\xc)\bigr)=\dt\mu_{\dt}^{a}(\xc).
\end{equation}
Finally, differentiation of \eqref{eq:atom-kernel} gives
$\pd_\xc\mu_\t^a(\xc)=\beta^{-1}\mu_\t^a(\xc)-2\g_\t^a(\xc)$. Combining this identity
with monotonicity, we find, uniformly for $a\in[d_*,d^*]$,
\begin{equation}\label{eq:occupation-spatial-derivative}
 |\pd_\xc H_{\dt}^a(\xc)|
 \le2\int_0^{\dt} \g_s^a(\xc)\,\dint s
 \le C\sqrt {\dt}\,\ee^{-\nofrac{\xc^2}{4d^*\dt}}.
\end{equation}

We next estimate visits to the strictly positive layers of widths
$\sqrt {\dt}$ and $\dt$. For the next lemma, it suffices to assume that $\Dc$ and $\vc$ are Borel measurable
and satisfy
\begin{align*}
 0<d_*\le \Dc(\xc)\le d^*<\infty,
 \qquad |\vc(\xc)|\le V,
 \qquad \xc\ge0.
\end{align*}
We fix $\beta>0$ and $0<\dt\le1$.
For the chain defined by \eqref{eq:drift-Lie}, the initial law may be any probability measure on $[0,\infty)$.

\begin{lemma}[Boundary-layer occupation estimate]
\label{lem:numerical-occupation}
Fix $q>0$ and $K\ge0$. The following bounds hold for $N\dt\le T$,
with constants depending only on $q,K,\beta,d_*,d^*$ and $V$:
\begin{subequations}\label{eq:occupation}
\begin{align}
 \sum_{k=0}^{N-1}\E\!\left[
   \mathbbm{1}_{\{\Y_k>0\}}\,\ee^{-\nofrac{q\Y_k}{\sqrt {\dt}}}\right]
 &\le C_q\bigl(1+\nofrac{T}{\sqrt {\dt}}\bigr),
 \label{eq:positive-exponential-occupation}\\
 \sum_{k=0}^{N-1}\Prob(0<\Y_k\le K\dt)
 &\le C_{q,K}(1+T).
 \label{eq:narrow-positive-occupation}
\end{align}
\end{subequations}
In particular, for each $\nu>0$, we have
\begin{align*}
 \sum_{k=0}^{N-1}\E\!\left[
   \mathbbm{1}_{\{\Y_k>0\}}\,\ee^{-\nofrac{\Y_k^2}{\nu\dt}}\right]
 \le C_\nu\bigl(1+\nofrac{T}{\sqrt {\dt}}\bigr).
\end{align*}
All these estimates are uniform in the initial law. They count strictly
positive points, and the atom at zero is excluded.
\end{lemma}

The proof is given in Appendix~\ref{app:lemma-proofs}.
The occupation estimates control the remainders in the error analysis.
To sum the leading boundary contribution, we retain its sign through
a discrete corrector. We write $e_0(\xc)=\mathbbm{1}_{\{\xc=0\}}$.
The next lemma turns $H_{\dt}^{a_0}-\dt e_0$ into a bounded discrete increment.

\begin{lemma}[Discrete corrector]
\label{lem:split-discrete-corrector}
Fix $\beta>0$ and $0<d_*\le a_0\le d^*<\infty$.
For every $0<\dt\le1$, there exists a bounded Borel function
$\chi_{\dt}=\dt e_0+r_{\dt}$, with $r_{\dt}\in C^1([0,\infty))$, such that
the following estimates hold for every $\alpha\in[d_*,d^*]$,
\begin{subequations}\label{eq:split-corrector}
\begin{align}
 (\Sh^{a_0}-I)\chi_{\dt}(\xc)
 &=H_{\dt}^{a_0}(\xc)-\dt e_0(\xc),
 \label{eq:split-corrector-identity}\\
 |r_{\dt}(\xc)|&\le C\dt\,\ee^{-\nofrac{c\xc}{\sqrt {\dt}}},\qquad
 |r_{\dt}'(\xc)|\le C\sqrt {\dt}\,\ee^{-\nofrac{c\xc}{\sqrt {\dt}}},
 \label{eq:split-corrector-bulk-bound}\\
 \|\chi_{\dt}\|_\infty&\le C\dt,
 \label{eq:split-corrector-bound}\\
 |\pd_\xc^m\Sh^\alpha\chi_{\dt}(\xc)|
 &\le C_m\dt^{1-\nofrac{m}{2}}\,\ee^{-\nofrac{c\xc}{\sqrt {\dt}}},\qquad m=0,1,2,\ldots,
 \label{eq:split-smoothed-corrector-bound}\\
 |\pd_\alpha \Sh^\alpha\chi_{\dt}(\xc)|
 &\le C\dt\,\ee^{-\nofrac{c\xc}{\sqrt {\dt}}}.
 \label{eq:split-corrector-diffusivity-bound}
\end{align}
\end{subequations}
Here $C,c>0$ depend only on $d_*,d^*,\beta$, and $C_m$ may also
depend on $m$. Spatial derivatives at the wall are right derivatives. In the derivative
with respect to $\alpha$, the reference diffusivity $a_0$, and hence the
function $\chi_{\dt}$, are held fixed.
\end{lemma}

The proof is given in Appendix~\ref{app:lemma-proofs}.
We now compare the frozen corrector increment with the increment of
the numerical chain.

\begin{lemma}[Corrector along the numerical chain]
\label{lem:split-corrector-perturbation}
Let $\Dc$ be bounded, uniformly positive and Lipschitz, let $\vc$ be
bounded, and set $a_0=\Dc(0)$. For the Lie step
\eqref{eq:drift-Lie}, we have
\begin{equation}\label{eq:split-corrector-perturbation}
 |(\Rh-\Sh^{a_0})\chi_{\dt}(\xc)|
 \le C\dt^{\nofrac{3}{2}}\mathbbm{1}_{\{\xc>0\}}\,\ee^{-\nofrac{c\xc}{\sqrt {\dt}}},
 \qquad 0<\dt\le1.
\end{equation}
\end{lemma}

\begin{proof}
At $\xc=0$, the drift substep is skipped and the diffusivity is $\Dc(0)$,
so the two operators agree. For $\xc>0$, we put $\zc=\Psih(\xc)$ and
separate the two changes,
\begin{align*}
 (\Rh-\Sh^{a_0})\chi_{\dt}(\xc)
=\bigl(\Sh^{\Dc(\zc)}\chi_{\dt}(\zc)-\Sh^{a_0}\chi_{\dt}(\zc)\bigr)+\bigl(\Sh^{a_0}\chi_{\dt}(\zc)-\Sh^{a_0}\chi_{\dt}(\xc)\bigr).
\end{align*}
For the first difference, the diffusivity derivative bound and the
Lipschitz continuity of $\Dc$ give
\begin{align*}
 \bigl|\Sh^{\Dc(\zc)}\chi_{\dt}(\zc)-\Sh^{a_0}\chi_{\dt}(\zc)\bigr|
 \le C\dt|\Dc(\zc)-\Dc(0)|\,\ee^{-\nofrac{c\zc}{\sqrt {\dt}}}
 \le C\dt^{\nofrac{3}{2}}\,\ee^{-\nofrac{c\zc}{2\sqrt {\dt}}}.
\end{align*}
For the second difference, we use
$|\zc-\xc|\le \dt\|\vc\|_\infty$, which also holds when the Euler update is
reflected. The first spatial derivative bound yields
\begin{align*}
 \bigl|\Sh^{a_0}\chi_{\dt}(\zc)-\Sh^{a_0}\chi_{\dt}(\xc)\bigr|
 \le C\dt^{\nofrac{3}{2}}
 \ee^{-\nofrac{c(\xc-\dt\|\vc\|_\infty)^+}{\sqrt {\dt}}}.
\end{align*}
Since $\dt\le1$, changing the constants bounds both expressions by
$C\dt^{\nofrac{3}{2}}\,\ee^{-\nofrac{c\xc}{\sqrt {\dt}}}$. This proves
\eqref{eq:split-corrector-perturbation}.
\end{proof}

We now combine the frozen-step expansion with the corrector equation.

\begin{lemma}[Corrected one-step defect]
\label{lem:general-lie-corrected-defect}
Under \cref{ass:lie}(a), let $f\in C_b^4([0,\infty))$
satisfy \eqref{eq:sticky_generator_domain}, and set
$a_0=\Dc(0)$, $c_f=\vc(0)f'(0)$, and $V=\|\vc\|_\infty$.
For the corrector in \cref{lem:split-discrete-corrector}, we have
\begin{equation}\label{eq:general-lie-corrected-defect}
 \Rh f-f-\dt\Lc f=c_f(\Rh-I)\chi_{\dt}+\rho_{\dt}^f,
\end{equation}
where, for some $q>0$,
\begin{equation}\label{eq:general-lie-remainder}
 |\rho_{\dt}^f(\xc)|\le C_f\bigl[
 \dt^2+\dt^{\nofrac{3}{2}}\mathbbm{1}_{\{\xc>0\}}\,\ee^{-\nofrac{q\xc}{\sqrt {\dt}}}
       +\dt\,\mathbbm{1}_{\{0<\xc\le V\dt\}}\bigr].
\end{equation}
The constants are independent of $\dt\in(0,1]$ and $\xc\ge0$.
Moreover, $q$ can be chosen independently of $f$, and
$C_f\le C\|f\|_{C_b^4}$, with $C$ depending only on the model bounds.
\end{lemma}

\begin{proof}
We first identify the occupation contribution and then compare it with
the right-hand side of the corrector equation. We write
$\zc=\Psih(\xc)$ and $a=\Dc(\zc)$. If $\xc>0$, the frozen expansion gives
\begin{align*}
 \Rh f(\xc)=f(\zc)+\dt a f''(\zc)+a\gamma_fH_{\dt}^a(\zc)+\Order{\dt^2}.
\end{align*}
The displacement satisfies $|\zc-\xc|\le V\dt$, whether or not reflection
occurs. When $\xc+\dt \vc(\xc)\ge0$, Taylor's formula therefore gives
$f(\zc)-f(\xc)-\dt \vc(\xc)f'(\xc)=\Order{\dt^2}$. A negative value of $\xc+\dt\vc(\xc)$ can occur only
for $0<\xc\le V\dt$, and in this interval the same difference is bounded by
$C_f\dt$. Also, we have
\begin{align*}
 |\dt\Dc(\zc)f''(\zc)-\dt\Dc(\xc)f''(\xc)|\le C_f\dt^2.
\end{align*}
It follows that, for $\xc>0$, we have
\begin{equation}\label{eq:uncorrected-positive-defect}
 \Rh f(\xc)-f(\xc)-\dt\Lc f(\xc)=a\gamma_fH_{\dt}^a(\zc)+\widehat\rho_{\dt}^f(\xc),
 \quad
 |\widehat\rho_{\dt}^f(\xc)|\le C_f
          \bigl(\dt^2+\dt\,\mathbbm{1}_{\{0<\xc\le V\dt\}}\bigr).
\end{equation}
Compatibility gives $a_0\gamma_f=c_f$. At $\xc=0$, we have $\zc=0$,
$a=a_0$, and then $\Lc f(0)=a_0f''(0)+c_f$. Therefore,  the same frozen expansion gives
\begin{equation}\label{eq:uncorrected-atom-defect}
 \Rh f(0)-f(0)-\dt\Lc f(0)
       =c_f\bigl(H_{\dt}^{a_0}(0)-\dt\bigr)+\Order{\dt^2}.
\end{equation}
Thus the wall term already has the desired form.

For $\xc>0$, we compare $aH_{\dt}^a(\zc)$ with $a_0H_{\dt}^{a_0}(\xc)$.
By \eqref{eq:split-H-a-derivative} and the hitting bound,
\begin{align*}
 |\Dc(\zc)H_{\dt}^{\Dc(\zc)}(\zc)-a_0H_{\dt}^{a_0}(\zc)|
 \le \operatorname{Lip}(\Dc)\,\dt\zc \ee^{-\nofrac{\zc^2}{4d^*\dt}}.
\end{align*}
On the other hand, \eqref{eq:occupation-spatial-derivative} yields
\begin{align*}
 |H_{\dt}^{a_0}(\zc)-H_{\dt}^{a_0}(\xc)|
 \le CV\dt^{\nofrac{3}{2}}
       \ee^{-\nofrac{[(\xc-V\dt)^+]^2}{4d^*\dt}}.
\end{align*}
Since $|\zc-\xc|\le V\dt$ and $\dt\le1$, both
right-hand sides are bounded by
$C\dt^{\nofrac{3}{2}}\,\ee^{-\nofrac{q\xc}{\sqrt {\dt}}}$ after choosing a fixed $q>0$ and
adjusting $C$.
For the first one, we use
$\zc \ee^{-\nofrac{\zc^2}{4d^*\dt}}\le C\sqrt {\dt}\,\ee^{-\nofrac{q\zc}{\sqrt {\dt}}}$.
Combining these comparisons with
\eqref{eq:uncorrected-positive-defect}--\eqref{eq:uncorrected-atom-defect},
we obtain
\begin{equation}\label{eq:raw-signed-boundary-defect}
 \Rh f-f-\dt\Lc f
   =c_f\bigl(H_{\dt}^{a_0}-\dt\,e_0\bigr)
       +\widetilde\rho_{\dt}^f,
\end{equation}
where $\widetilde\rho_{\dt}^f$ satisfies \eqref{eq:general-lie-remainder}.
The corrector equation replaces the expression in parentheses by
$(\Sh^{a_0}-I)\chi_{\dt}$. Finally,
\cref{lem:split-corrector-perturbation} allows us to replace
$\Sh^{a_0}$ by $\Rh$ at a cost of
$C\dt^{\nofrac{3}{2}}\mathbbm{1}_{\{\xc>0\}}\,\ee^{-\nofrac{q\xc}{\sqrt {\dt}}}$.
\end{proof}
\begin{proof}[Proof of \cref{thm:general-lie-order}]
We apply \cref{lem:general-lie-corrected-defect} to the backward solution. Let $\t_k=k\dt$ and
set
\begin{align*}
 c_k = \vc(0)\,\uu_\xc(\t_{k+1},0),\qquad 0\le k<N.
\end{align*}
A Taylor expansion backwards from $\t_{k+1}$ gives
\begin{align*}
 \uu(\t_{k+1},\xc)-\uu(\t_k,\xc)
       =\dt\uu_\t(\t_{k+1},\xc)+\Order{\dt^2}
\end{align*}
uniformly in $k$ and $\xc$. Since $\uu_\t+\Lc \uu=0$, the terms of order $\dt$
cancel. \Cref{lem:general-lie-corrected-defect} therefore gives
\begin{equation}\label{eq:backward-corrected-increment}
 \Rh\uu(\t_{k+1},\cdot)-\uu(\t_k,\cdot)
       =c_k(\Rh-I)\chi_{\dt}+\rho_k,
\end{equation}
where each $\rho_k$ satisfies \eqref{eq:general-lie-remainder} with
the same constant. The time expansion contributes only another
uniform $\Order{\dt^2}$ term.
We sum \eqref{eq:backward-corrected-increment} along the numerical
chain. Conditional expectation and $\uu(T,\cdot)=\phitest$ give
\begin{align*}
 \E_{\xc_0}\phitest(\Y_N)-\E_{\xc_0}\phitest(\X_T)
   &=\sum_{k=0}^{N-1}c_k
          \E[(\Rh-I)\chi_{\dt}(\Y_k)]
       +\sum_{k=0}^{N-1}\E\rho_k(\Y_k).
\end{align*}
We keep the sign in the first sum. If
$m_k=\E\chi_{\dt}(\Y_k)$, then
$\E[(\Rh-I)\chi_{\dt}(\Y_k)]=m_{k+1}-m_k$. 
Thus summation by parts gives
\begin{equation}\label{eq:corrector-summation-by-parts}
 \sum_{k=0}^{N-1}c_k(m_{k+1}-m_k)
   =c_{N-1}m_N-c_0m_0
       +\sum_{k=1}^{N-1}(c_{k-1}-c_k)m_k.
\end{equation}
At the wall, $\uu_\t=-a_0\uu_\xc/\beta$ by compatibility and the
backward equation. This holds through the terminal time, giving
\begin{align*}
 c_k=-\frac{\beta\vc(0)}{a_0}\,\uu_\t(\t_{k+1},0),\qquad
 \sum_{k=1}^{N-1}|c_k-c_{k-1}|
 \le \frac{\beta|\vc(0)|}{a_0}\,T\,\|\uu_{\t\t}\|_\infty .
\end{align*}
The endpoint coefficients are bounded by
$|\vc(0)|\|\uu_\xc\|_\infty$.
Since $|m_k|\le\|\chi_{\dt}\|_\infty\le C\dt$, equation
\eqref{eq:corrector-summation-by-parts} is bounded in absolute value
by $C_T\dt$.
We can now take absolute values in the remainder sum.
\Cref{lem:numerical-occupation}, applied with $K=V$, gives
\begin{align*}
 \sum_{k=0}^{N-1}\E|\rho_k(\Y_k)|
 &\le C\bigl[
 N\dt^2+\dt^{\nofrac{3}{2}}\bigl(1+\nofrac{T}{\sqrt {\dt}}\bigr)
                  +\dt(1+T)\bigr]\le C_T\dt.
\end{align*}
The occupation estimates include the initial observation, so this
bound is uniform over all $\xc_0\ge0$, including $\xc_0=0$.
Together with the estimate for the corrector sum, this proves
\eqref{eq:general-lie-global}.
\end{proof}

\begin{remark}[Zero It\^o drift at the wall]\label{rem:sticky-zero-ito-wall}
Under \cref{ass:lie}, suppose in
addition that $\vc(0)=\bc(0)+\Dc'(0)=0$. The boundary condition then
reduces to $f'(0)=\beta f''(0)$, the compatibility condition for every
frozen zero-drift sticky semigroup. For compatible
$f\in C_b^4([0,\infty))$, the occupation term
in~\eqref{eq:split-general-defect} vanishes, and the usual one-step
estimate
\begin{align*}
 \|\Rh\uu(\t+\dt,\cdot)-\uu(\t,\cdot)\|_\infty\le C\dt^2
\end{align*}
holds for $\dt\|\vc'\|_\infty<1$. Summing over $T/\dt$ steps gives the
first-order global bound
directly, without the corrector; the details are in
Section~\SMdefect{} of the supplementary material.
With no flux drift ($\bc\equiv0$), the condition still
requires $\Dc'(0)=0$.
\end{remark}

\subsection{The local error near the wall}
\label{subsec:local-error-wall}

The role of the corrector can also be seen directly from the local error.
Let $f\in C_b^4([0,\infty))$ satisfy
\eqref{eq:sticky_generator_domain}, and set
$a_0=\Dc(0)$ and $c_f=\vc(0)f'(0)=a_0\gamma_f$.
At the wall, the drift substep is absent.
Since $ H_{\dt}^a(0)=\dt-(\nofrac{4\sqrt a}{3\beta\sqrt\pi})\dt^{\nofrac{3}{2}}+\Order{\dt^2}$, 
 \cref{lem:frozen-identity} gives
\begin{equation}\label{eq:wall-defect}
 \Rh f(0)-f(0)-\dt\Lc f(0)
 = -\frac{4\sqrt{a_0}\,c_f}{3\beta\sqrt\pi}\,\dt^{\nofrac{3}{2}}+\Order{\dt^2}.
\end{equation}
The error is larger at a positive point in the boundary layer. To see
its size, we take $\Dc\equiv a$ and $\xc=\zeta\sqrt {\dt}$ with fixed $\zeta>0$, and define
\begin{align*}
 \Theta_a(\zeta)=\int_0^1\erfc
                   \bigl(\nofrac{\zeta}{\sqrt{4as}}\bigr)\,\dint s.
\end{align*}
The first-hitting decomposition and $\mu_{s}^{a}(0)=1+\Order{\sqrt s}$ yield $ H_{\dt}^a(\zeta\sqrt {\dt})=\dt\Theta_a(\zeta)+\Order{\dt^{\nofrac{3}{2}}}$.
The drift displacement changes this expression by $\Order{\dt^{\nofrac{3}{2}}}$, by
\eqref{eq:occupation-spatial-derivative}. We therefore have
\begin{equation}\label{eq:positive-layer-defect}
 \Rh f(\zeta\sqrt {\dt})-f(\zeta\sqrt {\dt})-\dt\Lc f(\zeta\sqrt {\dt})
    =c_f\dt\Theta_a(\zeta)+\Order{\dt^{\nofrac{3}{2}}}.
\end{equation}
For $c_f\ne0$, the leading error in this layer has order $\dt$.
Averaged against a smooth law
$\p(\xc)\,\dint\xc+\P\delta_0(\diff\xc)$ with $\P=\beta\p(0)$, the
leading contribution of the positive layer cancels that of the wall.
Section~\SMdefect{} of the supplementary material gives this
calculation, together with the count of visits to the wall.

\subsection{An exact step with constant drift}
\label{subsec:driftstep}

When the drift~$\bc$ and the diffusivity~$\Dc$ are constant, no splitting is
needed, because the step of \cref{sec:exactstep} extends to this case.
For a step of length~$\dt$ from~$\yc \ge 0$, let
$\W_s = \yc + \bc\,s + \sqrt{2\Dc}\,\B_s$ be the free path, with~$\B$ a
standard Brownian motion, and write
\begin{equation}
  \W = \W_{\dt}, \qquad
  \M = \min_{0\le s\le\dt} \W_s
  \label{eq:drift-WM}
\end{equation}
for its endpoint and its minimum.  The path touches the wall
when~$\M \le 0$, and $\W - \min(\M,0)$ is then the endpoint of the path
reflected at the wall.

\begin{proposition}
  \label{prop:driftstep}
  Let~$\Dc,\beta,\dt > 0$, $\bc \in \Rset$ and~$\yc \ge 0$, and
  let~$\Eta$ be exponential with mean~$\beta$, independent of the
  free path.  Then
  \begin{equation}
    x^* =
    \begin{cases}
      \W, & \M > 0, \\
      (\W - \M - \Eta)^+, & \M \le 0,
    \end{cases}
    \label{eq:driftstep}
  \end{equation}
  has the law of~$\X_{\dt}$ started at~$\yc$, where~$\X$ is the sticky
  diffusion of \cref{sec:drift} with constant coefficients, that is,
  with generator $\Lc f = \Dc f'' + \bc f'$ and boundary
  condition~\eqref{eq:sticky_generator_domain}.
\end{proposition}

\begin{proof}
Let $\X$ be a driftless weak solution of \eqref{eq:sticky-sde}
started at~$\yc$, with driving Brownian motion $\B$.
Write $\mathsf{P}$ for their joint law on $[0,\dt]$.
Following the change of measure in the proof of \citet[Theorem~3]{Karatzas2011}, define the tilted law
$\mathsf{Q}$ by
\begin{align*}
  \frac{\diff\mathsf{Q}}{\diff\mathsf{P}}=\Lambda_{\dt}
  =\exp\left(\frac{\bc}{\sqrt{2\Dc}}\,\B_{\dt}
              -\frac{\bc^2\dt}{4\Dc}\right).
\end{align*}
Under the tilted law, $\B_s-\bc s/\sqrt{2\Dc}$ is a Brownian
motion. Substitution
in \eqref{eq:sticky-sde} adds the bulk drift
$\bc\,\mathbbm{1}_{\{\X_s>0\}}\,\dint s$ and preserves the wall drift
$\Dc/\beta$.

Let $\mathcal G_{\dt}=\sigma(\B_s:0\le s\le\dt)$.
Since $\Lambda_{\dt}$ is a positive function of $\B_{\dt}$, it is
$\mathcal G_{\dt}$-measurable. For every bounded Borel function $f$,
the conditional change-of-measure formula gives
\begin{align*}
  \E_{\mathsf{Q}}[f(\X_{\dt})\given\mathcal G_{\dt}]
  =\frac{\E_{\mathsf{P}}[\Lambda_{\dt}f(\X_{\dt})\given\mathcal G_{\dt}]}
        {\E_{\mathsf{P}}[\Lambda_{\dt}\given\mathcal G_{\dt}]}
  =\E_{\mathsf{P}}[f(\X_{\dt})\given\mathcal G_{\dt}].
\end{align*}
The factor $\Lambda_{\dt}$ cancels, so the conditional law of the
endpoint given the original path of~$\B$ is the same under both laws.

The free path $\yc+\sqrt{2\Dc}\,\B_s$ now has drift~$\bc$. From any
$\yc\ge0$ the general-start conditional kernel of
\citet[Eq.~(1.4)]{Hajri2017} keeps the free endpoint before first
contact. After contact it gives $(\W-\M-\Eta)^+$, where the
exponential pull-back $\Eta$ has mean~$\beta$ in our normalization.
This gives \eqref{eq:driftstep}.
\end{proof}
Section~\SMdrift{} of the supplementary material gives an independent
derivation from the transition formula of \citet{Peskir2014}.

To turn \eqref{eq:driftstep} into an algorithm we must sample the
pair~$(\W,\M)$. The endpoint~$\W$ is Gaussian with mean~$\yc+\bc\,\dt$
and variance~$2\Dc\dt$. Given the two endpoints $\yc$ and~$\W$ of the
path, its minimum has the same law for every constant drift,
\begin{equation}
  \Prob(\M \le m \given \W) =
  \exp\bigl(-\nofrac{(\yc - m)(\W - m)}{\Dc\dt}\bigr),
  \qquad m \le \min(\yc,\W).
  \label{eq:drift-bridge}
\end{equation}
For $\yc>0$ and $\W>0$, setting $m=0$ recovers the contact
test~\eqref{eq:touch}; if $\yc=0$ or $\W\le0$ then $\M\le0$ and
contact is certain.
Setting the right-hand side of~\eqref{eq:drift-bridge} equal to a
uniform random variable~$U$ on $(0,1)$ and solving the quadratic
equation for~$m$ gives
\begin{align*}
  \M = \tfrac12\bigl(\yc + \W
      - \sqrt{(\yc - \W)^2 - 4\Dc\dt\,\log U}\bigr).
\end{align*}
\Cref{alg:driftstep} draws $\W$ and~$\M$ in this way and then
applies~\eqref{eq:driftstep}. It uses
one Gaussian, one uniform and at most one exponential random variable;
compared with \cref{alg:step}, a logarithm and a square root take the
place of the exponential in the contact test.

\begin{algorithm}
  \caption{One exact sticky step of length~$\dt$ with constant
    drift~$\bc$.}
  \label{alg:driftstep}
  \begin{algorithmic}[1]
    \Require position~$\yc \ge 0$, with~$\yc = 0$ meaning ``at the wall''
    \State $\W \gets \yc + \bc\,\dt + \sqrt{2\Dc\dt}\,\xi$,
      \quad $\xi \sim \mathcal{N}(0,1)$
    \State $\M \gets \tfrac12\Bigl(\yc + \W
      - \sqrt{(\yc - \W)^2 - 4\Dc\dt\,\log U}\Bigr)$,
      \quad $U \sim \mathcal{U}(0,1)$
    \If{$\M > 0$}
      \State $\xc \gets \W$ \Comment{the path did not touch the wall}
    \Else
      \State $\Eta \sim \text{Exp}(\text{mean } \beta)$
      \State $\xc \gets \max(\W - \M - \Eta,\, 0)$
        \Comment{reflected endpoint, pulled back}
    \EndIf
    \State \Return $\xc$
  \end{algorithmic}
\end{algorithm}

Without drift the minimum itself is not needed. Conditional on contact,
the reflected endpoint $\W-\M$ and the folded endpoint $\abs{\W}$ then
have the same distribution, which is why \cref{alg:step} samples only
the contact event and folds the endpoint. With drift the two
distributions differ, and the minimum must be drawn.

\Cref{alg:driftstep} also suggests an alternative to \cref{alg:split}
for variable coefficients, which we call the \emph{jointly frozen
step}: take one step of \cref{alg:driftstep} with the drift and the
diffusivity frozen at their values $\vc(\yc)$ and~$\Dc(\yc)$ at the
start of the step, with no separate drift update. For constant
coefficients on the half-line this step is exact, whereas Lie splitting
has a splitting error when the drift is nonzero.
\Cref{thm:general-lie-order} does not cover the jointly frozen step;
we compare the two schemes numerically in \cref{sec:numerics}.

\section{Numerical experiments}
\label{sec:numerics}

For $T=N\dt$, we measure the signed weak error
\begin{align*}
  e_{\dt}=\E_{\xc_0}[\phitest(\Y_N)]-\E_{\xc_0}[\phitest(\X_T)],
\end{align*}
where the wall probability corresponds to the wall
indicator~$\phitest=\mathbbm{1}_{\{0\}}$. We estimate it by sampling,
with $4\times10^6$ particles and standard errors of about
$(1\text{--}5)\times10^{-4}$, or, where the transition operator of a
scheme is explicit, we compute it on a spatial grid without sampling.
The error plots show absolute values. In all the experiments $T=1$,
and $\Dc=\beta=1$ unless stated otherwise.
Section~\SMnumerics{} of the supplementary material gives the details
of each experiment.

We report the rate of convergence in two ways. A \emph{fitted slope} is
the slope of a least-squares fit of
$\log|e_{\dt}|$ against $\log\dt$, over the time steps $\dt<1$ at
which $|e_{\dt}|$ exceeds three times its standard error.
The \emph{local order}
$\log_2|e_{2\dt}/e_{\dt}|$ is the slope of the error curve between two
successive time steps, $2\dt$ and~$\dt$. Here ``local'' refers to the
range of time steps, and not to the error of a single step. Both
describe the range of
time steps shown, and are not claims about the limit $\dt\to0$.

\begin{figure}
  \centering
  \includegraphics[width=0.9\textwidth]{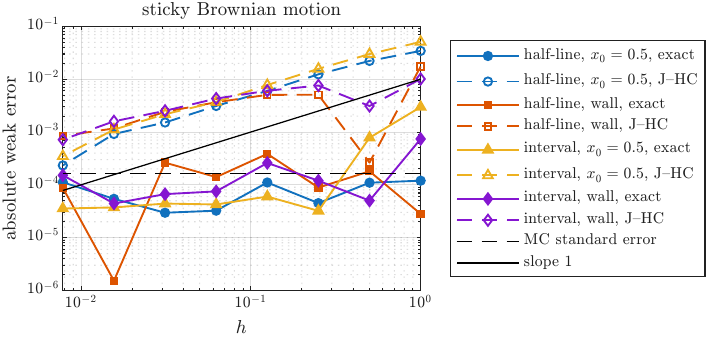}
  \caption{Weak error for sticky Brownian motion with $\Dc=\beta=T=1$
    and $\phitest(\xc)=\ee^{-\xc}$, started at~$\xc_0=0.5$ or at the
    wall, on the half-line and on~$[0,2]$ with a reflecting far wall.
    The exact step (\cref{alg:step}, filled symbols, solid lines) is
    compared with J--HC \citep{Jiang2026} (open symbols, dashed lines), with the same color
    and marker for the same case. On the half-line the exact step has
    no discretization error; on the interval the only error comes from
    the far wall.}
  \label{fig:sbm}
\end{figure}

\begin{figure}
  \centering
  \includegraphics[width=\textwidth]{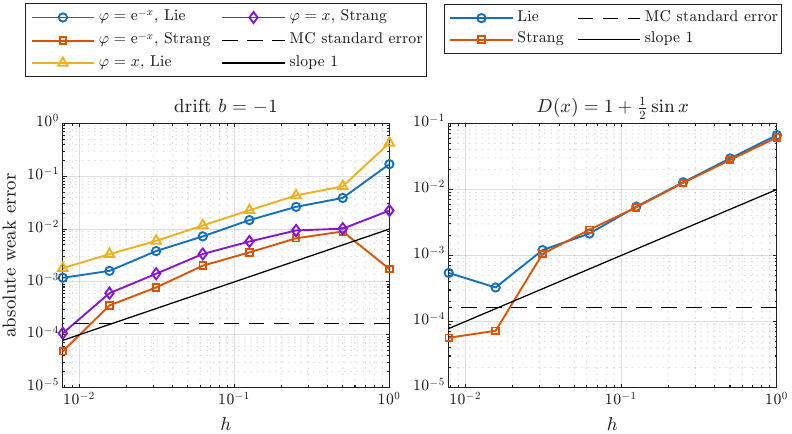}
  \caption{Weak error of Lie and Strang splitting (\cref{alg:split}),
    with $\beta=T=1$ and $\xc_0=0.5$. Left: constant drift~$\bc=-1$
    toward the wall on the half-line, with $\Dc=1$, for two test
    functions. For $\ee^{-\xc}$ the two splittings have similar fitted
    slopes, and the Strang error is the smaller one. Right: variable
    diffusivity~$\Dc(\xc) = 1 + \tfrac12\sin\xc$ and no flux drift
    ($\bc=0$) on~$[0,3]$, with $\phitest = \ee^{-\xc}$. The two error
    curves are nearly parallel; the Strang error reaches the level of
    the sampling error for $\dt\le2^{-6}$.}
  \label{fig:splitting}
\end{figure}

\begin{figure}
  \centering
  \includegraphics[width=\textwidth]{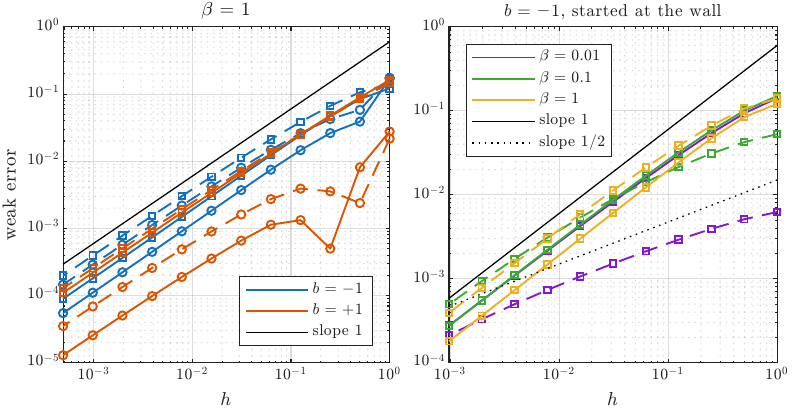}
  \caption{Weak error of Lie splitting with constant drift
    and~$\Dc = 1$ on the half-line, $T = 1$, computed without sampling.
    Left: $\beta = 1$, drift~$\bc = -1$ and~$\bc = +1$, for
    $\phitest = \ee^{-\xc}$ (solid) and the wall probability (dashed),
    started at the wall (squares) or at~$\xc_0 = 0.5$ (circles).  Right:
    $\bc = -1$, started at the wall, for three values of the stickiness
    length~$\beta$, with the same line styles. The black lines have
    slope one (solid) and one half (dotted).}
  \label{fig:lie}
\end{figure}

\begin{figure}
  \centering
  \includegraphics[width=\textwidth]{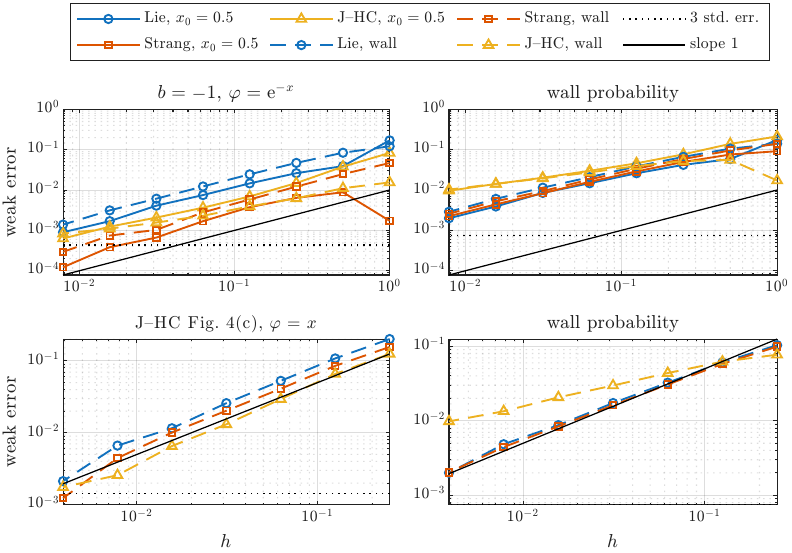}
  \caption{Lie and Strang splitting compared with the scheme of
    \citet{Jiang2026} for general coefficients (their Algorithm~2),
    with $T=1$ and $4\times10^6$ particles. The top row shows constant
    drift $\bc=-1$ with $\Dc=\beta=1$ on the half-line; solid curves
    start at $\xc_0=0.5$ and dashed curves at the wall. The bottom row
    shows case 4(c) of \citet{Jiang2026}, started at the wall on $[0,4]$
    with reflection at $4$. Left panels show errors in the mean of
    $\ee^{-\X_T}$ or $\X_T$, and right panels show errors in the wall
    probability. Dotted lines mark three times a typical standard error.
    The cases of variable diffusivity and 4(a) are in
    Fig.~\SMfigjhc{} of the supplementary material.}
  \label{fig:jhcdrift}
\end{figure}

The main findings are the following.
\begin{enumerate}
\item On the half-line the exact step has no discretization error: its
  errors are at the level of the sampling error for every time step,
  including a single step of length~$T$ (\cref{fig:sbm}). The same
  holds for the exact drift step with constant drift.
\item For a compatible test function the local order of Lie splitting
  approaches one, consistent with \cref{thm:general-lie-order}. For
  test functions that the theorem does not
  cover, its fitted slopes are between $0.88$ and $1.18$
  (\cref{fig:splitting}).
\item For the wall probability, which the theorem does not cover, the
  local order of Lie splitting approaches one at $\beta=1$, for either
  sign of a constant drift. For smaller~$\beta$ the local order is lower
  when the time step is above~$\beta^2/\Dc$
  (\cref{fig:lie}).
\item For J--HC, for a start at the wall, the local order of the wall
  probability approaches one half without drift, and its fitted slopes are
  near one half or below in three of our four cases with general
  coefficients (\cref{tab:jhc-slopes}). For smooth test functions
  neither scheme is consistently the more accurate
  (\cref{fig:jhcdrift}).
\item Strang splitting has a smaller error than Lie splitting with
  constant drift, but its fitted slopes are no higher. The jointly frozen
  step shows no consistent advantage over Lie splitting for variable
  coefficients. For the wall probability, the errors of the lattice
  walk are consistent with a bias of first order in the grid spacing.
\end{enumerate}

\paragraph{The exact steps.}
In \cref{fig:sbm} the error of the exact step (\cref{alg:step}) on the
half-line is at the level of the
sampling error for every~$\dt$, including a
single step of length~$T$, whether the particle is started in the bulk
or at the wall. The same holds for the wall probability
(Fig.~\SMfigcost{} of the supplementary material).
On~$[0,2]$ the only error comes from treating the far wall by
reflection after the sticky step; it is at the level of the sampling
error for $\dt \le 0.25$.
With constant drift the exact drift step (\cref{alg:driftstep}) behaves
in the same way (Fig.~\SMfigfrozen{} of the supplementary material),
and it removes most of the bias of Lie splitting in the stationary wall
fraction: on~$[0,2]$ with~$\bc=-1$ and~$\dt=1/16$ the error falls
from~$-0.020$ to~$-0.0014$, and what remains comes from the far wall.
For variable coefficients the step is applied with the coefficients
frozen at the start of the step, which is the jointly frozen step of
\cref{subsec:driftstep}, and our examples show no consistent advantage
over Lie splitting.

\paragraph{Lie and Strang splitting.}
We first take a test function that \cref{thm:general-lie-order} covers.
With constant drift $\bc=2$ and $\Dc=\beta=1$ the function
$\ee^{-\xc}$ is compatible, and the local order of Lie splitting,
computed on a grid, increases toward one: at $\dt=1/256$ it is $0.97$
from the wall and $0.90$ from $\xc_0=0.5$.
The other experiments are outside the hypotheses of the theorem: the
test function is not compatible or is the wall indicator, there is a
reflecting far wall, or the scheme is not Lie splitting.
In \cref{fig:splitting}, the fitted slopes of Lie splitting with
constant drift $\bc=-1$ toward the wall are $0.90$ for $\ee^{-\xc}$ and
$0.88$ for $\phitest=\xc$, and the slope with the variable diffusivity
$\Dc(\xc)=1+\tfrac12\sin\xc$ is $1.18$.
The slopes of Strang splitting are $0.88$, $0.72$ and $1.18$, in the
same order, and with constant drift its error is the smaller one.
With constant drift the Euler drift update is exact, and on the whole
line the drift and diffusion steps commute, so the splitting error comes
entirely from the wall.

\paragraph{The wall probability.}
With constant coefficients the errors of Lie splitting can be computed
on a grid without sampling (\cref{fig:lie}).
At $\beta=1$ the local order for the wall probability approaches one
for either sign of the drift and from either start: on the finest
steps, at $\dt=2^{-11}$, it is $0.99$ from the wall for both signs.
It does so more slowly than for a smooth test function: from the wall
with $\bc=-1$ it is $0.86$ at $\dt=2^{-4}$, where that
for $\ee^{-\xc}$ is already $0.99$.
For J--HC without drift the same calculation gives a local order that
approaches one half: from the wall it is $0.49$ at $\dt=2^{-14}$, where
that for $\ee^{-\xc}$ is $0.99$.
For smaller~$\beta$ the local order of Lie splitting depends on the time
step relative to~$\beta^2/\Dc$, the scale of the wall probability
\eqref{eq:stay} of a particle started at the wall. For $\beta=0.1$ it
rises from $0.45$ at $\dt=2^{-2}$ to $0.91$ at $\dt=2^{-10}$, as the
steps pass below this scale. For $\beta=0.01$ even the finest step is
about ten times~$\beta^2/\Dc$, and the local order is $0.63$.

\begin{table}
  \centering
  \begin{tabular}{llcc}
    \hline
    case & start & Lie & J--HC \\
    \hline
    drift $\bc=-1$ & wall & $0.87$ & $0.43$ \\
                   & $\xc_0 = 0.5$ & $0.82$ & $0.63$ \\
    $\Dc(\xc) = 1 + \tfrac12\sin\xc$ & wall & -- & $0.26$ \\
                   & $\xc_0 = 0.5$ & -- & $0.47$ \\
    case 4(c) & wall & $0.94$ & $0.52$ \\
    case 4(a) & wall & $0.78$ & $0.85$ \\
    \hline
  \end{tabular}
  \caption{Fitted slopes for the wall probability in the comparison
    with J--HC for general coefficients (\cref{fig:jhcdrift}, and
    Fig.~\SMfigjhc{} of the supplementary material). A dash marks
    errors too close to the sampling error for a reliable fit. In case
    4(a) the fit is over the four common steps from $1/32$ to $1/256$;
    the text gives the slopes over finer steps.}
  \label{tab:jhc-slopes}
\end{table}

\paragraph{Comparison with J--HC.}
Without drift (\cref{fig:sbm}), the error of J--HC for $\ee^{-\xc}$ on
the half-line has a fitted slope of $0.94$ from the bulk and $0.57$
from the wall. The lower value is partly due to a change of sign of the
error at coarse steps; under refinement the local order approaches one from
either start.
For general coefficients we compare Lie and Strang splitting with
Algorithm~2 of \citet{Jiang2026} in four cases: the constant drift and the variable
diffusivity of \cref{fig:splitting}, and the cases of their
Figures~4(a) and~4(c), in which both the drift and the diffusivity vary.
For smooth test functions, neither Lie splitting nor J--HC is
consistently the more accurate (\cref{fig:jhcdrift}): at $\dt=1/16$
from $\xc_0=0.5$, the error
for $\ee^{-\xc}$ is $0.0036$ for J--HC and $0.0075$ for Lie with
constant drift, and $0.0092$ and $0.0024$ with variable diffusivity.
For the wall probability, the fitted
slopes of J--HC for a start at the wall are near one half or below in
three of the four cases,
whereas those of Lie splitting are between $0.8$ and $1$ when the fit is
reliable (\cref{tab:jhc-slopes}), and those of Strang splitting are
close to them.
The difference is specific to the wall probability: for the mean
position in case 4(c), both schemes have a fitted slope of $1.07$.
In the fourth case, 4(a), the jump probability of J--HC falls outside
$[0,1]$ at the three coarsest steps, $\dt=1/4$, $1/8$ and $1/16$, and we
omit them for that scheme (Section~\SMnumerics{} of the supplementary
material). The slopes of all the schemes rise under
refinement: over the steps from $1/128$ to $1/2048$ used by
\citet[Sec.~4.5]{Jiang2026}, the wall-probability slopes are $0.91$,
$0.95$ and $0.98$ for Lie, Strang and J--HC.
Our method and J--HC cost about the same per step in our
implementations, within a factor of about $1.5$ either way.

\paragraph{Comparison with the lattice walk.}
For the wall probability, the errors of the lattice walk of
\citet{BouRabee2020} are consistent
with a half-cell bias of first order in the grid spacing~$\dx$, that is, of order
one half in the mean number of jumps.
On $[0,L]$ the stationary wall fraction of the walk is
$(\beta+\dx/2)/(\beta+L)$, compared with $\beta/(\beta+L)$ for the
diffusion, which suggests a half-cell contribution $\dx\,\p(T,0)/2$ to
the wall-probability error at finite time.
On the half-line the measured errors are within about $10\%$ of this
prediction (Fig.~\SMfigcost{} of the
supplementary material).

\FloatBarrier
\section{Conclusion}
\label{sec:conclusion}
A Gaussian endpoint, a contact test and an exponential pull-back
suffice to sample sticky Brownian motion at any prescribed time on the
half-line. With a constant drift the step remains exact if the minimum
of the path is sampled as well: the minimum gives the reflected
endpoint, and the pull-back keeps its mean~$\beta$. The exact drift step
also gives a reference law
against which to measure splitting error.

For variable coefficients we combined the exact step with an Euler
update for the It\^o drift, and proved that this Lie splitting has weak
order one on the half-line when the backward solution is smooth and
satisfies the boundary condition up to the final time. When the It\^o
drift at the wall is not zero, the local errors
at the wall and in the thin layer next to it are too large to be summed
in absolute value; the discrete
corrector shows that they largely cancel.

The theorem does not cover the wall probability. In our computations
with constant drift and $\beta=1$, its local order under Lie splitting
is close to one on the finest steps tested, for
both signs of the drift. Our evidence is limited at small~$\beta$:
the local order then depends on the time step relative to
$\beta^2/\Dc$, and the runs at $\beta=0.01$ do not resolve its limit.
For the scheme of \citet{Jiang2026} the local order of the wall
probability is
about one half without drift, and the fitted slopes are near one half
or below in three of our four comparisons; in the fourth, the slopes of
both schemes rise toward one under refinement. For smooth test
functions neither scheme is consistently the more accurate, and their
costs per step are comparable.

Strang splitting has a smaller error
than Lie splitting with constant drift, but its fitted slopes are no
higher. For the
lattice walk of \citet{BouRabee2020}, the errors in the wall
probability are consistent with a bias of first order in the grid
spacing.

The step extends to a flat wall in higher dimensions, with constant
diffusivity, when the noise along the wall is independent of the noise
normal to it. If tangential diffusion continues at the same rate on the wall,
the normal step is paired with independent tangential Gaussian
increments of variance $2\Dc\dt$. If the tangential diffusivity on the
wall is different, the tangential variance depends on the time that the
particle spends in the bulk during the step. For zero drift,
\citet[Algorithm~1]{MountFatkullin2026} sample the normal endpoint
jointly with the local time at the wall, which determines this bulk
time; Section~\SMhalfspace{} of the supplementary material uses their
draw to give an exact half-space step for any constant tangential
diffusivity on the wall.

Several questions remain open. A convergence rate for the wall
probability with general coefficients, and its dependence on~$\beta$,
will need an analysis that handles the discontinuous wall indicator.
Strang splitting and the jointly frozen step will each need their own
convergence proof. The theorem is for the half-line; an interval with a
reflecting far wall, as in several of our experiments, is not covered.
Finally, the step is for a flat wall, and curved walls remain to be
treated.

\section*{Acknowledgments}

We thank Miranda Holmes-Cerfon, Nimish Pujara, and Robert Argus for
helpful discussions. This work was supported in part by a grant of access
to OpenAI models through the ChatGPT for Academic Researchers program.
Access to Claude (Anthropic) for this research group was supported
through the Claude Team plan for scientists.

\section*{Use of generative AI}

We used ChatGPT for preliminary calculations and Anthropic's Claude
(Fable~5.1) to develop the exact step from the transition kernel and
formulate the splitting scheme. Claude (Fable~5.2) and OpenAI Codex (GPT-6)
helped us draft proofs for the exact drift step and review the
discrete-corrector argument for weak convergence. We also used AI assistance
to write and test MATLAB code, check the literature, and edit the
manuscript. We take responsibility for the mathematics, computations,
references, and text.

\appendix

\section{Proofs of the occupation and corrector lemmas}
\label{app:lemma-proofs}

We prove \cref{lem:numerical-occupation,lem:split-discrete-corrector},
with the notation and the standing assumptions of \cref{subsec:weakorder,subsec:proof}.
We write $\varepsilon=\sqrt{\dt}$, with $0<\dt\le1$, and
$\zc_k=\Psih(\Y_k)$ for the position after the drift substep.

\begin{proof}[Proof of \cref{lem:numerical-occupation}]
We first estimate a weighted occupation count at the points $\zc_k$.
For $\zeta\ge0$ and $\xc\ge0$, we set
\begin{align*}
 w_q(\zeta)=\min(\zeta,1)\,\ee^{-q\zeta},
 \qquad
 F_\varepsilon(\xc)=\frac{\varepsilon}{q}
       \left(1-\ee^{-\nofrac{q\xc}{\varepsilon}}\right).
\end{align*}
The function $F_\varepsilon$ is nonnegative, bounded by
$\nofrac{\varepsilon}{q}$, and satisfies
\begin{align*}
 F_\varepsilon'(\xc)=\ee^{-\nofrac{q\xc}{\varepsilon}},
 \qquad
 F_\varepsilon''(\xc)=-\frac{q}{\varepsilon}\,\ee^{-\nofrac{q\xc}{\varepsilon}}.
\end{align*}
For a frozen diffusivity $a\in[d_*,d^*]$, we write
\begin{align*}
 I_{\dt,q}^a(\yc)=\int_0^{\dt}
   \E_\yc\!\left[
     \ee^{-\nofrac{q\Z_s^a}{\varepsilon}}\mathbbm{1}_{\{\Z_s^a>0\}}\right]\dint s.
\end{align*}
Applying It\^o's formula to $F_\varepsilon(\Z_s^a)$, we obtain
\begin{equation}
 \Sh^aF_\varepsilon(\yc)-F_\varepsilon(\yc)
 =a\beta^{-1}H_{\dt}^a(\yc)
  -\frac{aq}{\varepsilon}I_{\dt,q}^a(\yc).
 \label{eq:occupation-barrier-identity}
\end{equation}
Here we use the semimartingale form of It\^o's formula, which applies to
$F_\varepsilon$ without a generator compatibility condition at zero.
We claim that
\begin{equation}
 I_{\dt,q}^a(\yc)\ge c_q \dt\,w_q(\nofrac{\yc}{\varepsilon}),
 \qquad a\in[d_*,d^*],\quad \yc\ge0.
 \label{eq:occupation-barrier-lower}
\end{equation}
To prove this claim, we retain only paths that have not yet reached the wall.
Their transition density is $\g_s^a(z-\yc)-\g_s^a(z+\yc)$. We integrate over
$s=\dt\tau$ with $\tau\in[\nofrac{1}{2},1]$ and $z=\yc+\varepsilon r$ with
$r\in[1,2]$. By writing $\zeta=\nofrac{\yc}{\varepsilon}$, we have
\begin{align*}
 \bigl[\g_s^a(z-\yc)-\g_s^a(z+\yc)\bigr]\dint z
 =\frac{\ee^{-\nofrac{r^2}{4a\tau}}}{\sqrt{4\pi a\tau}}
    \left(1-\ee^{-\nofrac{\zeta(\zeta+r)}{a\tau}}\right)\dint r.
\end{align*}
The first factor has a uniform positive lower bound on these intervals,
while
\begin{align*}
 1-\ee^{-\nofrac{\zeta(\zeta+r)}{a\tau}}
 \ge1-\ee^{-\nofrac{\zeta}{d^*}}
 \ge\left(1-\ee^{-\nofrac{1}{d^*}}\right)\min(\zeta,1).
\end{align*}
Moreover, we have $\ee^{-\nofrac{qz}{\varepsilon}}=\ee^{-q(\zeta+r)}\ge \ee^{-2q}\ee^{-q\zeta}$.
Integration proves \eqref{eq:occupation-barrier-lower}; at $\yc=0$ its
right-hand side is zero.
We now apply \eqref{eq:occupation-barrier-identity} conditionally on
$\Y_k$. Since $|\zc_k-\Y_k|\le V\dt$, $F_\varepsilon$ is one-Lipschitz, and
$H_{\dt}^a\le \dt$, we find
\begin{align*}
 \E[F_\varepsilon(\Y_{k+1})\given \Y_k]
       -F_\varepsilon(\Y_k)
 \le(V+\nofrac{d^*}{\beta})\dt
       -c_qd_*q\varepsilon\,
           w_q\bigl(\nofrac{\zc_k}{\varepsilon}\bigr).
\end{align*}
We sum over $k$ and use $0\le F_\varepsilon\le\nofrac{\varepsilon}{q}$ to obtain
\begin{equation}
 \sum_{k=0}^{N-1}\E\!\left[
   w_q\bigl(\nofrac{\zc_k}{\varepsilon}\bigr)\right]
 \le\frac{1}{c_qd_*q}
    \bigl[\nofrac{1}{q}+
       (V+\nofrac{d^*}{\beta})\,\nofrac{T}{\varepsilon}\bigr].
 \label{eq:postdrift-weighted-occupation}
\end{equation}

The weight $w_q$ vanishes at zero. To pass from
\eqref{eq:postdrift-weighted-occupation} to an estimate for strictly
positive visits, we use one more diffusion step and the kernel
\eqref{eq:frozen-positive-kernel}. Its sticky correction contributes at most $\nofrac{\varepsilon}{\beta q}$ to the
expectation of $\ee^{-\nofrac{q\Z_{\dt}^a}{\varepsilon}}\mathbbm{1}_{\{\Z_{\dt}^a>0\}}$, because
$0\le\mu_{\dt}^a(\yc+z)\le1$.
For the killed part, we put
\begin{align*}
 G_a(r)=\frac{1}{\sqrt{4\pi a}}\,\ee^{-\nofrac{r^2}{4a}},
 \qquad
 B_q^a(\zeta)=\int_0^\infty \ee^{-qr}
             [G_a(r-\zeta)-G_a(r+\zeta)]\,\dint r.
\end{align*}
If $\zeta\ge1$, we discard the second Gaussian and extend the first integral
to the real line, which gives
\begin{align*}
 B_q^a(\zeta)\le \ee^{-q\zeta+aq^2}\le \ee^{d^*q^2}\ee^{-q\zeta}.
\end{align*}
If $0\le \zeta\le1$, we instead use
\begin{align*}
 G_a(r-\zeta)-G_a(r+\zeta)
 =G_a(r-\zeta)(1-\ee^{-\nofrac{r\zeta}{a}})
 \le\frac{r\zeta}{d_*}G_a(r-\zeta).
\end{align*}
The resulting integral is uniformly bounded after division by $\zeta$. Hence we obtain
$B_q^a(\zeta)\le C_q\zeta\le C_q\ee^qw_q(\zeta)$. Combining the two cases yields
\begin{equation}
 \E_\yc\!\left[
   \ee^{-\nofrac{q\Z_{\dt}^a}{\varepsilon}}\mathbbm{1}_{\{\Z_{\dt}^a>0\}}\right]
 \le C_qw_q(\nofrac{\yc}{\varepsilon})
        +\frac{\varepsilon}{\beta q}.
 \label{eq:positive-kernel-occupation}
\end{equation}
We apply this estimate with $\yc=\zc_k$ and $a=\Dc(\zc_k)$, take expectations,
and sum. Equation~\eqref{eq:postdrift-weighted-occupation} and
$N\varepsilon\le \nofrac{T}{\varepsilon}$ then control the observations
$\Y_1,\ldots,\Y_N$. Dropping the final observation and adding the initial
one, which is bounded by one, proves
\eqref{eq:positive-exponential-occupation}.

For the narrower interval $(0,K\dt]$, the term involving $\mu_{\dt}^a(\yc+z)$ contributes
at most $\nofrac{K\dt}{\beta}$. In the killed part, the scaled variable
$r=\nofrac{z}{\varepsilon}$ lies in $[0,K\varepsilon]\subset[0,K]$. On this
interval we have
\begin{equation}
 G_a(r-\zeta)-G_a(r+\zeta)\le C_{q,K}w_q(\zeta),
 \qquad a\in[d_*,d^*],\quad \zeta\ge0.
 \label{eq:narrow-killed-kernel}
\end{equation}
Indeed, for $\zeta\le1$ the preceding difference estimate gives a bound
$C_K\zeta$, which is at most $C_K\ee^qw_q(\zeta)$. For $\zeta\ge1$, we have
\begin{align*}
 G_a(r-\zeta)-G_a(r+\zeta)
 \le C\,\ee^{-\nofrac{[(\zeta-K)^+]^2}{4d^*}}
 \le C_{q,K}\,\ee^{-q\zeta}.
\end{align*}
Integrating \eqref{eq:narrow-killed-kernel} over an interval of length
$K\varepsilon$, we obtain
\begin{align*}
 \Prob_\yc(0<\Z_{\dt}^a\le K\dt)
 \le C_{q,K}\varepsilon\,
        w_q(\nofrac{\yc}{\varepsilon}) + \nofrac{K\dt}{\beta}.
\end{align*}
After summation, \eqref{eq:postdrift-weighted-occupation} bounds the
right-hand side by $C_{q,K}(1+T)$. As before, the initial observation
adds at most one. This proves \eqref{eq:narrow-positive-occupation}, and 
the case $K=0$ is immediate.

Finally, for $\zeta\ge0$ we have
$\ee^{-\nofrac{\zeta^2}{\nu}}\le \ee^{\nofrac{\nu q^2}{4}}\ee^{-q\zeta}$. Applying
\eqref{eq:positive-exponential-occupation} with
$\zeta=\nofrac{\Y_k}{\varepsilon}$ gives the Gaussian estimate.
\end{proof}

\begin{proof}[Proof of \cref{lem:split-discrete-corrector}]
The spectral modes of the frozen process suggest how to construct
$\chi_{\dt}$. On a mode with decay rate $\lambda>0$, the semigroup acts
by multiplication by $\ee^{-\dt\lambda}$ and time integration acts by
$\nofrac{(1-\ee^{-\dt\lambda})}{\lambda}$. Solving the scalar version of
\eqref{eq:split-corrector-identity} therefore gives the multiplier $\dt F(\dt\lambda)$,
where
\begin{align*}
 F(z)=\frac{1}{1-\ee^{-z}}-\frac{1}{z},\qquad
 Q(z)=F(z)-1=\frac{1}{\ee^z-1}-\frac{1}{z}.
\end{align*}
The singularities at zero are removable, with $F(0)=\nofrac{1}{2}$ and
$Q(0)=-\nofrac{1}{2}$. We separate the constant part of $F$ and define
\begin{equation}\label{eq:split-corrector-integral}
 \chi_{\dt}=\dt e_0+r_{\dt},\qquad
 r_{\dt}(\xc)=\frac{\dt\beta}{\pi}\int_{\Rset}
 \frac{\ee^{i\rho \xc}Q(a_0\dt\rho^2)}{1-i\beta\rho}\,\dint\rho,
 \quad \xc\ge0.
\end{equation}
The integrand is $\Order{|\rho|^{-3}}$ at infinity, so $r_{\dt}$ is continuous.
Opposite frequencies are conjugates, which also shows that $r_{\dt}$ is
real. Thus $\chi_{\dt}(0)-\lim_{\xc\to0}\chi_{\dt}(\xc)=\dt$.

We first verify the discrete equation. For $\rho\ge0$, we define $\phi_\rho(\xc)=\cos(\rho \xc)-\beta\rho\sin(\rho \xc)$.
The atom kernel has the spectral representation
\begin{equation}\label{eq:split-atom-spectral}
 \mu_{\t}^{\alpha}(\xc)=\frac{2\beta}{\pi}\int_0^\infty
 \ee^{-\alpha \t\rho^2}\frac{\phi_\rho(\xc)}{1+\beta^2\rho^2}\,\dint\rho,\qquad \t>0.
\end{equation}
For a direct verification, insert the Fourier representation of the
Gaussian in \eqref{eq:atom-kernel}. For $\t>0$, the two integrals
interchange since $\exp(-\eta/\beta-\alpha\t\rho^2)$ is integrable.
Integration over $\eta$ gives
\begin{align*}
 \mu_{\t}^{\alpha}(\xc)=\frac{\beta}{\pi}\int_{\Rset}
 \frac{\ee^{i\rho\xc-\alpha\t\rho^2}}{1-i\beta\rho}\,\dint\rho .
\end{align*}
Pairing opposite frequencies gives \eqref{eq:split-atom-spectral},
including at $\xc=0$.
Since
$\phi_\rho''(0)=\nofrac{\phi_\rho'(0)}{\beta}=-\rho^2$, the drift of
$\phi_\rho(\Z_\t^\alpha)$ is $-\alpha\rho^2\phi_\rho(\Z_\t^\alpha)$ both in the bulk
and at the wall. The function and its derivatives are bounded for
each fixed $\rho$. We may therefore take expectations in It\^o's
formula and solve the resulting scalar equation to obtain $ \Sh^\alpha\phi_\rho=\ee^{-\alpha \dt\rho^2}\phi_\rho$.

Pairing opposite frequencies expresses the integral for $r_{\dt}$ in
terms of these modes. Since
$|\phi_\rho(\yc)|\le\sqrt{1+\beta^2\rho^2}$ for every $\yc\ge0$,
we have
\begin{align*}
 \frac{|Q(a_0\dt\rho^2)\phi_\rho(\yc)|}{1+\beta^2\rho^2}
 \le
 \frac{|Q(a_0\dt\rho^2)|}
      {\sqrt{1+\beta^2\rho^2}}.
\end{align*}
For each fixed $\dt>0$, this bound is finite at zero and decays as
$\Order{\rho^{-3}}$ at infinity. Fubini's theorem therefore allows us to
apply $\Sh^\alpha$ under the integral. Together with
$\Sh^\alpha e_0=\mu_{\dt}^{\alpha}(\cdot)$, this gives
\begin{equation}\label{eq:split-smoothed-corrector-integral}
 \Sh^\alpha\chi_{\dt}(\xc)=\frac{\dt\beta}{\pi}\int_{\Rset}
 \frac{\ee^{i\rho \xc}\ee^{-\alpha \dt\rho^2}F(a_0\dt\rho^2)}
      {1-i\beta\rho}\,\dint\rho.
\end{equation}

Since $\Sh^{a_0}\chi_{\dt}$ is continuous at zero, the jump of
$(\Sh^{a_0}-I)\chi_{\dt}$ is $-\dt$, exactly the jump of
$H_{\dt}^{a_0}-\dt e_0$. We apply transition operators to this bounded Borel
function, and we do not apply It\^o's formula to $\chi_{\dt}$.
For the discrete equation, we keep the isolated atom term separate.
The identity
\begin{align*}
 \ee^{-z}+(\ee^{-z}-1)Q(z)=\frac{1-\ee^{-z}}{z}
\end{align*}
and \eqref{eq:split-atom-spectral} imply
\begin{align*}
 \dt\mu_{\dt}^{a_0}(\xc)+(\Sh^{a_0}-I)r_{\dt}(\xc)
 &=\frac{\dt\beta}{\pi}\int_{\Rset}
 \frac{\ee^{i\rho \xc}}{1-i\beta\rho}
 \frac{1-\ee^{-a_0\dt\rho^2}}{a_0\dt\rho^2}\,\dint\rho =H_{\dt}^{a_0}(\xc).
\end{align*}
All integrals in this calculation converge absolutely. Subtracting
$\dt e_0$ proves \eqref{eq:split-corrector-identity}.

We next establish bounds that remain uniform as $\dt$ tends to zero.
We can choose $0<\sigma<\sqrt\pi$ and move the Fourier contour to
\begin{align*}
 \rho=\frac{\omega+i\sigma}{\sqrt{a_0\dt}},\qquad \omega\in\Rset.
\end{align*}
The pole of $(1-i\beta\rho)^{-1}$ lies at $-\nofrac{i}{\beta}$. The nearest
nonzero upper poles of $Q(a_0\dt\rho^2)$ have imaginary part
$\sqrt{\nofrac{\pi}{a_0\dt}}$. We therefore cross no pole. On the shifted contour, we get
\begin{align*}
 |Q((\omega+i\sigma)^2)|\le\frac{C_\sigma}{1+\omega^2},\quad
 |F((\omega+i\sigma)^2)|\le C_\sigma, \quad\text{ and }  |1-i\beta\rho|\ge
 \frac{\beta}{\sqrt{a_0\dt}}\sqrt{\omega^2+\sigma^2}.
\end{align*}
The Fourier factor supplies $\ee^{-\nofrac{\sigma \xc}{\sqrt{a_0\dt}}}$. After the
change of variables, the remaining integral for $r_{\dt}$ is bounded by
$C\dt$. One spatial derivative introduces a factor $\rho$ and changes
this bound to $C\sqrt {\dt}$. The integrands on the vertical ends decay
as $|\rho|^{-3}$ and $|\rho|^{-2}$, respectively, which justifies
both contour shifts. This proves
\eqref{eq:split-corrector-bulk-bound}, and adding $\dt e_0$ proves
\eqref{eq:split-corrector-bound}.
For the smoothed corrector we also have
\begin{align*}
 |\ee^{-\alpha \dt\rho^2}|=
 \ee^{(\nofrac{\alpha}{a_0})\sigma^2}\ee^{-(\nofrac{\alpha}{a_0})\omega^2}.
\end{align*}
The Gaussian permits any fixed number of spatial derivatives under
the integral. Each derivative costs a factor $\dt^{-\nofrac{1}{2}}$, giving
\eqref{eq:split-smoothed-corrector-bound}. A derivative in $\alpha$
introduces $-\dt\rho^2$, whose polynomial growth in $\omega$ is still
controlled by the Gaussian. This gives
\eqref{eq:split-corrector-diffusivity-bound}. All constants are
uniform because $a_0$ and $\alpha$ lie in the same compact positive
interval.
\end{proof}

\bibliographystyle{abbrvnat-nolinks}
\bibliography{journals_abbrev,articles,stickybm}

\ifdefined\withsupplement
  \clearpage
  \renewcommand{\sectionname}{}\SMnumbering
  \phantomsection
  \addtocontents{toc}{\protect\addvspace{8pt}}
  \addcontentsline{toc}{section}{\texorpdfstring
    {\textbf{Supplementary material}}{Supplementary material}}
  \begin{center}
    \Large\bfseries Supplementary material
  \end{center}
  \bigskip
  This supplement collects derivations and numerical details that support
the paper.  Its sections, equations, results and figures carry the
letter~S; all other numbers refer to the paper.

\section{Derivation of the transition law}
\label{sm:kernel}

This section gives the proof of
Proposition~\ref{prop:flat-wall-transition} by the
Laplace transform, which the paper only sketches.

\begin{proof}[Proof of Proposition~\ref{prop:flat-wall-transition}]
We first determine the resolvent for a starting
point in the bulk, invert it, and then treat a particle started at the wall.
For either start and $\s>0$, write the Laplace transforms as
\begin{align*}
  \pt(\s,\xc\given\yc)
  &=
  \int_0^\infty
    \ee^{-\s\t}
    \p(\t,\xc\given\yc)\,
    \dint\t,\\
  \Pt(\s\given\yc)
  &=
  \int_0^\infty
    \ee^{-\s\t}
    \P(\t\given\yc)\,
    \dint\t.
\end{align*}
Set $\k=\sqrt{\s/\Dc}$. For $\yc>0$ the initial bulk measure is
$\delta_\yc$ and the initial wall probability is zero. The transformed bulk
equation and boundary condition are
\begin{equation}
  \begin{aligned}
    \bigl(\s-\Dc\,\pd_\xc^2\bigr)
    \pt(\s,\xc\given\yc)
    &=
    \delta(\xc-\yc),
    \qquad \xc>0,\\
    \Dc\,\pd_\xc
    \pt(\s,0\given\yc)
    &=
    \beta\s\,
    \pt(\s,0\given\yc).
  \end{aligned}
  \label{eq:exact-resolvent-interior}
\end{equation}
Indeed, since the initial wall probability is zero, the transformed
wall balance and sticky closure give
\begin{align*}
  \s\,
  \Pt(\s\given\yc)
  &=
  \Dc\,\pd_\xc
  \pt(\s,0\given\yc),\\
  \Pt(\s\given\yc)
 & =
  \beta\,
  \pt(\s,0\given\yc).
\end{align*}

The solution that decays as $\xc\to\infty$ can be written
as a free-space resolvent plus an image term,
\begin{equation}
  \pt(\s,\xc\given\yc)
  =
  \frac{1}{2\Dc\k}
  \left(
    \ee^{-\k|\xc-\yc|}
    +\A(\k)\,\ee^{-\k(\xc+\yc)}
  \right).
  \label{eq:exact-image-ansatz}
\end{equation}
The first term supplies the derivative jump
\begin{align*}
  \Dc\left[
    \pd_\xc
    \pt(\s,{\yc+}\given\yc)
    -
    \pd_\xc
    \pt(\s,{\yc-}\given\yc)
  \right]
  =-1
\end{align*}
required by the source at $\xc=\yc$. At the wall,
\begin{align*}
  \pt(\s,0\given\yc)
 & =
  \frac{1+\A(\k)}{2\Dc\k}\,\ee^{-\k\yc},\\
  \pd_\xc
  \pt(\s,0\given\yc)
  &=
  \frac{1-\A(\k)}{2\Dc}\,\ee^{-\k\yc}.
\end{align*}
Substitution into the boundary condition gives $ 1-\A(\k)=\beta\k\bigl(1+\A(\k)\bigr)$.
This yields
\begin{equation}
  \A(\k)
  =
  \frac{1-\beta\k}{1+\beta\k}
  =
  -1+\frac{2}{1+\beta\k}.
  \label{eq:A}
\end{equation}
We consequently have
\begin{equation}
  \begin{aligned}
    \pt(\s,\xc\given\yc)
    &=
    \frac{
      \ee^{-\k|\xc-\yc|}
      -\ee^{-\k(\xc+\yc)}
    }{2\Dc\k}+
    \frac{\ee^{-\k(\xc+\yc)}}
         {\beta\Dc\k(\k+\beta^{-1})}.
  \end{aligned}
  \label{eq:exact-resolvent-decomposition}
\end{equation}
To invert the correction, we use the heat-kernel identity
\begin{align*}
  \int_0^\infty
    \ee^{-\s\t}\g_\t(r)\,\dint\t
  =
  \frac{\ee^{-\k|r|}}{2\Dc\k}.
\end{align*}
The integral representation of $\mu_\t$ in \eqref{eq:mu}
has a nonnegative integrand. Tonelli's theorem therefore
gives, for $\zc\ge0$,
\begin{align}
  \int_0^\infty
    \ee^{-\s\t}\mu_\t(\zc)\,\dint\t
  &=
  \frac{\ee^{-\k\zc}}{\Dc\k}
  \int_0^\infty
    \ee^{-(\k+\beta^{-1})\Eta}\,\dint\Eta
  =
  \frac{\ee^{-\k\zc}}
       {\Dc\k(\k+\beta^{-1})}.
  \label{eq:exact-mu-transform}
\end{align}
The first term in \eqref{eq:exact-resolvent-decomposition}
is the transform of the Dirichlet heat kernel. The second
is the transform of $\beta^{-1}\mu_\t(\xc+\yc)$.
Inversion thus gives \eqref{eq:kernel}.

The transformed sticky closure also yields
\begin{align*}
  \Pt(\s\given\yc)
  &=
  \beta\,
  \pt(\s,0\given\yc)=
  \frac{\ee^{-\k\yc}}
       {\Dc\k(\k+\beta^{-1})}.
\end{align*}
Using \eqref{eq:exact-mu-transform} with $\zc=\yc$
proves \eqref{eq:kernel_wall}.

We now consider a particle started at the wall.
The initial bulk measure is zero, and the initial wall
probability is one.
The transformed bulk equation is homogeneous. The wall
balance and sticky closure become
\begin{align*}
  \s\,
  \Pt(\s\given0)-1
  =
  \Dc\,\pd_\xc
  \pt(\s,0\given0),\quad
  \Pt(\s\given0)
  =
  \beta\,
  \pt(\s,0\given0).
\end{align*}
Eliminating the transformed wall probability gives
\begin{equation}
  \Dc\,\pd_\xc
  \pt(\s,0\given0)
  =
  \beta\s\,
  \pt(\s,0\given0)-1.
  \label{eq:exact-wall-source}
\end{equation}
The decaying bulk solution has the form $ \pt(\s,\xc\given0)
  =C\ee^{-\k\xc}$.
Substitution into \eqref{eq:exact-wall-source} gives
$-\Dc\k C=\beta\s C-1$, and therefore
\begin{align*}
  \pt(\s,\xc\given0)
  &=
  \frac{\ee^{-\k\xc}}{\Dc\k+\beta\s}=
  \frac{\ee^{-\k\xc}}
       {\beta\Dc\k(\k+\beta^{-1})}.
\end{align*}
By \eqref{eq:exact-mu-transform}, the inverse is
$\beta^{-1}\mu_\t(\xc)$, as in \eqref{eq:kernel} with $\yc=0$.
Finally,
\begin{align*}
  \Pt(\s\given0)
  &=
  \beta\,
  \pt(\s,0\given0)=
  \frac{1}{\Dc\k(\k+\beta^{-1})},
\end{align*}
whose inverse is $\mu_\t(0)$, proving \eqref{eq:stay}.
\end{proof}

\section{The exact step with constant drift}
\label{sm:driftstep}

Proposition~\ref{prop:driftstep} is proved in the paper by a change of
measure.
This section gives a second, independent proof from a transition formula
of \citet{Peskir2014}.  The free path~$\W_s$, its endpoint~$\W$ and its
minimum~$\M$ are those of~\eqref{eq:drift-WM}.  For~$0 \le \t \le \dt$ let
$\ell_\t = -\min\bigl(0,\min_{s\le\t} \W_s\bigr)$ be the amount of
reflection up to time~$\t$ and $\Wref_\t = \W_\t + \ell_\t$ the reflected
path, so that $\Wref_{\dt} = \W - \min(\M,0)$.  The proof rests on a
representation due to \citet{Peskir2014}, which we quote in our
variables: for~$f \in C^1_b$ vanishing at infinity
\citep[Theorem~1, Eq.~(2.1)]{Peskir2014},
\begin{equation}
  \E_\yc f(\X_{\dt})
  = \E f(\Wref_{\dt})
  - \E\Bigl[f'(\Wref_{\dt})\int_0^{\ell_{\dt}}
      \ee^{-(1/\beta - \bc/\Dc)\,s}\dint s\Bigr].
  \label{eq:peskir}
\end{equation}
\citet{Peskir2014} works with the generator $\tfrac12 f'' + \mu f'$ and
the boundary condition $u_\tau = \nu u_x$.  The conversion is
$\tau = 2\Dc\t$, $\mu = \bc/2\Dc$, $\nu = 1/2\beta$, so that his
rate~$2(\nu - \mu)$ is the~$1/\beta - \bc/\Dc$ of~\eqref{eq:peskir}.
In \citet[Eq.~(2.10)]{Peskir2014}, the local time is the amount added
to the free path to reflect it at zero. At $\tau=2\Dc\t$ this is our
Skorokhod regulator $\ell_\t$.

\begin{lemma}
  \label{lem:drift-shift}
  On~$\{\M \le 0\}$ the pair~$(\Wref_{\dt},\ell_{\dt})$ has the joint density
  \begin{equation}
    \rho(r,l) =
    \frac{\yc + l + r}{\Dc\dt\sqrt{4\pi\Dc\dt}}\,
    \exp\Bigl(-\frac{(\yc + l + r)^2}{4\Dc\dt}
      + \frac{\bc\,(r - l - \yc)}{2\Dc}
      - \frac{\bc^2\dt}{4\Dc}\Bigr),
    \qquad r \ge 0,\ l \ge 0,
    \label{eq:drift-rho}
  \end{equation}
  and therefore
  \begin{equation}
    \rho(r,l+s) = \ee^{-\bc s/\Dc}\,\rho(r+s,l),
    \qquad s \ge 0.
    \label{eq:drift-shift}
  \end{equation}
\end{lemma}

\begin{proof}
  The endpoint~$\W$ is Gaussian with mean~$\yc + \bc\dt$ and
  variance~$2\Dc\dt$.  Differentiating~\eqref{eq:drift-bridge} in~$m$
  gives the joint density of~$(\W,\M)$ at~$(w,m)$,
  for~$m \le \min(\yc,w)$,
  \begin{equation*}
    \frac{\yc + w - 2m}{\Dc\dt\sqrt{4\pi\Dc\dt}}\,
    \exp\Bigl(-\frac{(w - \yc - \bc\dt)^2}{4\Dc\dt}
      - \frac{(\yc - m)(w - m)}{\Dc\dt}\Bigr),
  \end{equation*}
  and $(w-\yc)^2 + 4(\yc-m)(w-m) = (\yc + w - 2m)^2$.  On~$\{\M\le0\}$ we
  have $r = w - m$ and $l = -m$, a change of variables with unit Jacobian,
  so that $\yc + w - 2m = \yc + l + r$ and $w - \yc = r - l - \yc$.  This
  is~\eqref{eq:drift-rho}.  The first factor and the first term in the
  exponential depend on~$(r,l)$ through~$r+l$ only, and the second term
  through~$r-l$, which gives~\eqref{eq:drift-shift}.
\end{proof}

\begin{proof}[Proof of Proposition~\ref{prop:driftstep}]
  Let $q(r) = \int_0^\infty \rho(r,l)\dint l$ be the density
  of~$\Wref_{\dt}$ on~$\{\M\le0\}$.  On~$\{\M>0\}$, $\ell_{\dt} = 0$
  and~$\Wref_{\dt} = \W$, so \eqref{eq:peskir} reads
  \begin{equation}
    \E_\yc f(\X_{\dt})
    = \E\bigl[f(\W);\,\M>0\bigr]
    + \int_0^\infty f(r)\,q(r)\dint r
    - \int_0^\infty f'(r)\,K(r)\dint r,
    \label{eq:drift-split}
  \end{equation}
  with
  \begin{align*}
    K(r)
    &= \int_0^\infty \rho(r,l)\int_0^l
        \ee^{-(1/\beta - \bc/\Dc)\,s}\dint s\dint l
     = \int_0^\infty \ee^{-(1/\beta - \bc/\Dc)\,s}\int_0^\infty
        \rho(r,l+s)\dint l\dint s \\
    &= \int_0^\infty \ee^{-s/\beta}\int_0^\infty
        \rho(r+s,l)\dint l\dint s
     = \int_0^\infty \ee^{-s/\beta}\,q(r+s)\dint s,
  \end{align*}
  by~\eqref{eq:drift-shift}. The integrands defining $K$ are nonnegative
  for every $\bc\in\Rset$, so Tonelli's theorem justifies the interchanges.
  Integrating the last expression with $u=r+s$ gives
  \begin{align*}
    \int_0^\infty K(r)\,\dint r
    &=\int_0^\infty q(u)\int_0^u \ee^{-s/\beta}\,\dint s\,\dint u
      =\beta\int_0^\infty (1-\ee^{-u/\beta})q(u)\,\dint u
      \le\beta,
  \end{align*}
  since $q$ has total mass $\Prob(\M\le0)$. Thus $\beta\|f'\|_\infty$
  bounds the integral of the absolute value in the interchanges involving
  $f'$.
  On the other hand, for~$r \ge 0$,
  \begin{equation*}
    f\bigl((r-\Eta)^+\bigr)
    = f(r) - \int_0^{\Eta\wedge r} f'(r-s)\dint s,
    \qquad
    \E f\bigl((r-\Eta)^+\bigr)
    = f(r) - \int_0^r f'(r-s)\,\ee^{-s/\beta}\dint s,
  \end{equation*}
  and integrating against~$q$,
  \begin{equation*}
    \E\bigl[f\bigl((\Wref_{\dt}-\Eta)^+\bigr);\,\M\le0\bigr]
    = \int_0^\infty f(r)\,q(r)\dint r
    - \int_0^\infty f'(r)\int_0^\infty\ee^{-s/\beta}\,q(r+s)\dint s
      \dint r .
  \end{equation*}
  The right-hand side is the last two terms of~\eqref{eq:drift-split}.
  Hence $\E_\yc f(\X_{\dt}) = \E f(x^*)$ for~$f \in C^1_b$ vanishing at
  infinity. This class contains $C_c^1([0,\infty))$, which is uniformly
  dense in $C_0([0,\infty))$ and thus determines finite Borel measures
  on the closed half-line. The two endpoint laws therefore agree,
  including their masses at zero.
\end{proof}

The drift cancels in the exponent because moving an amount~$s$ from the
reflected endpoint to the amount of reflection changes the density only
by the factor~$\ee^{-\bc s/\Dc}$, which is~\eqref{eq:drift-shift}.  The
proof also gives the transition law in the same form as without drift:
the bulk density is that of the free endpoint on~$\{\M > 0\}$ plus
$\beta^{-1}\int_0^\infty \ee^{-s/\beta}\,q(\xc+s)\dint s$, and the wall
probability is $\int_0^\infty \ee^{-s/\beta}\,q(s)\dint s$.  The closed
forms are in \citet[Eqs.~(2.24)--(2.25)]{Peskir2014}.
In \citet[Eqs.~(19)--(22)]{DaviesTruman1994}, our conservative sticky
wall corresponds to $\chi_0=0$ and $\sigma_0/(2\pi_0)=\beta$,
with time $\tau=2\Dc\t$ and drift $k=\bc/(2\Dc)$ in their units.
Indeed, their Eq.~(19) then gives the wall generator
$(\pi_0/\sigma_0)f'(0)$ in time $\tau$, or $(\Dc/\beta)f'(0)$ in time $\t$.

\section{The local error at the wall}
\label{sm:defect}

This section completes Section~\ref{subsec:local-error-wall} of the
paper and the remark on zero It\^o drift that follows the proof of
Theorem~\ref{thm:general-lie-order}, with the notation of
Section~\ref{subsec:proof} of the paper: $\Sh^a$ is the
transition operator of the frozen process~$\Z^a$, $\Rh$ that of the
Lie step, $\mu_\t^a$ the wall probability of~$\Z^a$, and $H_{\dt}^a$ the
expected time at the wall during one frozen step.

\subsection{Visits to the wall, and the cancellation on average}

Section~\ref{subsec:local-error-wall} of the paper gives the leading one-step error of
the Lie step at the wall, \eqref{eq:wall-defect}, and at a point of the
positive boundary layer, \eqref{eq:positive-layer-defect}, for a
function~$f$ satisfying~\eqref{eq:sticky_generator_domain},
with~$c_f=\vc(0)f'(0)$ and~$\Theta_a$ defined there.
We must also distinguish the atom from the strictly positive layer.
For the exact zero-drift process started at the wall,
\begin{align*}
 \E_0\sum_{k=0}^{N-1}\mathbbm{1}_{\{\Z_{k\dt}^a=0\}}
   =\sum_{k=0}^{N-1}\mu_{k\dt}^{a}(0)
   \ge N\min_{0\le \t\le T}\mu_{\t}^{a}(0),
 \qquad N\dt=T.
\end{align*}
The minimum is positive, so this count has order $\dt^{-1}$.
The weighted estimate of
\citet[Lemma~3.5]{Jiang2026} concerns
$\E\sum_k\XJHC_k\mathbbm{1}_{\{\XJHC_k\le\sqrt{3\dt}\}}$ for their scheme.
Its weight vanishes at zero and does not provide an unweighted count
of visits to the wall.
The cancellation can already be seen by averaging against a smooth law
$\p(\xc)\,\dint\xc+\P\delta_0(\diff\xc)$ with $\P=\beta \p(0)$. Indeed, we have
\begin{align*}
 \int_0^\infty\Theta_a(\zeta)\,\dint\zeta
        =\frac{4\sqrt a}{3\sqrt\pi},
\end{align*}
so the leading positive-layer contribution cancels the leading wall
contribution.
The transition kernel of the frozen zero-drift process is symmetric
with respect to $m(\diff\xc)=\diff\xc+\beta\delta_0(\diff\xc)$.
In particular, the density for a start at the wall is $\beta^{-1}\mu_{\t}^{a}(z)$,
and its mass is $1-\mu_{\t}^{a}(0)$. After integration in time, we obtain
\begin{equation}\label{eq:occupation-mass-cancellation}
 \int_0^\infty H_{\dt}^a(\xc)\,\dint\xc
          =\beta\bigl(\dt-H_{\dt}^a(0)\bigr).
\end{equation}
Consequently, for $\P=\beta\p(0)$,
\begin{equation*}
 \int_0^\infty H_{\dt}^a(\xc)\p(\xc)\,\dint\xc
   +\P\bigl(H_{\dt}^a(0)-\dt\bigr)=
 \int_0^\infty H_{\dt}^a(\xc)
       \bigl[\p(\xc)-\p(0)\bigr]\,\dint\xc.
\end{equation*}
The corrector equation~\eqref{eq:split-corrector-identity} of the paper
preserves this cancellation along the
numerical chain without requiring regularity estimates for its forward density.

\subsection{Zero It\^o drift at the wall}

Remark~\ref{rem:sticky-zero-ito-wall} states that when~$\vc(0)=0$ the
one-step error is of order~$\dt^2$ uniformly, so that no corrector is
needed.  Here is the calculation.  The boundary condition is
then~$f'(0)=\beta f''(0)$.
For $\dt\|\vc'\|_\infty<1$,
\begin{align*}
 \xc+\dt\vc(\xc)\ge(1-\dt\|\vc'\|_\infty)\xc\ge0,
\end{align*}
so the drift step takes $\xc$ to $\zc=\xc+\dt\vc(\xc)$ without
reflection. For compatible $f\in C_b^4([0,\infty))$, the occupation
term vanishes. Applying \eqref{eq:split-frozen-local} at $\zc$ with
$a=\Dc(\zc)$ gives
\begin{align*}
 (\Rh f)(\xc)
 &= f(\zc)+\dt\Dc(\zc)f''(\zc)+\Order{\dt^2} \\
 &= f(\xc)+\dt\Lc f(\xc)+\Order{\dt^2},
\end{align*}
uniformly in $\xc$ by Taylor's formula and the coefficient bounds.
Taking $f=\uu(\t+\dt,\cdot)$ and using the backward equation and the
bound on $\uu_{\t\t}$ yields
\begin{align*}
 \|\Rh\uu(\t+\dt,\cdot)-\uu(\t,\cdot)\|_\infty\le C\dt^2.
\end{align*}
Summing over $T/\dt$ steps gives the first-order global bound directly.

\section{Details of the numerical comparisons}
\label{sm:numerics}

This section supports Section~\ref{sec:numerics} of the paper. The
conventions are those stated at its start: the signed weak
error~$e_{\dt}$, the fitted slope, and the local order.

\subsection{Set-up}

Monte Carlo estimates average the test function~$\phitest$ over the
terminal positions and subtract the reference value. For the wall
indicator, the sample mean is the fraction of particles at zero at
time~$T$ and the reference is $\P(T\given\xc_0)$.
In Figs.~\ref{fig:sbm} and~\ref{fig:splitting} of the paper, $T=\beta=1$
and $\dt=2^{-k}$ for $k=0,\ldots,7$. Each estimate uses $4\times10^6$
particles, with standard errors about $(1\text{--}5)\times10^{-4}$.
We obtain reference values from the half-line kernel by quadrature or
from the backward equation on a truncated or finite interval, using
4001 grid points in these two figures and a stiff integrator.
The reference calculations for Fig.~\ref{fig:jhcdrift} of the paper and
for \cref{fig:sm-frozen,fig:sm-jhc} use 8001 grid points.
Where the transition operator of a scheme is explicit, we compute its
expectations on a spatial grid instead, without sampling; this is the
case in \cref{tab:sm-compatible,tab:sm-wall-orders}, in
Fig.~\ref{fig:lie} of the paper and in \cref{fig:sm-lie}.

\subsection{Sticky Brownian motion}

In Fig.~\ref{fig:sbm} of the paper the error of the exact step on
$[0,2]$ comes from treating the far wall by
reflection after the sticky step, which is a splitting of the two
boundary conditions: it is visible for~$\dt = 1$ and, from $\xc_0=0.5$,
for~$\dt=0.5$, where $\sqrt{2\Dc\dt}$ is comparable to~$L$, and at the
level of the sampling error for $\dt \le 0.25$.

For J--HC, the fitted slope for $\ee^{-\xc}$ is lower for a particle
started at the wall than for one started in the bulk: $0.57$ against
$0.94$ on the half-line, and $0.43$ against $0.95$ on~$[0,2]$.
We also computed its errors without sampling, by
applying the half-line J--HC transition operator on a grid for
$\dt=2^{-k}$, $k=0,\ldots,14$, with Richardson extrapolation in the
grid spacing.
For a start at the wall, the error changes sign between $\dt=1/2$
and $1/4$, which helps explain the lower fitted slope over the coarser
steps. With refinement, the local order is~$0.86$
at~$\dt = 2^{-7}$ and~$0.99$ at~$\dt = 2^{-14}$.
For the wall probability, by contrast, the local order of J--HC from the
wall approaches one half: it is $0.49$ at~$\dt = 2^{-14}$
(\cref{tab:sm-wall-orders}).

\subsection{The jointly frozen step}

The jointly frozen step is exact for constant coefficients on the
half-line. For variable coefficients, our examples show no consistent
advantage over Lie splitting.
\Cref{fig:sm-frozen} compares the two; recall from
Section~\ref{subsec:driftstep} of the paper
that the jointly frozen step takes one step of Algorithm~\ref{alg:driftstep}
with the It\^o drift and the diffusivity frozen at the start of the
step. With constant coefficients its errors fluctuate at the level of the
sampling error (about $2\times10^{-4}$), even for a single step. At
$\dt=1/16$ the corresponding Lie errors range from $0.007$ to $0.021$.
For variable diffusivity, from the wall, the signed errors for
$\ee^{-\xc}$ at that step are $+7.7\times10^{-4}$ (Lie) and $-0.0041$
(jointly frozen). For the variable drift $\bc(\xc)=-(1/2+\xc)$ on the
half-line the two methods have similar terminal errors over the
resolved steps (bottom row).

\begin{figure}
  \centering
  \includegraphics[width=.95\textwidth]{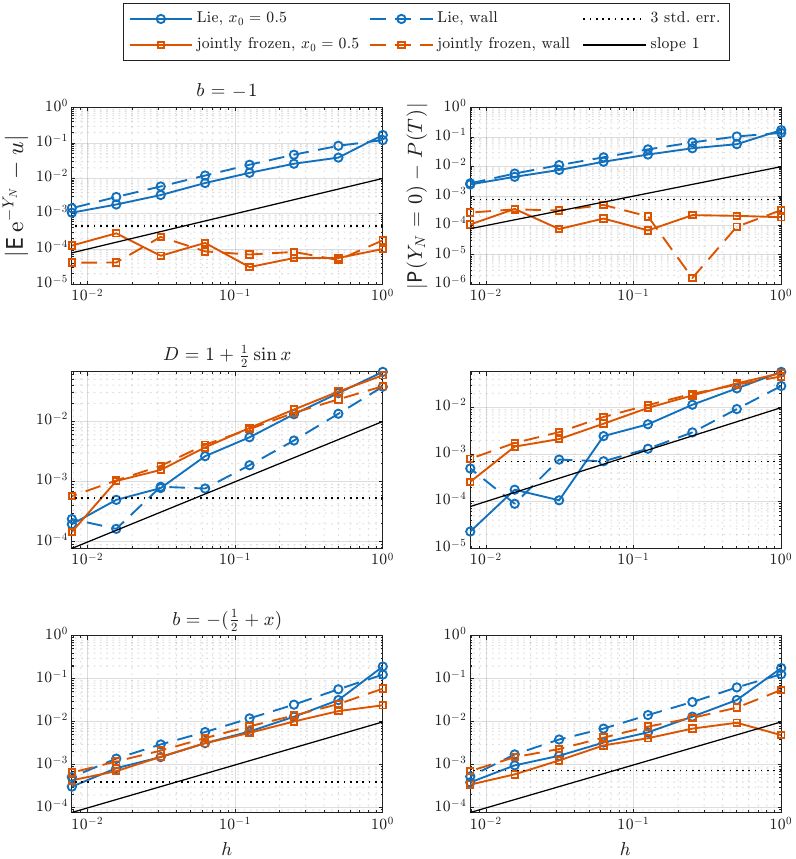}
  \caption{Terminal errors for Lie splitting (circles) and the jointly
    frozen step (squares) at $\beta=T=1$. Solid curves start at
    $\xc_0=0.5$ and dashed curves at the wall. From top to bottom
    the rows show constant drift $\bc=-1$ on the half-line, variable
    diffusivity $\Dc=1+\tfrac12\sin\xc$ on $[0,3]$, and variable drift
    $\bc(\xc)=-(1/2+\xc)$ on the half-line.
    The left column gives the error
    for $\ee^{-\xc}$ and the right column the wall-probability error. The dotted
    lines mark three times a typical standard error.}
  \label{fig:sm-frozen}
\end{figure}

The local errors of the two methods have different origins. For Lie
splitting they are described in Section~\ref{sm:defect}. For the
jointly frozen step, the calculation is as follows.
If $f$ satisfies the target
boundary condition \eqref{eq:sticky_generator_domain}, freezing both
coefficients at $\xc$ gives the following difference between the frozen
wall generator and its interior limit at zero:
\begin{align*}
 \beta^{-1}{\Dc(\xc)}\,f'(0)-\Dc(\xc)f''(0)-\vc(\xc)f'(0)
 = f'(0)[\nofrac{\Dc(\xc)\vc(0)}{\Dc(0)}-\vc(\xc)].
\end{align*}
This vanishes at zero and is $\Order{\xc}$ nearby for smooth coefficients.
Multiplied by the expected frozen wall time (at most $\dt$), this term
is $\Order{\dt^{\nofrac{3}{2}}}$ when $\xc=\Order{\sqrt{\dt}}$. A global convergence
proof for the jointly frozen step would also have to bound coefficient-freezing
errors and sum the local defects along its own chain.

\subsection{The stationary measure}

The paper reports one case of this experiment, constant drift $\bc=-1$
at $\dt=1/16$. Here is the full account; in every case $\beta=1$.

In the experiment with constant drift toward the wall, the time-averaged
wall fraction from Lie splitting lies below the exact stationary value.
The exact drift step reduces this observed bias.
On~$[0,L]$ with a reflecting far wall the stationary law has zero flux,
so its bulk density is proportional to~$\exp\int_0^\xc(\nofrac{\bc}{\Dc})\,\dint\xc'$ and the
wall carries~$\beta$ times the value of the density there.  We start
$10^6$ particles from this law, run them for six time units, and average
the wall fraction over the next ten, for~$\dt = 2^{-k}$,
$k = 0,\dots,6$; 20 independent particle batches give a typical standard error
of~$1.5\times10^{-4}$. The errors below are thus biases over this
averaging window, not errors of an invariant measure.

Without
drift, on~$[0,2]$ with~$\Dc = 1$, the wall fraction~$\beta/(\beta+L)$
of Section~\ref{subsec:sticky_model} of the paper is reproduced within
the sampling error
for~$\dt \le 1/8$, the error at larger steps coming from the far wall.
With a constant drift~$\bc = -1$ the Lie error is~$-0.020$
at~$\dt = 1/16$ and~$-0.0059$ at~$\dt = 1/64$, for an exact
value of~$0.536$, and Strang splitting is only slightly better.  The
exact drift step of Algorithm~\ref{alg:driftstep} reduces these errors to
$-0.0014$ and~$-1.5\times10^{-4}$. What
remains comes from the splitting of the far wall, and at the finer step
it is the size of the standard error.  With~$\bc = +1$, which
pushes the particles against the far wall, the three schemes have
comparable errors at the finer steps. For the variable diffusivity of Fig.~\ref{fig:splitting} of the paper,
with no flux drift ($\bc=0$) and hence $\vc=\Dc'$,
the exact wall fraction is again $\beta/(\beta+L)$.
At $\dt=1/16$, the signed errors are
$+0.0013$ for Lie splitting and
$-0.0027$ for the jointly frozen step.

\subsection{The compatible test function}

\Cref{tab:sm-compatible} gives the errors of Lie
splitting for the compatible test function $\ee^{-\xc}$ with constant
drift $\bc=2$ and $\Dc=\beta=T=1$, for which the exact expectation on
the half-line is $\ee^{-1-\xc_0}$. The local orders increase toward
one, more slowly when started in the bulk than at the wall.
The errors are computed without sampling: we apply the
transition operator of Lie splitting on a spatial grid, keeping the atom
at the wall separate from the limit of the bulk values there. We
Richardson-extrapolate the spatial grids of spacing $2\dt/16$ and
$2\dt/32$. The largest change, over the two starts, from the
extrapolation on the preceding pair of grids, $2\dt/8$ and $2\dt/16$,
is $1.2\times10^{-8}$ at $\dt=1/16$, $4.5\times10^{-9}$ at $1/32$,
$1.7\times10^{-9}$ at $1/64$, $6.0\times10^{-10}$ at $1/128$ and
$2.2\times10^{-10}$ at $1/256$, far below the errors in the table.

\begin{table}
  \centering
  \begin{tabular}{r r r r r}
  \hline
  & \multicolumn{2}{c}{$\xc_0=0$} & \multicolumn{2}{c}{$\xc_0=0.5$} \\
  $\dt$ & error & local order & error & local order\\ \hline
  $1/16$  & $+0.0313195$ & --    & $+0.00198874$ & --    \\
  $1/32$  & $+0.0164799$ & 0.926 & $+0.00126932$ & 0.648 \\
  $1/64$  & $+0.00858184$ & 0.941 & $+0.00073236$ & 0.793 \\
  $1/128$ & $+0.00442873$ & 0.954 & $+0.00040729$ & 0.847 \\
  $1/256$ & $+0.00226824$ & 0.965 & $+0.00021856$ & 0.898 \\
  \hline
  \end{tabular}
  \caption{Signed errors and local orders of Lie splitting for the
    compatible test function $\ee^{-\xc}$ with constant drift $\bc=2$,
    computed without sampling.}
  \label{tab:sm-compatible}
\end{table}

\subsection{Lie and Strang splitting}

\Cref{tab:sm-slopes} gives the fitted slopes for
Fig.~\ref{fig:splitting} of the paper.
For $\Dc=\beta=1$ and $\bc=-1$, terminal compatibility requires
$\phitest''(0)=2\phitest'(0)$, which both $\ee^{-\xc}$ and $\xc$
violate; the latter is also unbounded.
With constant drift, for $\ee^{-\xc}$, the magnitude of the Lie error
divided by that of the Strang error is approximately $3.6$ to $4.9$ for
$\dt$ from $1/2$ to $1/32$, and the single Strang step at $\dt=1$ gives
a smaller error than the next few steps.
With variable diffusivity there is no flux drift ($\bc=0$), so that the
It\^o drift is $\vc=\Dc'$; the two error curves are nearly parallel, and
the Strang error reaches the level of the sampling error for
$\dt\le2^{-6}$.

\begin{table}
  \centering
  \begin{tabular}{llcc}
    \hline
    case & test function & Lie & Strang \\
    \hline
    drift $\bc=-1$ & $\phitest = \ee^{-\xc}$ & $0.90$ & $0.88$ \\
    drift $\bc=-1$ & $\phitest = \xc$ & $0.88$ & $0.72$ \\
    $\Dc(\xc) = 1 + \tfrac12\sin\xc$ & $\phitest = \ee^{-\xc}$ & $1.18$ & $1.18$ \\
    \hline
  \end{tabular}
  \caption{Fitted slopes of Lie and Strang splitting for the experiments
    in Fig.~\ref{fig:splitting} of the paper, started at $\xc_0=0.5$.}
  \label{tab:sm-slopes}
\end{table}

\subsection{The wall probability with drift}

To measure the order of the wall probability we use the same
device as for the J--HC scheme: with constant coefficients the
transition operator~$\Rh$ of Lie splitting is explicit (a shift,
followed by the kernel~\eqref{eq:transprob} of the paper), so the
expectation after~$T/\dt$ steps can
be computed on a grid without sampling. We obtain the reference
expectations by quadrature of the exact transition law of
Proposition~\ref{prop:driftstep} of the paper, in the integral form
given in Section~\ref{sm:driftstep}. At $\beta=1$ the time steps run from
$\dt=1$ to $2^{-11}$. For the other values of~$\beta$ they end at $2^{-10}$.
\Cref{tab:sm-wall-orders} gives the signed errors on the finest pairs
of steps at $\beta=1$, and includes the independent driftless
calculation for J--HC.

\begin{table}
  \centering
  \begin{tabular}{lrllrrr}
  \hline
  scheme & $\bc$ & $\phitest$ & $\dt$ & $e_{2\dt}$ & $e_{\dt}$ & local order\\
  \hline
  Lie  & $-1$ & $\ee^{-\xc}$ & $2^{-11}$ & $-1.803\times10^{-4}$ & $-8.966\times10^{-5}$ & 1.008\\
       & $-1$ & wall         & $2^{-11}$ & $-3.933\times10^{-4}$ & $-1.979\times10^{-4}$ & 0.991\\
  Lie  & $+1$ & $\ee^{-\xc}$ & $2^{-11}$ & $+2.188\times10^{-4}$ & $+1.097\times10^{-4}$ & 0.996\\
       & $+1$ & wall         & $2^{-11}$ & $+2.549\times10^{-4}$ & $+1.286\times10^{-4}$ & 0.987\\
  J--HC & $0$ & $\ee^{-\xc}$ & $2^{-14}$ & $-1.4164\times10^{-5}$ & $-7.1430\times10^{-6}$ & 0.988\\
        & $0$ & wall         & $2^{-14}$ & $-9.736\times10^{-4}$ & $-6.938\times10^{-4}$ & 0.489\\
  \hline
  \end{tabular}
  \caption{Errors at time~$T$ from the wall on the half-line
    at $\Dc=\beta=T=1$, computed without sampling. Each local order compares the two steps shown for
    that scheme and drift.}
  \label{tab:sm-wall-orders}
\end{table}

Figure~\ref{fig:lie} of the paper shows the error of Lie splitting with
constant drift $\bc=-1$, started at the wall, for $\beta=0.01$, $0.1$
and~$1$. For $\beta=0.01$ the wall-probability error at the finest
step is about $2\times10^{-4}$. \Cref{fig:sm-lie} adds $\beta=10$ and~$100$. For these two
values the local orders on the finest steps, down to $\dt=2^{-10}$, are
between $0.99$ and $1.00$ for the wall probability and between $1.01$
and $1.02$ for $\ee^{-\xc}$.

\begin{figure}
  \centering
  \includegraphics[width=.75\textwidth]{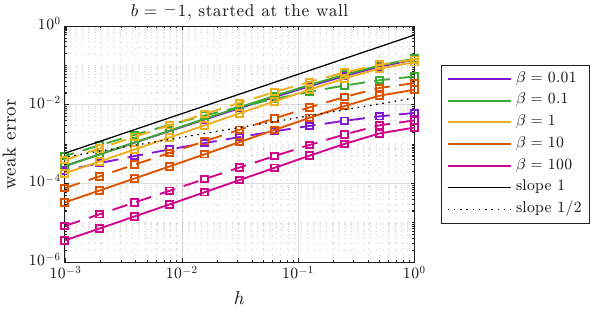}
  \caption{Weak error of Lie splitting with constant drift $\bc=-1$
    and~$\Dc = 1$ on the half-line, $T = 1$, started at the wall,
    computed without sampling, for five values of the stickiness
    length~$\beta$: $\phitest = \ee^{-\xc}$ (solid) and the wall
    probability (dashed). The black lines have slope one (solid) and one
    half (dotted).}
  \label{fig:sm-lie}
\end{figure}

\subsection{Comparison with Jiang and Holmes-Cerfon}

The scheme of \citet{Jiang2026} for general coefficients (their
Algorithm~2) uses bounded
uniform increments, a nested reflection and one jump probability that
depends on the drift and the diffusivity. Lie splitting keeps the same
sticky substep whatever the coefficients. The four cases are the
constant drift $\bc=-1$ and the
variable diffusivity $\Dc=1+\tfrac12\sin\xc$ of
Fig.~\ref{fig:splitting} of the paper, and two of theirs: an It\^o
drift~$2 + \sin\xc$ with~$\sigma = \tfrac12 + \xc$ and~$\kappa = 4$
(their Figure~4(a)), and~$-1 + \sin\xc$ with~$\sigma = 2 + \xc$
and~$\kappa = 1$ (their Figure~4(c)), where~$\Dc = \sigma^2/2$
and~$\beta = \kappa$.
\Cref{fig:sm-jhc} completes Fig.~\ref{fig:jhcdrift} of the paper with
the two remaining cases, variable diffusivity and case 4(a).
For the wall probability, from the wall at
$\bc=-1$ and $\dt=1/128$, the errors are $0.010$ for J--HC and $0.0029$
for Lie.

\begin{figure}
  \centering
  \includegraphics[width=\textwidth]{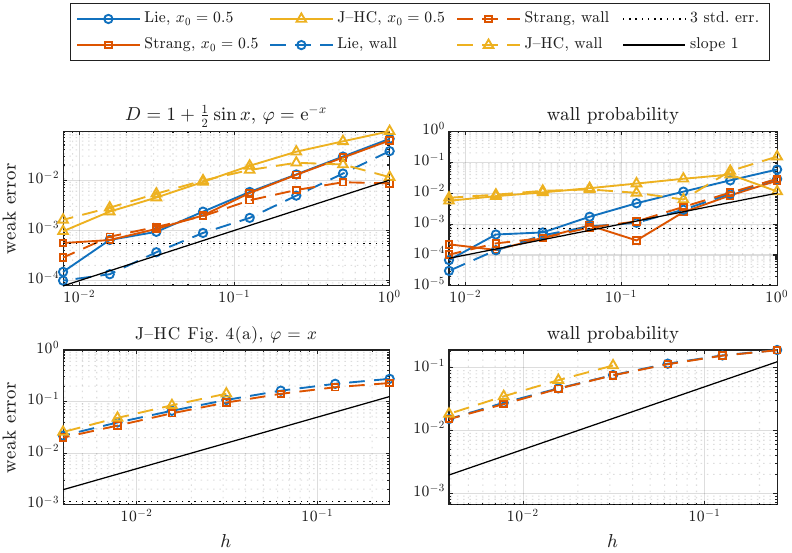}
  \caption{Lie and Strang splitting compared with the scheme of
    \citet{Jiang2026} for general coefficients (their Algorithm~2),
    with $T=1$ and $4\times10^6$ particles. The top row shows variable
    diffusivity $\Dc=1+\tfrac12\sin\xc$ with no flux drift on $[0,3]$,
    with $\beta=1$; solid curves start at $\xc_0=0.5$ and dashed curves
    at the wall. The bottom row shows case 4(a) of \citet{Jiang2026},
    started at the wall on $[0,4]$ with reflection at $4$; three steps
    are omitted for J--HC, as explained in the text. Left panels show
    errors in the mean of $\ee^{-\X_T}$ or $\X_T$, and right panels show
    errors in the wall probability. Dotted lines mark three times a
    typical standard error.}
  \label{fig:sm-jhc}
\end{figure}

\paragraph{The steps omitted in case 4(a).}
In case 4(a) the probability~$\lambda$ of a bulk endpoint in J--HC takes values
outside $[0,1]$ at points that the scheme reaches for $\dt=1/4$, $1/8$
and $1/16$, and we omit these steps for J--HC and keep them for Lie
and Strang.
Their formula \citep[Eq.~(4.7)]{Jiang2026} gives
$\lambda(0.52)=-5.175$, $\lambda(0.50)=1.165$ and
$\lambda(0.32)=1.136$ for $\dt=1/4$, $1/8$ and $1/16$, respectively. All three
points lie in the active layer and in the support of an update from the
wall. For the retained steps, write $q=\sqrt{3\dt}$. The denominator
minus the numerator of their formula is
$\kappa\sigma(\xc-\sigma q)^2/q$, and the numerator is
$\sigma^2\xc^2+2\kappa\xc(\sigma^2-\vc\xc)+\sigma^4\dt$.
In case 4(a), $\sin\xc\le\xc$ gives
$\sigma^2-\vc\xc\ge1/4-\xc$, and the active layer satisfies
$\xc\le q/[2(1-q)]<1/4$ for $\dt\le1/32$. In the other cases
$\vc\le0$ or $\sigma^2-\vc\xc=2+\sin\xc-\tfrac12\xc\cos\xc>0$
on the interval $[0,3]$.

\paragraph{The fitted slopes in case 4(a).}
Over the four common steps from $1/32$ to $1/256$ shown in
\cref{fig:sm-jhc}, the fitted slopes of
J--HC are $0.82$ for the mean position and $0.85$ for the wall
probability.
Individual estimates have standard errors
between $2.1\times10^{-4}$ and $4.2\times10^{-4}$. Propagating
these errors through the log-linear fit gives standard errors
of $0.007$ and $0.006$ for the two J--HC slopes. An independent run
with the same particle count gave $0.837$ and $0.870$, respectively.
Doubling the reference grid from 8000 to 16000 intervals changed the
case~4(a) mean by $6.5\times10^{-6}$ and the wall probability by
$4.7\times10^{-6}$.

To see how the slopes change under refinement, we added the steps
$1/512$, $1/1024$ and $1/2048$ for the three schemes, with the same
number of particles and the same reference; these steps are not shown
in \cref{fig:sm-jhc}. \Cref{tab:sm-case4a} gives the fitted slopes over
three ranges of steps. For all three schemes the slopes rise as the
range moves to finer steps. Over the range used by
\citet[Sec.~4.5]{Jiang2026}, who report a slope of $0.954$ for J--HC
and the mean position, we find $0.96$. At $\dt=1/2048$ the errors are
between $1.9\times10^{-3}$ and $3.4\times10^{-3}$, which is six to ten
standard errors.

\begin{table}
  \centering
  \begin{tabular}{llccc}
    \hline
    quantity & steps & Lie & Strang & J--HC \\
    \hline
    mean position & $1/32$ to $1/256$ & $0.77$ ($0.01$) & $0.76$ ($0.01$) & $0.82$ ($0.01$) \\
                  & $1/32$ to $1/2048$ & $0.84$ ($0.02$) & $0.87$ ($0.03$) & $0.91$ ($0.02$) \\
                  & $1/128$ to $1/2048$ & $0.89$ ($0.04$) & $0.96$ ($0.05$) & $0.96$ ($0.04$) \\
    wall probability & $1/32$ to $1/256$ & $0.78$ ($0.01$) & $0.78$ ($0.01$) & $0.85$ ($0.01$) \\
                  & $1/32$ to $1/2048$ & $0.86$ ($0.02$) & $0.88$ ($0.02$) & $0.93$ ($0.02$) \\
                  & $1/128$ to $1/2048$ & $0.91$ ($0.03$) & $0.95$ ($0.04$) & $0.98$ ($0.03$) \\
    \hline
  \end{tabular}
  \caption{Fitted slopes in case 4(a) of \citet{Jiang2026}, started at
    the wall, over three ranges of time steps, with their standard
    errors in parentheses. The last range is the one used by
    \citet{Jiang2026}.}
  \label{tab:sm-case4a}
\end{table}

\subsection{Timing}

The paper states that our method and J--HC cost about the same per
step.
We timed $10^6$ particles over 64 steps from $\xc_0=0.5$ with
$\beta=T=1$ in twelve single-threaded MATLAB sessions on one machine.
Each session contained two paired timing blocks in opposite orders.
For driftless sticky Brownian motion the exact and J--HC kernels took
medians of 70 and 48~ns per particle per step. The median exact to J--HC
time ratio was 1.45 (1.41--1.52). With the full simulation driver and the
coefficients of two of the comparisons with J--HC (constant drift
$\bc=-1$ and variable diffusivity $\Dc=1+\tfrac12\sin\xc$), the
Lie to J--HC ratios were 0.66 (0.65--0.69) for constant drift and
0.68 (0.66--0.69) for variable diffusivity. Parentheses give pointwise
96.1\% intervals for the median session ratio; they
use the third and
tenth ordered session medians and treat the sessions as independent.

\subsection{The lattice walk}

The lattice walk of \citet{BouRabee2020} jumps to each
neighbor at rate $\Dc/\dx^2$ in the bulk, where $\dx$ is the grid spacing. Its total exit rates
in the bulk and at zero are $r_i=2\Dc/\dx^2$ and
$r_0=2\Dc/(\dx^2+2\beta\dx)$ \citep[Eq.~(3.3)]{BouRabee2020}, and the
mean wall holding time is $(\beta\dx+\dx^2/2)/\Dc$.
The probability of a first jump from the wall by time $\dt$ is
$1-\ee^{-r_0\dt}$. It is of order
$\dt$ at fixed $\dx$ and of order $\sqrt{\dt}$, as for the exact
step~\eqref{eq:sticky-step-wall-asymptotics}, when
$\dx\asymp\sqrt{\Dc\dt}$. Gillespie simulation samples this walk
exactly. For smooth compatible test functions the spatial error is
second order under the assumptions of \citet[Theorem~3.2]{BouRabee2020}.
On the half-line, integrating the instantaneous exit rate gives the
expected jump count to time $T$,
\begin{align*}
  r_iT-(r_i-r_0)\int_0^T\Prob(\text{walk at zero at }s)\,\dint s.
\end{align*}
The initial position therefore matters. At $\dx=1/16$ the counts in
\cref{fig:sm-cost} average 348 jumps from $0.5$ and 227 from the wall.

For the stationary calculation on $[0,L]$ with $L/\dx$ an integer,
take the reflecting endpoint to jump inward at rate $2\Dc/\dx^2$.
Detailed balance gives weights $\beta+\dx/2$ at zero, $\dx$ at each
bulk site and $\dx/2$ at $L$. The walk's stationary wall
fraction is $(\beta+\dx/2)/(\beta+L)$, compared with
$\beta/(\beta+L)$ for the diffusion. At finite time this suggests a
half-cell contribution $\dx\,\p(T,0)/2$ to the wall-probability error.
We test this prediction on the half-line.

\begin{figure}
  \centering
  \includegraphics[width=\textwidth]{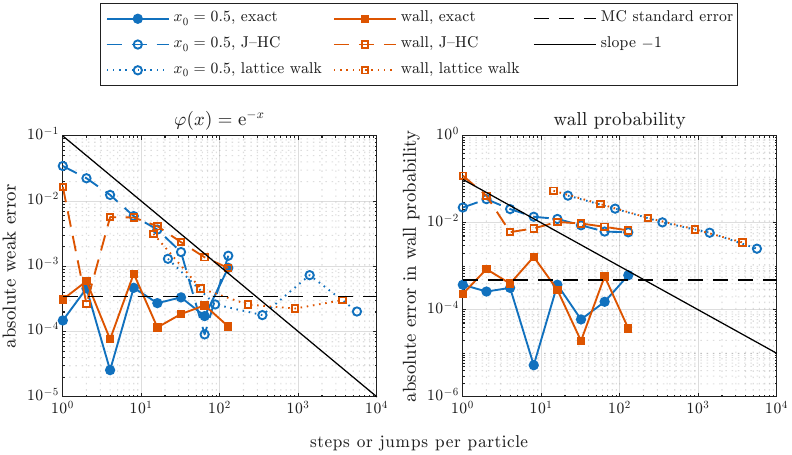}
  \caption{Weak error versus cost for sticky Brownian motion on the
    half-line, with $\Dc=\beta=T=1$ and $10^6$ particles, started
    at~$\xc_0 = 0.5$ (circles) or at the wall (squares): the exact step
    (filled, solid), J--HC \citep{Jiang2026} (open, dashed), and the lattice walk of
    \citet{BouRabee2020} (open, dotted).  Left: $\phitest(\xc) =
    \ee^{-\xc}$.  Right: the wall probability at
    time~$T$.  The cost is the mean number of time steps or lattice jumps
    per particle. The error of the exact step is at the level of the
    sampling error.}
  \label{fig:sm-cost}
\end{figure}

In \cref{fig:sm-cost} the cost is a count of time steps or lattice jumps
per particle, and not an elapsed time: each update has its own random
draws and arithmetic.
For $\phitest(\xc)=\ee^{-\xc}$ the exact step removes
discretization bias in one step, and sampling
error limits comparisons once the errors reach about
$5\times10^{-4}$. For the wall probability from $\xc_0=0.5$, the
lattice error decreases from $0.042$ at $\dx=1/4$ to $0.0026$ at
$\dx=1/64$ (standard error about $4.8\times10^{-4}$). Over these grid spacings the
errors are within about $10\%$ of the half-cell prediction, and the fitted
slope against the mean number of jumps is $-0.50$.
Fitting all eight J--HC step counts, from 1 to 128, gives
slopes of $-0.35$ from the bulk and $-0.46$ from
the wall.

\section{An exact sticky step in a half-space}
\label{hd:sec:halfspace}

The Conclusion of the paper describes how the half-line step extends to
a flat wall in higher dimensions. This section gives the construction,
for constant coefficients and zero drift, with a tangential diffusivity
on the wall that may differ from the one in the bulk.

Write a point in the half-space as $(\xc,\boldsymbol z)$, where
$\xc\ge0$ is the distance from the wall and
$\boldsymbol z\in\Rset^{d-1}$ is the tangential position, $d\ge2$.
The bulk diffusivity is $\Dc>0$ in every direction. At the wall
the particle has stickiness length $\beta>0$ and tangential
diffusivity $\Dsurf\ge0$. All coefficients are constant. We start
at $(\yc,\boldsymbol z)$ and take a step of duration $\dt>0$.

The normal coordinate $\X$ is the half-line process of
Proposition~\ref{prop:exact-sticky-step} of the paper. Let $\A_\dt$
denote its time in the bulk,
and let $\Utan$ denote the tangential position. Independent driving
Brownian motions along the wall give the following conditional update:
\begin{equation}
  \A_\dt=\int_0^\dt\mathbbm{1}_{\{\X_t>0\}}\,\dint t,\qquad
  \Utan_\dt=\boldsymbol z+
       \sqrt{2\{\Dc\A_\dt+\Dsurf(\dt-\A_\dt)\}}\,\boldsymbol\xi ,
  \label{hd:eq:tangent}
\end{equation}
where $\boldsymbol\xi$ is a standard Gaussian vector in $\Rset^{d-1}$
independent of the normal path.
If $\Dsurf=\Dc$, the tangential variance is $2\Dc\dt$ even on paths
ending at the wall. For zero drift one can therefore use
Algorithm~\ref{alg:step} of the paper for the normal endpoint
and append an independent Gaussian increment along the wall.
This product construction also works with
constant normal drift using Proposition~\ref{prop:driftstep} of the paper.
When $\Dsurf\ne\Dc$,
the elapsed bulk time determines the tangential variance. For example,
a particle with $\Dsurf=0$ can return to the wall at a different
tangential position after an excursion into the bulk.

For zero drift, \citet[Sec.~4]{CasterasMonsaingeonNenna2025} give the
half-space transition law by conditioning on the boundary local time.
\citet[Sec.~3]{MountFatkullin2026} give an exact forward step for the
normal endpoint and local time. We express their draw in terms of bulk
time and apply \eqref{hd:eq:tangent} to obtain the half-space endpoint.

\subsection{The endpoint and the bulk time}

Let $c=\beta/\Dc$. Start reflected Brownian motion at $\yc$ and write
\begin{equation}
  \Wref_s=\yc+\sqrt{2\Dc}\,\B_s+\Kreg_s,\qquad
  \Kreg_s=\max_{0\le u\le s}(-\yc-\sqrt{2\Dc}\,\B_u)^+,\qquad
  \Hclock_s=s+c\Kreg_s .
  \label{hd:eq:clock}
\end{equation}
Here $\B$ is standard Brownian motion, and~$\Kreg_s$ is the amount of
reflection, written~$\ell_s$ in Section~\ref{sm:driftstep}. Under the
sticky time change,
$\A_\dt=\Hclock^{-1}(\dt)$ and $\X_\dt=\Wref_{\A_\dt}$.
The time at the wall is $c\Kreg_{\A_\dt}$. In the units of
\citet[Sec.~4]{CasterasMonsaingeonNenna2025}, time is $2\Dc\dt$,
their boundary parameter is $\theta=1/(2\beta)$, their boundary
diffusivity ratio is $a=\Dsurf/\Dc$, and their local time is
$\ell=\Kreg_{\A_\dt}$. In particular, $\ell/\theta=2\Dc(\dt-\A_\dt)$.
With the same rescaling of time, the clock coefficient $\mu$ of
\citet{MountFatkullin2026} is $2\beta$.

For $0<s<\dt$, put $a_s=\yc+(\dt-s)/c$ and
$\g_s(q)=(4\pi\Dc s)^{-1/2}\ee^{-q^2/4\Dc s}$.
\citet[Theorem~2]{Casteras2026} give the joint law of the position and
the local time, with the same time and the same~$\theta$. In our
variables it is a law for $(\A_\dt,\X_\dt)$, with a wall part
$w(s)\,\dint s$ and a bulk part $j(s,\xc)\,\dint s\,\dint\xc$:
\begin{equation}
 w(s)=\frac{a_s}{s}\g_s(a_s),\qquad
 j(s,\xc)=\frac{a_s+\xc}{c\Dc s}\g_s(a_s+\xc),\quad \xc>0.
 \label{hd:eq:joint}
\end{equation}
The remaining mass is at $s=\dt$. These are paths that avoid the wall,
with endpoint density $\g_\dt(\xc-\yc)-\g_\dt(\xc+\yc)$ for $\xc>0$.
This mass vanishes for a particle started at the wall.

\begin{algorithm}[htbp]
\caption{One exact step of length~$\dt$ in a half-space, from $(\yc,\boldsymbol z)$.}
\label{hd:alg:step}
\begin{algorithmic}[1]
\State Draw independent $N\sim\mathcal N(0,1)$, $E\sim\mathrm{Exp}(1)$,
       $V\sim\mathcal{U}(0,1)$ and
       $\boldsymbol\xi\sim\mathcal N(0,I_{d-1})$.
\State Set $c=\beta/\Dc$, $r=\sqrt{2\Dc}\,|N|$ and
       $Q(s,a)=4\Dc sE/(\sqrt{a^2+4\Dc sE}+a)$.
\If{$r\sqrt{\dt}\le\yc$}
  \State $s\gets\dt$, \quad $m\gets r\sqrt{\dt}$,
         \quad $\xc\gets\yc-m+Q(s,m)$.
\Else
  \State $u\gets 2(\dt+c\yc)/(\sqrt{(cr)^2+4(\dt+c\yc)}+cr)$,
         \quad $s\gets u^2$, \quad $a\gets ru$.
  \If{$V\le ca/(ca+2s)$}
    \State $\xc\gets0$.
  \Else
    \State $\xc\gets Q(s,a)$.
  \EndIf
\EndIf
\State \Return $\big(\xc,\ \boldsymbol z+
       \sqrt{2\{\Dc s+\Dsurf(\dt-s)\}}\,\boldsymbol\xi,\ s\big)$.
\end{algorithmic}
\end{algorithm}

\begin{proposition}\label{hd:prop:step}
For zero drift, \cref{hd:alg:step} draws the joint law of
$(\X_\dt,\Utan_\dt,\A_\dt)$ for every $\dt>0$.
\end{proposition}

\begin{proof}
Since $\Hclock$ is increasing, $\A_\dt\le s$ exactly when
$\Hclock_s\ge\dt$. For $0<s<\dt$ this requires a Brownian minimum
at or below $-a_s$ for the displacement $\sqrt{2\Dc}\,\B$.
The reflection principle gives
\[
  \Prob_\yc(\A_\dt\le s)=\erfc\bigl(\nofrac{a_s}{\sqrt{4\Dc s}}\bigr)
       =\Prob(r\sqrt{s}\ge a_s).
\]
The missing mass at $s=\dt$ is $\erf(\yc/\sqrt{4\Dc\dt})$.
A single draw of $r$ therefore samples the clock. If $r\sqrt{\dt}>\yc$,
the root of $r\sqrt{s}=\yc+(\dt-s)/c$ is $s=u^2$ in the algorithm.

Integrating $j(s,\xc)$ over $\xc>0$ gives $2\g_s(a_s)/c$.
By \eqref{hd:eq:joint}, the conditional probability of ending at the
wall is thus $ca_s/(ca_s+2s)$. Conditional on a bulk endpoint, its tail
at $\xc>0$ is $\g_s(a_s+\xc)/\g_s(a_s)$. Inverting this tail gives
$Q(s,a_s)$.

On a step without contact, $m=r\sqrt{\dt}$ has the law of the depth of
the free Brownian minimum conditioned to be at most $\yc$. Given this
depth, the reflection principle gives the tail of the height above the
minimum at $q\ge0$ as $\g_\dt(m+q)/\g_\dt(m)$.
The endpoint is therefore $\yc-m+Q(\dt,m)$. Finally,
\eqref{hd:eq:tangent} supplies the tangential displacement conditional
on the sampled clock.
\end{proof}

\paragraph{Reduction to one dimension.}
For $d=1$, omit the tangential draw in \cref{hd:alg:step}. The
remaining steps sample $(\X_\dt,\A_\dt)$ by drawing the bulk time
first and then the endpoint conditional on that time. The marginal
law of $\X_\dt$ is exactly the law returned by Algorithm~\ref{alg:step}
of the paper for every start $\yc\ge0$, including the atom at
zero. When only the endpoint is needed, that algorithm samples it
directly from a free Gaussian endpoint, a bridge contact test, and an
exponential pull-back on contact.

\subsection{A half-plane check}

Consider $d=2$, with initial tangential position zero.
Conditional on ending at the wall, the probability of a tangential
displacement of magnitude at most $R\ge0$ is
\begin{equation}
 \Prob_\yc(|\Utan_\dt|\le R\given\X_\dt=0)
 =\frac{1}{\mu_\dt(\yc)}
   \int_0^\dt w(s)\,
    \erf\bigl(\nofrac{R}{\sqrt{4\{\Dc s+\Dsurf(\dt-s)\}}}\bigr)
    \dint s ,
 \label{hd:eq:wall-cdf}
\end{equation}
where $\mu_\dt(\yc)$ is the half-line wall probability from
\eqref{eq:mu} of the paper. At $\Dsurf=\Dc$, this reduces to
$\erf(R/\sqrt{4\Dc\dt})$. With $\Dsurf=0$ the accumulated variance
is smaller on every path ending at the wall, so the conditional
displacement is more concentrated near the starting point
(\cref{hd:fig:wall}).

\begin{figure}[htbp]
 \centering
 \includegraphics[width=.75\linewidth]{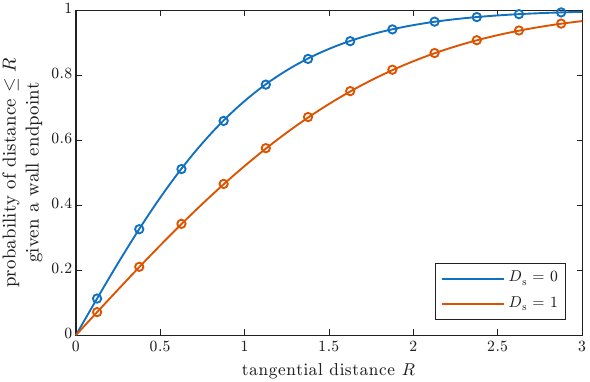}
 \caption{Tangential distance conditional on a wall endpoint for
   $\yc=1/2$, $\Dc=\beta=\dt=1$. Lines show
   \eqref{hd:eq:wall-cdf}; circles give the empirical distribution from
   $5\times10^5$ independent steps per surface diffusivity.}
 \label{hd:fig:wall}
\end{figure}

An independent check comes from the half-plane heat equation. At
$\Dc=\beta=1$ and $\Dsurf=0$ the wall Fourier mode of wavenumber $k$
is $\int_0^\dt w(s)\,\ee^{-k^2s}\,\dint s$.
Taking the Laplace transform in $\dt$ with parameter $p>0$, and
writing $\ell=\dt-s$, gives
\[
 \int_0^\infty \ee^{-p\ell}
 \int_0^\infty \ee^{-(p+k^2)s}
       \frac{\yc+\ell}{s}\g_s(\yc+\ell)\,\dint s\,\dint\ell
 =\int_0^\infty \ee^{-p\ell-(\yc+\ell)\sqrt{p+k^2}}\,\dint\ell
 =\frac{\ee^{-\yc\sqrt{p+k^2}}}{p+\sqrt{p+k^2}} .
\]
The inner integral uses the Brownian first-passage transform.

The same expression follows from the forward equations. With
$\Dc=\beta=1$ and $\Dsurf=0$, let $\rho(\t,\xc,z)$ be the bulk density and
$\sigma(\t,z)$ the density on the wall, for a start at~$(\yc,0)$
with~$\yc>0$. Particles on the wall do not move along it, so
\begin{equation*}
 \pd_\t\rho=\pd_\xc^2\rho+\pd_z^2\rho\quad(\xc>0),\qquad
 \pd_\t\sigma=\pd_\xc\rho(\t,0,z),\qquad \sigma=\rho(\t,0,z).
\end{equation*}
Take the Fourier transform in~$z$ with wavenumber~$k$ and the Laplace
transform in~$\t$ with parameter~$p$, written~$\hat\rho$ and~$\hat\sigma$,
and set~$\kappa=\sqrt{p+k^2}$. Then
$(\kappa^2-\pd_\xc^2)\hat\rho=\delta(\xc-\yc)$ for~$\xc>0$, with
$p\hat\sigma=\pd_\xc\hat\rho$ and $\hat\sigma=\hat\rho$ at~$\xc=0$. The solution that
decays at infinity is
\begin{equation*}
 \hat\rho=\frac{1}{2\kappa}\bigl(\ee^{-\kappa\abs{\xc-\yc}}
        +\alpha\,\ee^{-\kappa(\xc+\yc)}\bigr),
\end{equation*}
and the two conditions at the wall give $\kappa(1-\alpha)=p(1+\alpha)$, that is,
$1+\alpha=2\kappa/(p+\kappa)$. Hence
$\hat\sigma=\hat\rho|_{\xc=0}=\ee^{-\yc\kappa}/(p+\kappa)$, as above.

\clearpage

\begin{thenomenclature} 
\nomgroup{A}
  \item [{\ensuremath {\xc }}]\begingroup position on~{$[0,\infty )$}; $\xc =0$ is the wall and $\xc >0$ is the bulk\nomeqref {0.0}\nompageref{1}
  \item [{\ensuremath {\yc }}]\begingroup starting position of a step\nomeqref {0.0}\nompageref{1}
  \item [{\ensuremath {\t }}]\begingroup time\nomeqref {0.0}\nompageref{1}
  \item [{\ensuremath {\Dc }}]\begingroup diffusivity; constant in Section~\ref {sec:exactstep}, a function~$\Dc (\xc )$ afterwards\nomeqref {0.0}\nompageref{1}
  \item [{\ensuremath {\beta }}]\begingroup stickiness length\nomeqref {0.0}\nompageref{1}
  \item [{\ensuremath {\X _\t }}]\begingroup sticky diffusion\nomeqref {0.0}\nompageref{1}
  \item [{\ensuremath {\B _\t }}]\begingroup standard Brownian motion\nomeqref {0.0}\nompageref{1}
  \item [{\ensuremath {\p }}]\begingroup bulk probability density~$\p (\t ,\xc )$; $\p (\t ,\xc \given \yc )$ for a start at~$\yc $\nomeqref {0.0}\nompageref{1}
  \item [{\ensuremath {\P }}]\begingroup wall probability~$\P (\t )$; $\P (\t \given \yc )$ for a start at~$\yc $\nomeqref {0.0}\nompageref{1}
  \item [{\ensuremath {\bc }}]\begingroup drift coefficient in the probability flux\nomeqref {0.0}\nompageref{1}
  \item [{\ensuremath {\J }}]\begingroup probability flux~$\bc \,\p - \Dc \,\pd _\xc \p $\nomeqref {0.0}\nompageref{1}
  \item [{\ensuremath {\vc }}]\begingroup It\^o drift~$\bc + \Dc '$\nomeqref {0.0}\nompageref{1}
  \item [{\ensuremath {\Lc }}]\begingroup generator, $\Lc f = \Dc f'' + \vc f'$ for~$\xc > 0$\nomeqref {0.0}\nompageref{1}
  \item [{\ensuremath {L}}]\begingroup position of the reflecting far wall, for simulations on~${[0,L]}$\nomeqref {0.0}\nompageref{1}
  \item [{\ensuremath {T}}]\begingroup final time\nomeqref {0.0}\nompageref{1}
  \item [{\ensuremath {\Prob _\xc ,\,\E _\xc }}]\begingroup probability and expectation for a start at~$\xc $\nomeqref {0.0}\nompageref{1}
  \item [{\ensuremath {\phitest }}]\begingroup test function\nomeqref {0.0}\nompageref{1}
  \item [{\ensuremath {\uu }}]\begingroup backward solution~$\E _\xc {[\phitest (\X _{T-\t })]}$\nomeqref {0.0}\nompageref{1}
\nomgroup{B}
  \item [{\ensuremath {\dt }}]\begingroup time step; $\dt = T/N$ in Section~\ref {sec:drift}\nomeqref {0.0}\nompageref{1}
  \item [{\ensuremath {\g _\t }}]\begingroup heat kernel~$(4\pi \Dc \t )^{-1/2} \ee ^{-\xc ^2/4\Dc \t }$\nomeqref {0.0}\nompageref{1}
  \item [{\ensuremath {\mu _\t }}]\begingroup wall probability $\P (\t \given \yc )=\mu _\t (\yc )$, given by~\eqref {eq:mu}\nomeqref {0.0}\nompageref{1}
  \item [{\ensuremath {\erfcx }}]\begingroup scaled complementary error function~$\ee ^{w^2}\erfc w$\nomeqref {0.0}\nompageref{1}
  \item [{\ensuremath {\xi }}]\begingroup standard Gaussian random variable\nomeqref {0.0}\nompageref{1}
  \item [{\ensuremath {\W }}]\begingroup free Gaussian endpoint of variance $2\Dc \dt $ and mean $\yc $ in Algorithm~\ref {alg:step} or $\yc +\bc \dt $ in Algorithm~\ref {alg:driftstep}\nomeqref {0.0}\nompageref{1}
  \item [{\ensuremath {\Wref _\t }}]\begingroup Skorokhod reflection of the free path (Section~\SMdrift )\nomeqref {0.0}\nompageref{1}
  \item [{\ensuremath {\Eta }}]\begingroup exponential pull-back, of mean~$\beta $\nomeqref {0.0}\nompageref{1}
  \item [{\ensuremath {\cH }}]\begingroup event that the path touches the wall during the step\nomeqref {0.0}\nompageref{1}
  \item [{\ensuremath {\M }}]\begingroup minimum of the free path over the step (Section~\ref {subsec:driftstep})\nomeqref {0.0}\nompageref{1}
  \item [{\ensuremath {x^*}}]\begingroup output of the exact step\nomeqref {0.0}\nompageref{1}
\nomgroup{C}
  \item [{\ensuremath {N}}]\begingroup number of steps\nomeqref {0.0}\nompageref{1}
  \item [{\ensuremath {\Psih }}]\begingroup drift substep with reflection, $\Psih (\xc ) = \abs {\xc + \dt \,\vc (\xc )}$ for~$\xc > 0$ and~$\Psih (0) = 0$\nomeqref {0.0}\nompageref{1}
  \item [{\ensuremath {a}}]\begingroup frozen (constant) diffusivity\nomeqref {0.0}\nompageref{1}
  \item [{\ensuremath {a_0}}]\begingroup diffusivity at the wall, $\Dc (0)$\nomeqref {0.0}\nompageref{1}
  \item [{\ensuremath {\Z ^a}}]\begingroup sticky Brownian motion with diffusivity~$a$\nomeqref {0.0}\nompageref{1}
  \item [{\ensuremath {\Sh ^a}}]\begingroup transition operator of~$\Z ^a$ over a time~$\dt $ (the exact step)\nomeqref {0.0}\nompageref{1}
  \item [{\ensuremath {\Rh }}]\begingroup one-step transition operator of Lie splitting\nomeqref {0.0}\nompageref{1}
  \item [{\ensuremath {\Y _k}}]\begingroup numerical chain, with transition operator~$\Rh $\nomeqref {0.0}\nompageref{1}
  \item [{\ensuremath {d_*,\,d^*}}]\begingroup lower and upper bounds on~$\Dc $\nomeqref {0.0}\nompageref{1}
  \item [{\ensuremath {V}}]\begingroup upper bound on~$\abs {\vc }$\nomeqref {0.0}\nompageref{1}
  \item [{\ensuremath {\mu _\t ^a}}]\begingroup wall probability of~$\Z ^a$ at time~$\t $, started at~$\xc $\nomeqref {0.0}\nompageref{1}
  \item [{\ensuremath {H_{\dt }^a}}]\begingroup expected time at the wall during one frozen step, $\int _0^{\dt } \mu _s^a\,\dint s$\nomeqref {0.0}\nompageref{1}
  \item [{\ensuremath {\gamma _f}}]\begingroup $f'(0)/\beta - f''(0)$\nomeqref {0.0}\nompageref{1}
  \item [{\ensuremath {c_f}}]\begingroup $\vc (0)\,f'(0)$\nomeqref {0.0}\nompageref{1}
  \item [{\ensuremath {e_0}}]\begingroup indicator of the wall, $\mathbbm {1}_{\{\xc = 0\}}$\nomeqref {0.0}\nompageref{1}
  \item [{\ensuremath {\chi _{\dt }}}]\begingroup discrete corrector, $\dt \,e_0 + r_{\dt }$\nomeqref {0.0}\nompageref{1}
\nomgroup{D}
  \item [{\ensuremath {\dx }}]\begingroup grid spacing of the lattice walk\nomeqref {0.0}\nompageref{1}

\end{thenomenclature}
 \fi

\end{document}